\documentclass[11pt,a4paper]{article}
\usepackage{amsmath,amssymb,amsthm,mathtools}
\usepackage[margin=2.5cm]{geometry}
\usepackage[colorlinks=true,linkcolor=blue,citecolor=blue,urlcolor=blue]{hyperref}
\usepackage[capitalise,noabbrev]{cleveref}
\usepackage{microtype}
\usepackage{tikz}
\usepackage{pgfplots}
\pgfplotsset{compat=1.18}
\usetikzlibrary{arrows.meta,positioning,shapes.geometric}
\usepgfplotslibrary{fillbetween}
\definecolor{cblue}{HTML}{1F5FFF}
\definecolor{cgreen}{HTML}{2ECC71}
\definecolor{cmag}{HTML}{E6007E}
\definecolor{cviolet}{HTML}{8A2BE2}
\definecolor{corange}{HTML}{FF7F00}
\definecolor{cpink}{HTML}{FFD6E7}
\definecolor{cmint}{HTML}{D5F5E3}
\definecolor{llwblue}{HTML}{0072B2}
\definecolor{beyondorange}{HTML}{E69F00}
\definecolor{regionpurple}{HTML}{6A3D9A}

\theoremstyle{plain}
\newtheorem{theorem}{Theorem}[section]
\newtheorem{lemma}[theorem]{Lemma}
\newtheorem{proposition}[theorem]{Proposition}
\newtheorem{corollary}[theorem]{Corollary}
\theoremstyle{definition}
\newtheorem{definition}[theorem]{Definition}
\theoremstyle{remark}
\newtheorem{remark}[theorem]{Remark}

\def\Xint#1{\mathchoice{\XXint\displaystyle\textstyle{#1}}{\XXint\textstyle\scriptstyle{#1}}{\XXint\scriptstyle\scriptscriptstyle{#1}}{\XXint\scriptscriptstyle\scriptscriptstyle{#1}}\!\int}
\def\XXint#1#2#3{{\setbox0=\hbox{$#1{#2#3}{\int}$}\vcenter{\hbox{$#2#3$}}\kern-.5\wd0}}
\def\fint{\Xint-}
\newcommand{\R}{\mathbb R}
\newcommand{\Id}{\operatorname{Id}}
\newcommand{\Keff}{K^{\mathrm{eff}}}

\title{Rellich identities and the Lane--Emden conjecture\\ near the critical hyperbola}
\author{Enzo Mitidieri\\[1mm]
\small Dipartimento di Matematica, Informatica e Geoscienze, Universit\`a degli Studi di Trieste\\
\small Via A. Valerio 12/1, I-34127 Trieste, Italy\\
\small \texttt{mitidier@icloud.com}}
\date{}

\begin{document}
\maketitle

\begin{abstract}
We study positive classical solutions of the Lane--Emden system $-\Delta u=v^p$, $-\Delta v=u^q$ in $\R^N$ by Rellich-type identities and the nonlinear capacity method. We construct a family of weighted divergence identities in which the two Hessians and the three gradient tensors of $(\log u,\log v)$ are coupled. The multipliers may be arbitrary $C^1$ functions of the scale-invariant ratio $\theta=v^{p+1}/(v^{p+1}+u^{q+1})$, and their derivatives produce no new kinds of terms. This reduces nonexistence to finitely many matrix inequalities in the single variable $\theta\in[0,1]$. For constant multipliers the tensor matrix may be singular: coercivity is needed only for the sum of the tensor and polynomial parts. A singular Schur reduction turns this into the positivity of a quartic polynomial on the cone of admissible jets, and the limiting weight $\alpha r+\beta s=N-4$ is included. As applications we give short, self-contained proofs of nonexistence on explicit regions adjacent to the critical hyperbola in dimensions ten and one hundred. These regions are not covered by the classical partial results, and in dimension one hundred they lie beyond the threshold of Li, Li and Wei. Each proof reduces to the positivity of finitely many determinants with rational entries, which can be checked by hand. We then study the structure of the method. A fixed set of multipliers touches the critical hyperbola in at most one point, and critical certificates must vanish along the entire solutions on the hyperbola. On the Emden--Fowler cylinder the radial nonexistence theorem survives small nonnegative sources, so every positive subcritical solution must oscillate on spheres about every point. The full subcritical conjecture has recently been announced in a preprint by OpenAI. The present approach is independent of it, and it is meant to show what Rellich identities and nonlinear capacities can reach by themselves.
\end{abstract}

\section{Introduction}
We consider the Lane--Emden system
\begin{equation}\label{eq:LE}
-\Delta u=v^p,\qquad -\Delta v=u^q\qquad\hbox{in }\R^N,\qquad N\geq3,\quad p,q\geq1,\quad pq>1 .
\end{equation}
It is invariant under the scaling $u_\mu(x)=\mu^{\alpha}u(\mu x)$, $v_\mu(x)=\mu^{\beta}v(\mu x)$, $\mu>0$, exactly when
\[
\alpha=\frac{2(p+1)}{pq-1},\qquad \beta=\frac{2(q+1)}{pq-1}.
\]
These two exponents appear in every estimate below. The pair $(p,q)$ is called subcritical, critical or supercritical according as
\[
\frac1{p+1}+\frac1{q+1}-\frac{N-2}{N}
\]
is positive, zero or negative. The set where it vanishes is the critical hyperbola. The \emph{Lane--Emden conjecture} asserts that \eqref{eq:LE} has no positive classical solution when $(p,q)$ is subcritical. It is the natural analogue, for Hamiltonian systems, of the theorem of Gidas and Spruck \cite{GidasSpruck} for the scalar equation $-\Delta u=u^p$.

\subsection*{Known results}
The radial case was settled in \cite{Mitidieri1990,Mitidieri1993} by means of a Rellich identity with general vector fields and multipliers: below the critical hyperbola there is no positive radial solution. On and above the hyperbola positive radial entire solutions do exist \cite{Mitidieri1993,SerrinZou1998}. For the system of inequalities $-\Delta u\geq v^p$, $-\Delta v\geq u^q$ the optimal Liouville theorem, nonexistence if and only if $\max\{\alpha,\beta\}\geq N-2$, was proved in \cite{Mitidieri1996}; see also \cite{SerrinZou1996}. The same nonexistence for systems of inequalities, including quasilinear operators, was obtained by the nonlinear capacity method in \cite{MitPoh1998,MitPoh1999,MitPoh2001}. For the equations and nonradial solutions the conjecture was proved in dimension three \cite{SerrinZou1996,PQS2007} and in dimension four \cite{Souplet2009}. In higher dimensions partial regions of the subcritical set were obtained. Nonexistence holds when $\max\{p,q\}<\frac{N+2}{N-2}$ \cite{deFigueiredoFelmer}, when $\min\{\alpha,\beta\}\geq\frac{N-2}2$ \cite{BuscaManasevich}, when $\max\{\alpha,\beta\}>N-3$ \cite{Souplet2009}, when $p=1$ or $q=1$ \cite{Lin}, and when
\[
\frac1{p+1}+\frac1{q+1}\geq1-\frac2N+\frac4{N^2}
\]
\cite{LiLiWei}. This last region contains every subcritical pair with $p,q\geq1$ except those in a strip of width of order $N^{-2}$ along the hyperbola. In the variable $\delta=\alpha+\beta-(N-2)$, which measures the distance from the hyperbola, it reads $\delta\geq2+\frac4{N-2}$. Lu and Zhang \cite{LuZhang2026} proved nonexistence in the closed disk
\[
\Bigl(p-\frac2{N-2}\Bigr)^2+\Bigl(q-\frac2{N-2}\Bigr)^2\leq\frac{2N^2}{(N-2)^2},\qquad (p,q)\neq\Bigl(\frac{N+2}{N-2},\frac{N+2}{N-2}\Bigr),
\]
which is tangent to the critical hyperbola at the diagonal critical point. Their method also combines divergence identities of Obata--Picone type with weights $u^r$, $v^s$ and exact Bernstein certificates, and it reaches the hyperbola near the diagonal.

Very recently a preprint by OpenAI \cite{OpenAI2026} has announced a proof of the subcritical H\'enon--Lane--Emden conjecture with arbitrary real weights, accompanied by a Lean formalization of the nonexistence statement. The unweighted case is the Lane--Emden conjecture. The method of \cite{OpenAI2026} has already been used for the fractional problem \cite{MeiWei2026}. We do not use \cite{OpenAI2026}, and none of our proofs depends on it. Accordingly, we call our regions \emph{beyond the earlier partial results} when they are not covered by \cite{deFigueiredoFelmer,BuscaManasevich,Souplet2009,Lin,LiLiWei,LuZhang2026}. We do not claim them as new nonexistence results with respect to \cite{OpenAI2026}.

\subsection*{Purpose of the paper}
The aim is to show how far one can go with the classical tools alone: a Rellich-type identity with multipliers, as in \cite{Mitidieri1990,Mitidieri1993}, and the nonlinear capacity method. These are the tools that settled the radial case and the system of inequalities. The proofs are short and explicit, and every nonexistence statement reduces to finitely many matrix inequalities with rational entries, which can be checked by hand. The method also comes with structural information. It shows where the identities lose information near the hyperbola, and which single estimate would be needed to close the gap within this framework.

\subsection*{The method}
We return to the point of view of \cite{Mitidieri1990,Mitidieri1993}; see also \cite{MitidieriDI}. Nonexistence is obtained from a divergence identity $W(\mathcal S+\mathcal P)=-\operatorname{div}(W\mathcal V)$ with the weight $W=u^rv^s$. Here $\mathcal S$ is a quadratic form in the trace-free Hessians of $\log u$ and $\log v$ and in the three gradient tensors $(a\otimes a)^\circ$, $(a\odot b)^\circ$, $(b\otimes b)^\circ$, with $a=\nabla\log u$ and $b=\nabla\log v$, and $\mathcal P$ is a quartic polynomial in the sources and in the gradients. When $\mathcal S+\mathcal P$ is coercive, a cutoff argument shows that a positive solution cannot exist as soon as $\alpha r+\beta s\geq N-4$. This last step is an instance of the nonlinear capacity method. The method rests on the notion of nonlinear capacity induced by a differential operator \cite{Pohozaev1997}, and it was introduced and developed by Mitidieri and Pohozaev in \cite{MitPoh1998,MitPoh1999,MitPoh2001}; see also \cite{BidautVeronPohozaev2001,MitPoh2004} and the survey \cite{Mitidieri2024}. One tests the identity with powers of cutoff functions, estimates the flux by Young's inequality, and lets the support of the cutoff grow; the scaling of the remaining term decides nonexistence.

The new ingredient is the choice of multipliers. The ratio
\[
\theta=\frac{v^{p+1}}{v^{p+1}+u^{q+1}}
\]
is invariant under the scaling. Multipliers depending on $\theta$ can therefore be used freely, and their derivatives fall back into the same finite family of tensors and monomials (\cref{lem:theta-identity,prop:closed-form}). The resulting Liouville criterion (\cref{thm:criterion}) is a finite family of matrix inequalities in the single variable $\theta\in[0,1]$. For constant multipliers it takes two concrete forms, a block criterion and a joint Gram criterion (\cref{thm:constant}). Moreover, the matrix of the tensor part need not be invertible (\cref{sec:semidefinite}). A positive semidefinite matrix suffices, provided the sum of the tensor and polynomial parts is coercive on the admissible jets. By a singular Schur reduction this becomes the strict positivity of an explicit polynomial on the cone $\{F,G,A,B\geq0,\ C^2\leq AB\}$ (\cref{prop:singular-schur}). The criterion includes the limiting weight $\alpha r+\beta s=N-4$ (\cref{thm:semidefinite}).

\subsection*{Results}
The criterion gives explicit nonexistence regions near the critical hyperbola. In dimension ten we obtain the following (\cref{thm:new}).

\begin{quote}
\emph{Theorem A.} Let $N=10$. The system \eqref{eq:LE} has no positive classical solution if $(p,q)$ or $(q,p)$ belongs to
\[
\bigl(1,2\bigr]\times\bigl(1,\tfrac{28}{25}\bigr]\ \cup\ \bigl(1,\tfrac{21}{10}\bigr]\times\bigl(1,\tfrac{107}{100}\bigr]\ \cup\ \bigl(1,\tfrac{11}5\bigr]\times\bigl(1,\tfrac{103}{100}\bigr].
\]
\end{quote}

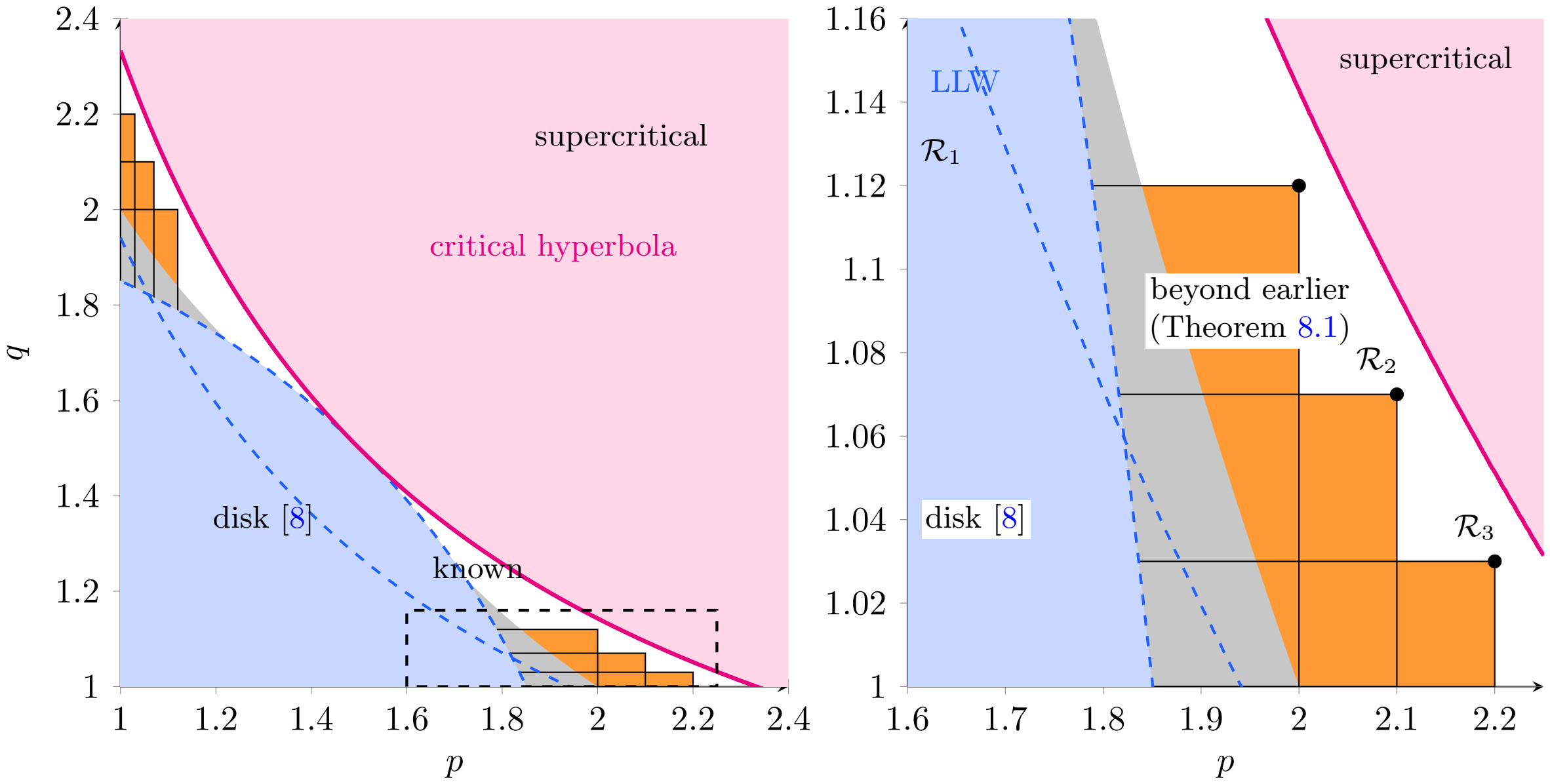
\begin{figure}[t]
\centering
\begin{tikzpicture}[
  declare function={
    llw(\x)=1/(21/25-1/(\x+1))-1;
    crit(\x)=1/(4/5-1/(\x+1))-1;
    bm(\x)=min(6/(4*\x-2),(2*\x+6)/(4*\x));
    sou(\x)=max((2*\x+9)/(7*\x),9/(7*\x-2));
    dff(\x)=ifthenelse(\x<1.5,1.5,0);
    known(\x)=max(max(llw(\x),bm(\x)),max(sou(\x),dff(\x)));
  }]
\begin{axis}[name=full,width=0.52\linewidth,height=0.52\linewidth,xmin=1,xmax=2.4,ymin=1,ymax=2.4,
  xlabel={$p$},ylabel={$q$},axis lines=left,font=\small,clip=true]
\addplot[fill=corange!80,draw=none,forget plot] coordinates {(1,1) (2,1) (2,1.12) (1,1.12)} --cycle;
\addplot[fill=corange!80,draw=none,forget plot] coordinates {(1,1) (2.1,1) (2.1,1.07) (1,1.07)} --cycle;
\addplot[fill=corange!80,draw=none,forget plot] coordinates {(1,1) (2.2,1) (2.2,1.03) (1,1.03)} --cycle;
\addplot[fill=corange!80,draw=none,forget plot] coordinates {(1,1) (1.12,1) (1.12,2) (1,2)} --cycle;
\addplot[fill=corange!80,draw=none,forget plot] coordinates {(1,1) (1.07,1) (1.07,2.1) (1,2.1)} --cycle;
\addplot[fill=corange!80,draw=none,forget plot] coordinates {(1,1) (1.03,1) (1.03,2.2) (1,2.2)} --cycle;
\addplot[fill=black!22,draw=none,domain=1.0001:2.4,samples=400,forget plot] {min(known(x),2.4)} \closedcycle;
\addplot[fill=cpink,draw=none,domain=1:2.4,samples=300,forget plot] {min(crit(x),2.4)} -- (axis cs:2.4,2.4) -- (axis cs:1,2.4) -- cycle;
\draw[black,thin] (axis cs:1,1) rectangle (axis cs:2,1.12);
\draw[black,thin] (axis cs:1,1) rectangle (axis cs:2.1,1.07);
\draw[black,thin] (axis cs:1,1) rectangle (axis cs:2.2,1.03);
\draw[black,thin] (axis cs:1,1) rectangle (axis cs:1.12,2);
\draw[black,thin] (axis cs:1,1) rectangle (axis cs:1.07,2.1);
\draw[black,thin] (axis cs:1,1) rectangle (axis cs:1.03,2.2);
\addplot[fill=cblue!25,draw=cblue,dashed,thick,domain=0:90,samples=200,forget plot,variable=\t] ({0.25+1.7677670*cos(t)},{0.25+1.7677670*sin(t)}) -- (axis cs:0.25,0.25) -- cycle;
\addplot[cblue,thick,dashed,domain=1.0001:2.4,samples=300] {llw(x)};
\addplot[cmag,very thick,domain=1.0001:2.4,samples=300] {crit(x)};
\draw[black,dashed,thick] (axis cs:1.6,1) rectangle (axis cs:2.25,1.16);
\node[font=\footnotesize,align=center] at (axis cs:1.3,1.35) {disk \cite{LuZhang2026}};
\node[font=\footnotesize,align=center] at (axis cs:1.75,1.25) {known};
\node[font=\footnotesize] at (axis cs:2.05,2.15) {supercritical};
\node[font=\footnotesize,text=cmag,anchor=west] at (axis cs:1.62,1.92) {critical hyperbola};
\end{axis}
\begin{axis}[at={(full.east)},anchor=west,xshift=1.2cm,width=0.5\linewidth,height=0.52\linewidth,
  xmin=1.6,xmax=2.25,ymin=1,ymax=1.16,xlabel={$p$},axis lines=left,font=\small,clip=true,
  scaled y ticks=false,yticklabel style={/pgf/number format/fixed,/pgf/number format/precision=2}]
\addplot[fill=corange!80,draw=none,forget plot] coordinates {(1,1) (2,1) (2,1.12) (1,1.12)} --cycle;
\addplot[fill=corange!80,draw=none,forget plot] coordinates {(1,1) (2.1,1) (2.1,1.07) (1,1.07)} --cycle;
\addplot[fill=corange!80,draw=none,forget plot] coordinates {(1,1) (2.2,1) (2.2,1.03) (1,1.03)} --cycle;
\addplot[fill=black!22,draw=none,domain=1.6:2.25,samples=400,forget plot] {min(known(x),1.16)} \closedcycle;
\addplot[fill=cpink,draw=none,domain=1.6:2.25,samples=300,forget plot] {min(crit(x),1.16)} -- (axis cs:2.25,1.16) -- (axis cs:1.6,1.16) -- cycle;
\draw[black,thin] (axis cs:1,1) rectangle (axis cs:2,1.12);
\draw[black,thin] (axis cs:1,1) rectangle (axis cs:2.1,1.07);
\draw[black,thin] (axis cs:1,1) rectangle (axis cs:2.2,1.03);
\addplot[fill=cblue!25,draw=cblue,dashed,thick,domain=0:90,samples=400,forget plot,variable=\t] ({0.25+1.7677670*cos(t)},{0.25+1.7677670*sin(t)}) -- (axis cs:0.25,0.25) -- cycle;
\addplot[cblue,thick,dashed,domain=1.6:2.25,samples=300] {llw(x)};
\addplot[cmag,very thick,domain=1.6:2.25,samples=300] {crit(x)};
\addplot[only marks,mark=*,mark size=1.8pt] coordinates {(2,1.12) (2.1,1.07) (2.2,1.03)};
\node[font=\footnotesize,anchor=south west] at (axis cs:1.6,1.122) {$\mathcal R_1$};
\node[font=\footnotesize,anchor=south] at (axis cs:2.08,1.072) {$\mathcal R_2$};
\node[font=\footnotesize,anchor=south] at (axis cs:2.18,1.032) {$\mathcal R_3$};
\node[font=\footnotesize,align=center,fill=white,inner sep=1pt] at (axis cs:1.95,1.09) {beyond earlier\\ (\cref{thm:new})};
\node[font=\footnotesize,align=center,fill=white,inner sep=1pt] at (axis cs:1.67,1.04) {disk \cite{LuZhang2026}};
\node[font=\footnotesize,text=cblue,anchor=west] at (axis cs:1.61,1.145) {LLW};
\node[font=\footnotesize] at (axis cs:2.13,1.15) {supercritical};
\end{axis}
\end{tikzpicture}
\caption{\Cref{thm:new} for $N=10$. Gray: the union of the five classical partial results \cite{deFigueiredoFelmer,BuscaManasevich,Souplet2009,Lin,LiLiWei}. Blue (dashed boundary): the disk of \cite{LuZhang2026}. Orange: the pairs of the three rectangles $\mathcal R_1,\mathcal R_2,\mathcal R_3$ and of their reflections that are not in the gray or blue regions, covered by \cref{thm:new}. Pink: the supercritical side of the critical hyperbola (magenta). Dashed blue: the boundary $\frac1{p+1}+\frac1{q+1}=\frac{21}{25}$ of the region of \cite{LiLiWei}. The right panel enlarges the dashed box of the left panel.}
\label{fig:N10}
\end{figure}

The corners of the three rectangles are subcritical and lie at distance of order $5\cdot10^{-3}$ from the hyperbola in the variable $\frac1{p+1}+\frac1{q+1}$. The part with $p\geq2$ lies beyond the six earlier partial results listed above. Our regions lie near the sides $q\approx1$ and $p\approx1$, away from the disk of \cite{LuZhang2026}, which touches the hyperbola only on the diagonal; see \cref{fig:N10}. For example, the pair $(p,q)=(2,\frac{11}{10})$ has $\frac1{p+1}+\frac1{q+1}=\frac{17}{21}$, whereas the threshold of \cite{LiLiWei} is $\frac{21}{25}$. In dimension one hundred the same method gives thin regions beyond the threshold of \cite{LiLiWei} (Theorem B, \cref{thm:new100}). The proofs consist of finitely many integer matrices and the positivity of their leading principal minors. For the first rectangle in dimension ten we also give exact $LDL^T$ factorizations.

We then study how the criterion depends on the exponents. A single set of multipliers can touch the critical hyperbola in at most one point (\cref{prop:rigidity}). On a line of fixed $p$, nonexistence on a whole segment up to the hyperbola follows from one set of data with positive margin inside and one degenerate set on the hyperbola (\cref{prop:segment,prop:strip}). Such a degenerate set, a \emph{critical certificate}, is very rigid: it must vanish along every entire solution on the hyperbola whose flux vanishes at infinity (\cref{prop:calibration}).

The last two sections explain why the hyperbola is hard to reach by these tools and isolate what is missing. On the Emden--Fowler cylinder the margin $\delta$ appears as the factor of the only term that breaks the conservation of energy (\cref{prop:energy}). The averaging argument of \cite{Mitidieri1996} loses a factor that does not tend to one (\cref{prop:bubble-obstruction}). On the other hand, the radial nonexistence theorem of \cite{Mitidieri1993} survives the addition of small nonnegative sources (\cref{thm:radial-sources}). Applied to spherical means, it shows that a positive subcritical solution must oscillate on the spheres about every point of $\R^N$ by a relative amount at least of order $\sqrt{\delta/N}$ (\cref{cor:oscillation}). In integral form (\cref{thm:integral-oscillation}), the whole subcritical range would follow, within this framework, from one estimate: a weighted tangential energy about a suitable centre must be $O(\delta)$. Finally, using the Pohozaev identity we show that on the hyperbola the second-order quantities of every regular radial solution are explicit algebraic functions of first-order scale invariants (\cref{prop:algebraic}). We also give the identities needed for multipliers depending on these invariants (\cref{sec:first-order}).

\subsection*{How far constant multipliers go}
The constant-coefficient criterion of \cref{sec:semidefinite} is not restricted to the rectangles of \cref{sec:new-liouville}. With the weights $r=s=1-\frac1N$ and computer-generated rational certificates, it covers the whole region
\[
\frac1{p+1}+\frac1{q+1}\geq1-\frac2N+\frac2{N^2},\qquad p,q\geq1,\quad pq>1,
\]
that is $\delta\geq\frac N{N-1}$. This is the constant $2$ in place of the constant $4$ of \cite{LiLiWei}. For $5\leq N\leq24$ the strip left by \cite{BuscaManasevich} and by the corresponding statement with constant $3$ is covered by $160$ rational rectangles. Their certificates have been checked in exact arithmetic, both the $LDL^T$ pivots and the covering of the strip. For $N\geq25$ the certificate is a polynomial in $t=\frac1N$. In view of \cite{OpenAI2026} this is not a new nonexistence result. Its interest is that it measures the reach of the Rellich--capacity method with constant multipliers. The details, which are computer-assisted, will appear elsewhere, and no result of this paper depends on them.

\subsection*{Organization}
\Cref{sec:basic} contains the basic identities. \Cref{sec:theta} introduces the multipliers depending on $\theta$, and \cref{sec:criterion} proves the general criterion. \Cref{sec:constant,sec:semidefinite} treat constant multipliers, first positive definite and then semidefinite. \Cref{sec:structure} studies the dependence on the exponents. \Cref{sec:new-liouville} contains the explicit regions in dimensions ten and one hundred, and \cref{sec:calibration} the critical certificates. \Cref{sec:cylinder} is devoted to the Emden--Fowler cylinder, and \cref{sec:first-order} to the first-order invariants. All proofs are by direct computation, elementary inequalities and integration by parts.

\section{Notation and the basic identities}\label{sec:basic}
Throughout this section $N\geq3$, $p,q\geq1$, $pq>1$, $\Omega\subset\R^N$ is open, and $u,v\in C^2(\Omega)$ are positive classical solutions of $-\Delta u=v^p$, $-\Delta v=u^q$ in $\Omega$. Since $u,v>0$, the right-hand sides are of class $C^2$, and Schauder estimates give $u,v\in C^\infty(\Omega)$. All derivatives below are classical, and every divergence is that of a $C^1$ vector field.

We put
\[
f=\log u,\quad h=\log v,\quad a=\nabla f,\quad b=\nabla h,\quad H=\nabla^2f,\quad J=\nabla^2h,
\]
\[
A=|a|^2,\quad B=|b|^2,\quad C=a\cdot b,\quad F=\frac{v^p}{u},\quad G=\frac{u^q}{v},\quad
\delta_1=-F-A,\quad \delta_2=-G-B .
\]
Then $\Delta f=\delta_1$ and $\Delta h=\delta_2$, and
\begin{equation}\label{eq:gradFG}
\nabla F=F(-a+pb),\qquad \nabla G=G(qa-b).
\end{equation}
By the Cauchy--Schwarz inequality, $AB-C^2\geq0$. For a vector $\xi$ we write $H(a,\xi)=a\cdot H\xi$.

For real numbers $r,s$ we use the weight $W=u^rv^s$, so that $\nabla W=WX$ with $X=ra+sb$. For symmetric matrices $T,S$ we set $T:S=\sum_{i,j}T_{ij}S_{ij}$ and $T^\circ=T-\frac1N(\operatorname{tr}T)\Id$. Further, $a\odot b=\frac12(a\otimes b+b\otimes a)$, where $(a\otimes b)_{ij}=a_ib_j$. The five trace-free tensors are
\[
E_1=H^\circ,\quad E_2=J^\circ,\quad E_3=(a\otimes a)^\circ,\quad E_4=(a\odot b)^\circ,\quad E_5=(b\otimes b)^\circ .
\]
Since $\operatorname{tr}H=\delta_1$, we have $H(a,\xi)=H^\circ:(a\odot\xi)^\circ+\frac1N\delta_1\,a\cdot\xi$ for every vector $\xi$, and similarly for $J$.

\begin{lemma}\label{lem:cubic}
The following identities hold in $\Omega$:
\begin{align*}
W^{-1}\operatorname{div}(WAa)&=2H(a,a)+A\delta_1+A(rA+sC),\\
W^{-1}\operatorname{div}(WAb)&=2H(a,b)+A\delta_2+A(rC+sB),\\
W^{-1}\operatorname{div}(WBa)&=2J(a,b)+B\delta_1+B(rA+sC),\\
W^{-1}\operatorname{div}(WBb)&=2J(b,b)+B\delta_2+B(rC+sB),\\
W^{-1}\operatorname{div}(WCa)&=H(a,b)+J(a,a)+C\delta_1+C(rA+sC),\\
W^{-1}\operatorname{div}(WCb)&=H(b,b)+J(a,b)+C\delta_2+C(rC+sB).
\end{align*}
\end{lemma}
\begin{proof}
For a scalar $\psi$ and a vector field $Y$ we have $\operatorname{div}(W\psi Y)=W(\psi\,X\cdot Y+\nabla\psi\cdot Y+\psi\operatorname{div}Y)$. We use $\nabla A=2Ha$, $\nabla B=2Jb$, $\nabla C=Hb+Ja$, $\operatorname{div}a=\delta_1$, $\operatorname{div}b=\delta_2$, $X\cdot a=rA+sC$ and $X\cdot b=rC+sB$.
\end{proof}

\Cref{lem:cubic} expresses each of the six contractions $H(a,a)$, $H(a,b)$, $J(a,b)$, $J(a,a)$, $H(b,b)$, $J(b,b)$ as a polynomial in $(F,G,A,C,B)$ plus a divergence. Precisely, with
\begin{align*}
P_{1aa}&=\tfrac12\{FA+(1-r)A^2-sAC\},& P_{1ab}&=\tfrac12\{GA+(1-s)AB-rAC\},\\
P_{2ab}&=\tfrac12\{FB+(1-r)AB-sBC\},& P_{2bb}&=\tfrac12\{GB+(1-s)B^2-rBC\},\\
P_{2aa}&=-P_{1ab}+FC+(1-r)AC-sC^2,& P_{1bb}&=-P_{2ab}+GC+(1-s)BC-rC^2,
\end{align*}
and with the vector fields
\begin{align*}
V_{1aa}&=-\tfrac12Aa,& V_{1ab}&=-\tfrac12Ab,& V_{2ab}&=-\tfrac12Ba,\\
V_{2bb}&=-\tfrac12Bb,& V_{2aa}&=-Ca+\tfrac12Ab,& V_{1bb}&=-Cb+\tfrac12Ba,
\end{align*}
we have $W\,H(a,a)=W P_{1aa}-\operatorname{div}(WV_{1aa})$, $W\,H(a,b)=WP_{1ab}-\operatorname{div}(WV_{1ab})$, and the same for the other four pairs. Here the index $1$ refers to $H$, the index $2$ to $J$, and the two letters to the vectors that are contracted.

The Hessian rows come from the Rellich divergence identity. Put $f_1=f$, $f_2=h$, and
\[
D_{11}=\delta_1a-Ha,\qquad D_{22}=\delta_2b-Jb,\qquad D_{12}=\tfrac12(\delta_1b+\delta_2a-Hb-Ja).
\]
Since
\[
\operatorname{div}\bigl(\Delta f_i\nabla f_j-\nabla^2f_j\nabla f_i\bigr)+\operatorname{div}\bigl(\Delta f_j\nabla f_i-\nabla^2f_i\nabla f_j\bigr)=2\bigl(\Delta f_i\Delta f_j-\nabla^2f_i:\nabla^2f_j\bigr),
\]
we have $\operatorname{div}D_{ij}=\delta_i\delta_j-\nabla^2f_i:\nabla^2f_j$. Together with $|T^\circ|^2=|T|^2-\frac1N(\operatorname{tr}T)^2$ and \cref{lem:cubic}, this gives the following statement.

\begin{lemma}\label{lem:reduction}
Define the polynomials $R_{ij}=R_{ji}$, $1\leq i\leq j\leq5$, by
\begin{align*}
R_{11}&=\tfrac{N-1}{N}\delta_1^2+\delta_1(rA+sC)-rP_{1aa}-sP_{1ab},\\
R_{22}&=\tfrac{N-1}{N}\delta_2^2+\delta_2(rC+sB)-rP_{2ab}-sP_{2bb},\\
R_{12}&=\tfrac{N-1}{N}\delta_1\delta_2+\tfrac12\bigl\{\delta_1(rC+sB)+\delta_2(rA+sC)
-rP_{1ab}-sP_{1bb}-rP_{2aa}-sP_{2ab}\bigr\},\\
(R_{13},R_{14},R_{15})&=(P_{1aa},P_{1ab},P_{1bb})-\tfrac{\delta_1}N(A,C,B),\\
(R_{23},R_{24},R_{25})&=(P_{2aa},P_{2ab},P_{2bb})-\tfrac{\delta_2}N(A,C,B),\\
R_{33}&=\tfrac{N-1}NA^2,\quad R_{34}=\tfrac{N-1}NAC,\quad R_{35}=C^2-\tfrac1NAB,\\
R_{44}&=\tfrac12AB+\bigl(\tfrac12-\tfrac1N\bigr)C^2,\quad R_{45}=\tfrac{N-1}NBC,\quad R_{55}=\tfrac{N-1}NB^2,
\end{align*}
and the vector fields $V_{ij}=V_{ji}$ by
\begin{align*}
V_{11}&=D_{11}-rV_{1aa}-sV_{1ab},\qquad V_{22}=D_{22}-rV_{2ab}-sV_{2bb},\\
V_{12}&=D_{12}-\tfrac12(rV_{1ab}+sV_{1bb}+rV_{2aa}+sV_{2ab}),\\
(V_{13},V_{14},V_{15})&=(V_{1aa},V_{1ab},V_{1bb}),\qquad (V_{23},V_{24},V_{25})=(V_{2aa},V_{2ab},V_{2bb}),
\end{align*}
and $V_{ij}=0$ for $i,j\geq3$. Then, for all $1\leq i,j\leq5$,
\begin{equation}\label{eq:reduction}
W(E_i:E_j-R_{ij})+\operatorname{div}(WV_{ij})=0\qquad\hbox{in }\Omega .
\end{equation}
\end{lemma}
\begin{proof}
For $i,j\geq3$ the identity is algebraic. For instance $|(a\otimes a)^\circ|^2=A^2-\frac1NA^2$ and $(a\otimes a)^\circ:(b\otimes b)^\circ=C^2-\frac1NAB$. For $i\leq2<j$ it follows from $H^\circ:(a\otimes a)^\circ=H(a,a)-\frac1N\delta_1A$ and its analogues, together with \cref{lem:cubic}. For $i=j=1$ we write $\operatorname{div}(WD_{11})=W(X\cdot D_{11}+\delta_1^2-|H|^2)$, use $X\cdot D_{11}=\delta_1(rA+sC)-rH(a,a)-sH(a,b)$ and \cref{lem:cubic} again, and subtract $\frac1N\delta_1^2$. The cases $(2,2)$ and $(1,2)$ are identical.
\end{proof}

Finally, \eqref{eq:gradFG} gives four reaction identities. With $(Y_1,Y_2,Y_3,Y_4)=(Fa,Fb,Ga,Gb)$ and
\begin{align*}
Z_1&=-F^2+F\{(r-2)A+(s+p)C\},& Z_2&=-FG+F\{(r-1)C+(s+p-1)B\},\\
Z_3&=-FG+G\{(r+q-1)A+(s-1)C\},& Z_4&=-G^2+G\{(r+q)C+(s-2)B\},
\end{align*}
we have $\operatorname{div}(WY_j)=WZ_j$ in $\Omega$, $j=1,\ldots,4$. For example, $W^{-1}\operatorname{div}(WFa)=F(-a+pb)\cdot a+F(rA+sC)+F\delta_1$, which is $Z_1$.

\section{Multipliers depending on a scale-invariant ratio}\label{sec:theta}
We keep the setting of \cref{sec:basic}: $u,v$ are positive classical solutions of the system in an open set $\Omega\subset\R^N$, and $F,G,A,B,C$, $E_1,\ldots,E_5$, $W$, $R_{ij}$, $V_{ij}$, $Y_j$, $Z_j$ are as defined there. We put
\[
\theta=\frac{F}{F+G}=\frac{v^{p+1}}{v^{p+1}+u^{q+1}}\in(0,1),\qquad \omega=(p+1)b-(q+1)a .
\]
Under the scaling of the introduction, $F$ and $G$ are both multiplied by $\mu^2$, so $\theta$ is scale invariant. By \eqref{eq:gradFG},
\begin{equation}\label{eq:gradtheta}
\nabla\theta=\frac{G\nabla F-F\nabla G}{(F+G)^2}=\theta(1-\theta)\,\omega .
\end{equation}

Let $k_{ij}=k_{ji}$, $1\leq i,j\leq5$, and $\lambda_j$, $1\leq j\leq4$, be real functions of class $C^1$ on $[0,1]$. A prime denotes differentiation with respect to $\theta$. Set
\[
\mathcal S_\theta=\sum_{i,j=1}^5k_{ij}(\theta)E_i:E_j,\qquad
\mathcal V_\theta=\sum_{i,j=1}^5k_{ij}(\theta)V_{ij}-\sum_{j=1}^4\lambda_j(\theta)Y_j,
\]
\[
\mathcal P_\theta=-\sum_{i,j=1}^5k_{ij}(\theta)R_{ij}+\sum_{j=1}^4\lambda_j(\theta)Z_j
+\theta(1-\theta)\Bigl\{\sum_{j=1}^4\lambda_j'(\theta)\,\omega\cdot Y_j-\sum_{i,j=1}^5k_{ij}'(\theta)\,\omega\cdot V_{ij}\Bigr\},
\]
where $k_{ij}(\theta)$ means $k_{ij}(\theta(x))$, and so on.

\begin{lemma}\label{lem:theta-identity}
In $\Omega$ we have $W(\mathcal S_\theta+\mathcal P_\theta)=-\operatorname{div}(W\mathcal V_\theta)$. Consequently, for every nonnegative $\phi\in C^\infty_c(\Omega)$,
\[
\int_\Omega\phi\,W(\mathcal S_\theta+\mathcal P_\theta)\,dx=\int_\Omega W\,\mathcal V_\theta\cdot\nabla\phi\,dx .
\]
\end{lemma}
\begin{proof}
For $\psi\in C^1([0,1])$ and a $C^1$ vector field $Y$, \eqref{eq:gradtheta} gives
\[
\operatorname{div}\bigl(\psi(\theta)WY\bigr)=\psi(\theta)\operatorname{div}(WY)+\theta(1-\theta)\psi'(\theta)\,W\,\omega\cdot Y.
\]
We apply this with $\psi=k_{ij}$, $Y=V_{ij}$ and with $\psi=\lambda_j$, $Y=Y_j$, and use \eqref{eq:reduction} and $\operatorname{div}(WY_j)=WZ_j$. Summing gives the pointwise identity. Integration against $\phi$ gives the second statement.
\end{proof}

The new terms can be written explicitly. Put
\[
\nu=\frac{N-1}N,\qquad \hat p=p+1,\qquad \hat q=q+1,\qquad a\cdot\omega=\hat pC-\hat qA,\qquad b\cdot\omega=\hat pB-\hat qC.
\]
Since $(a\odot\omega)^\circ=\hat pE_4-\hat qE_3$ and $(b\odot\omega)^\circ=\hat pE_5-\hat qE_4$, the formula for $H(a,\xi)$ of \cref{sec:basic} gives
\begin{align*}
\omega\cdot D_{11}&=\nu\,\delta_1\,a\cdot\omega-E_1:(\hat pE_4-\hat qE_3),\\
\omega\cdot D_{22}&=\nu\,\delta_2\,b\cdot\omega-E_2:(\hat pE_5-\hat qE_4),\\
\omega\cdot D_{12}&=\tfrac\nu2(\delta_1\,b\cdot\omega+\delta_2\,a\cdot\omega)-\tfrac12E_1:(\hat pE_5-\hat qE_4)-\tfrac12E_2:(\hat pE_4-\hat qE_3).
\end{align*}
Hence only $k_{11}'$, $k_{12}'$, $k_{22}'$ meet a Hessian. With $X\cdot\omega=r\,a\cdot\omega+s\,b\cdot\omega$, the polynomial parts of $\omega\cdot V_{ij}$ are
\[
\nu\delta_1\,a\cdot\omega+\tfrac12A\,X\cdot\omega,\quad \nu\delta_2\,b\cdot\omega+\tfrac12B\,X\cdot\omega,\quad \tfrac\nu2(\delta_1\,b\cdot\omega+\delta_2\,a\cdot\omega)+\tfrac12C\,X\cdot\omega
\]
for $(i,j)=(1,1),(2,2),(1,2)$, and
\[
-\tfrac12A\,a\cdot\omega,\quad -\tfrac12A\,b\cdot\omega,\quad -C\,b\cdot\omega+\tfrac12B\,a\cdot\omega,\quad
-C\,a\cdot\omega+\tfrac12A\,b\cdot\omega,\quad -\tfrac12B\,a\cdot\omega,\quad -\tfrac12B\,b\cdot\omega
\]
for $(i,j)=(1,3),(1,4),(1,5),(2,3),(2,4),(2,5)$. Moreover $\omega\cdot Y_j$ equals $F\,a\cdot\omega$, $F\,b\cdot\omega$, $G\,a\cdot\omega$ and $G\,b\cdot\omega$ for $j=1,2,3,4$.

To state the closed form we fix the order of the fifteen quartic monomials
\[
(F^2,FG,G^2,FA,FC,FB,GA,GC,GB,A^2,AC,AB,C^2,BC,B^2).
\]
For a constant symmetric matrix $K=(k_{ij})$ and a constant $\lambda\in\R^4$, let $c_1(K,\lambda),\ldots,c_{15}(K,\lambda)$ be the coefficients of $-\sum k_{ij}R_{ij}+\sum\lambda_jZ_j$ in this order. Expanding the definitions one finds
\begin{align*}
c_1&=-\nu k_{11}-\lambda_1,\qquad c_2=-2\nu k_{12}-\lambda_2-\lambda_3,\qquad c_3=-\nu k_{22}-\lambda_4,\\
c_4&=\tfrac12(3r-4\nu)k_{11}-\bigl(1+\tfrac2N\bigr)k_{13}+(r-2)\lambda_1,\\
c_5&=s\,k_{11}+2r\,k_{12}-\tfrac2Nk_{14}-2k_{23}+(p+s)\lambda_1+(r-1)\lambda_2,\\
c_6&=(s-2\nu)k_{12}+\bigl(1-\tfrac2N\bigr)k_{15}+\tfrac r2k_{22}-k_{24}+(p+s-1)\lambda_2,\\
c_7&=\tfrac s2k_{11}+(r-2\nu)k_{12}-k_{14}+\bigl(1-\tfrac2N\bigr)k_{23}+(q+r-1)\lambda_3,\\
c_8&=2s\,k_{12}-2k_{15}+r\,k_{22}-\tfrac2Nk_{24}+(s-1)\lambda_3+(q+r)\lambda_4,\\
c_9&=\tfrac12(3s-4\nu)k_{22}-\bigl(1+\tfrac2N\bigr)k_{25}+(s-2)\lambda_4,\\
c_{10}&=\tfrac12\bigl(\tfrac2N-(r-1)(r-2)\bigr)k_{11}+\bigl(r-1-\tfrac2N\bigr)k_{13}-\nu k_{33},\\
c_{11}&=s(1-r)k_{11}+r(2-r)k_{12}+s\,k_{13}+\bigl(r-\tfrac2N\bigr)k_{14}+(r-2)k_{23}-2\nu k_{34},\\
c_{12}&=\tfrac12s(1-s)k_{11}+(r+s-2\nu)k_{12}+(s-1)k_{14}+\bigl(1-r-\tfrac2N\bigr)k_{15}+\tfrac12r(1-r)k_{22}\\
&\qquad+\bigl(1-s-\tfrac2N\bigr)k_{23}+(r-1)k_{24}+\tfrac2Nk_{35}-\tfrac12k_{44},\\
c_{13}&=-2rs\,k_{12}+2r\,k_{15}+2s\,k_{23}-2k_{35}+\bigl(\tfrac1N-\tfrac12\bigr)k_{44},\\
c_{14}&=s(2-s)k_{12}+(s-2)k_{15}+r(1-s)k_{22}+\bigl(s-\tfrac2N\bigr)k_{24}+r\,k_{25}-2\nu k_{45},\\
c_{15}&=\tfrac12\bigl(\tfrac2N-(s-1)(s-2)\bigr)k_{22}+\bigl(s-1-\tfrac2N\bigr)k_{25}-\nu k_{55}.
\end{align*}
For a constant symmetric $K'=(k'_{ij})$ and a constant $\lambda'\in\R^4$ put
\[
\mu_1=\nu k'_{11}+\lambda'_1,\quad \mu_2=\nu k'_{12}+\lambda'_2,\quad \mu_3=\nu k'_{12}+\lambda'_3,\quad \mu_4=\nu k'_{22}+\lambda'_4,
\]
and define $\varphi_1=\varphi_2=\varphi_3=0$ and
\begin{align*}
\varphi_4&=-\hat q\mu_1,\quad \varphi_5=\hat p\mu_1-\hat q\mu_2,\quad \varphi_6=\hat p\mu_2,\quad
\varphi_7=-\hat q\mu_3,\quad \varphi_8=\hat p\mu_3-\hat q\mu_4,\quad \varphi_9=\hat p\mu_4,\\
\varphi_{10}&=\tfrac12\hat q(r-2\nu)k'_{11}-\hat q\,k'_{13},\\
\varphi_{11}&=\tfrac12\bigl(\hat p(2\nu-r)+\hat qs\bigr)k'_{11}+\hat q(r-\nu)k'_{12}+\hat p\,k'_{13}-\hat q(k'_{14}+k'_{23}),\\
\varphi_{12}&=-\tfrac12\hat ps\,k'_{11}+(\hat p-\hat q)\nu\,k'_{12}+\tfrac12\hat qr\,k'_{22}+\hat p(k'_{14}-k'_{23})+\hat q(k'_{15}-k'_{24}),\\
\varphi_{13}&=(\hat qs-\hat pr)k'_{12}-2\hat q\,k'_{15}+2\hat p\,k'_{23},\\
\varphi_{14}&=\hat p(\nu-s)k'_{12}+\tfrac12(\hat qs-\hat pr-2\hat q\nu)k'_{22}+\hat p(k'_{15}+k'_{24})-\hat q\,k'_{25},\\
\varphi_{15}&=\tfrac12\hat p(2\nu-s)k'_{22}+\hat p\,k'_{25}.
\end{align*}
Finally, let $\Psi(K')$ be the symmetric $5\times5$ matrix whose only nonzero entries above the diagonal are
\begin{align*}
\Psi_{13}&=-\tfrac12\hat qk'_{11},& \Psi_{14}&=\tfrac12(\hat pk'_{11}-\hat qk'_{12}),& \Psi_{15}&=\tfrac12\hat pk'_{12},\\
\Psi_{23}&=-\tfrac12\hat qk'_{12},& \Psi_{24}&=\tfrac12(\hat pk'_{12}-\hat qk'_{22}),& \Psi_{25}&=\tfrac12\hat pk'_{22}.
\end{align*}

\begin{proposition}\label{prop:closed-form}
Let $K(\theta)=(k_{ij}(\theta))$ and $\lambda(\theta)$ be as in \cref{lem:theta-identity}, and put
\[
\Keff(\theta)=K(\theta)+\theta(1-\theta)\Psi\bigl(K'(\theta)\bigr),\qquad
c_m(\theta)=c_m\bigl(K(\theta),\lambda(\theta)\bigr)+\theta(1-\theta)\varphi_m\bigl(K'(\theta),\lambda'(\theta)\bigr).
\]
Then
\[
\mathcal S_\theta+\mathcal P_\theta=\sum_{i,j=1}^5k^{\mathrm{eff}}_{ij}(\theta)E_i:E_j+\mathcal P^{\mathrm{pol}}_\theta,
\]
where $\mathcal P^{\mathrm{pol}}_\theta$ is the quartic form in $(F,G,A,C,B)$ with coefficients $c_1(\theta),\ldots,c_{15}(\theta)$ in the order fixed above.
\end{proposition}
\begin{proof}
The Hessian terms of $\omega\cdot D_{ij}$ listed above, multiplied by $-\theta(1-\theta)k'_{ij}$ and counted twice for $i\neq j$, are exactly $\theta(1-\theta)\sum\Psi_{ij}(K')E_i:E_j$. Their polynomial parts, together with those of $\omega\cdot V_{ij}$ for $j\geq3$ and of $\omega\cdot Y_j$, give the coefficients $\varphi_m$ after collecting monomials. The coefficients $c_m(K,\lambda)$ come from the expansion of $R_{ij}$ and $Z_j$.
\end{proof}

Three features of these formulas will matter below. First, $\varphi_1=\varphi_2=\varphi_3=0$, so the derivatives of the multipliers never affect the pure source terms $F^2$, $FG$, $G^2$. Second, the mixed source--gradient part of the derivative terms is a transport along $\omega$:
\[
\varphi_4FA+\varphi_5FC+\varphi_6FB+\varphi_7GA+\varphi_8GC+\varphi_9GB=F(\mu_1a+\mu_2b)\cdot\omega+G(\mu_3a+\mu_4b)\cdot\omega .
\]
Third, the derivatives of $k_{33},k_{34},k_{35},k_{44},k_{45},k_{55}$ do not appear, so the gradient block of $K$ may depend on $\theta$ at no cost. Finally, $p$ enters the $c_m$ only through $c_5,c_6$ and $q$ only through $c_7,c_8$, linearly in both cases; the $\varphi_m$ and $\Psi$ are linear in $(\hat p,\hat q)$.

\section{A Liouville criterion}\label{sec:criterion}
In this section $u,v$ are positive classical solutions of the system in an open set $\Omega\subset\R^N$, with the notation of \cref{sec:basic,sec:theta}. On the set $\{F=\theta(F+G)\}$ of a given value of $\theta$ we write $F=\theta S$ and $G=(1-\theta)S$ with $S=F+G$. Then $\mathcal P^{\mathrm{pol}}_\theta$ becomes a quadratic form in $(S,A,C,B)$ whose coefficients of $S^2,SA,SC,SB$ are
\begin{align*}
\sigma_1&=\theta^2c_1+\theta(1-\theta)c_2+(1-\theta)^2c_3,&
\sigma_2&=\theta c_4+(1-\theta)c_7,\\
\sigma_3&=\theta c_5+(1-\theta)c_8,&
\sigma_4&=\theta c_6+(1-\theta)c_9,
\end{align*}
while the coefficients of $A^2,AC,AB,C^2,BC,B^2$ remain $c_{10},\ldots,c_{15}$. Let $\mathsf R(\theta)=\bigl(\begin{smallmatrix}\rho_1&\rho_2\\\rho_2&\rho_3\end{smallmatrix}\bigr)$ and $\kappa(\theta)$ be continuous on $[0,1]$, and define the symmetric matrix
\[
\mathsf M(\theta)=\begin{pmatrix}
\sigma_1&\frac12(\sigma_2-\rho_1)&\frac12(\sigma_3-2\rho_2)&\frac12(\sigma_4-\rho_3)\\[1mm]
\cdot&c_{10}&\frac12c_{11}&\frac12(c_{12}-\kappa)\\[1mm]
\cdot&\cdot&c_{13}+\kappa&\frac12c_{14}\\[1mm]
\cdot&\cdot&\cdot&c_{15}
\end{pmatrix}.
\]
Expanding gives, with $\zeta=(S,A,C,B)^T$,
\begin{equation}\label{eq:gram}
\mathcal P^{\mathrm{pol}}_\theta=\zeta^T\mathsf M(\theta)\zeta+S(\rho_1A+2\rho_2C+\rho_3B)+\kappa(AB-C^2).
\end{equation}

\begin{definition}\label{def:admissible}
Fix $N,p,q,r,s$. We call \emph{data} a quadruple $\mathsf X=(K,\lambda,\mathsf R,\kappa)$ with $K,\lambda\in C^1([0,1])$ and $\mathsf R,\kappa\in C([0,1])$, and we say that $\mathsf X$ is \emph{admissible at $(p,q)$ with margin $\tau\geq0$} if, for every $\theta\in[0,1]$,
\[
\Keff(\theta)\geq\tau I_5,\qquad \mathsf M(\theta)\geq\tau I_4,\qquad \mathsf R(\theta)\geq0,\qquad \kappa(\theta)\geq0,
\]
in the sense of quadratic forms.
\end{definition}

The passage from a weighted coercive estimate to nonexistence is the same for all the criteria of this paper, and we isolate it. It is the test-function argument of the nonlinear capacity method \cite{MitPoh1999,MitPoh2001}, here with the weight $W=u^rv^s$; the treatment of the limiting case $d=N-4$ through the annuli is also standard in that method.

\begin{lemma}\label{lem:cutoff}
Let $r,s\geq0$, $r+s>0$, and $d=\alpha r+\beta s\geq N-4$. Let $(u,v)$ be a positive classical solution of \eqref{eq:LE} in $\R^N$, and suppose that for some integer $k\geq d+4$ and some constant $C_*$
\begin{equation}\label{eq:cutoff-hyp}
\int_{\R^N}\eta^kW(F^2+G^2)\,dx\leq C_*\int_{\R^N}W\eta^{k-4}|\nabla\eta|^4\,dx
\end{equation}
for every $\eta\in C^\infty_c(\R^N)$ with $0\leq\eta\leq1$. Then $W(F^2+G^2)\equiv0$, which is impossible. Hence no such solution exists.
\end{lemma}
\begin{proof}
Put $a_0=(r+qs)/(pq-1)$ and $b_0=(pr+s)/(pq-1)$, so that $a_0,b_0\geq0$ and $2(a_0+b_0)=d>0$. A direct computation gives $F^{a_0}G^{b_0}=u^rv^s=W$, hence
\[
W\leq(F+G)^{a_0+b_0}\leq C(F^2+G^2)^{d/4}.
\]
With $L_0=W(F^2+G^2)$ this gives $L_0\geq c\,W^{(d+4)/d}$, that is $W\leq C L_0^{\sigma}$ with $\sigma=d/(d+4)\in(0,1)$. Let $\eta\in C^\infty_c(B_2)$ be such that $0\leq\eta\leq1$ and $\eta=1$ on $B_1$, put $\eta_R(x)=\eta(x/R)$, $\mathcal A_R=B_{2R}\setminus B_R$, and $L_R=\int\eta_R^kL_0\,dx$. Since $\nabla\eta_R$ is supported in $\mathcal A_R$, \eqref{eq:cutoff-hyp} and H\"older's inequality give
\begin{equation}\label{eq:annular}
L_R\leq C R^{-4}\int_{\mathcal A_R}\eta_R^{k-4}L_0^{\sigma}dx\leq CR^{-4+N(1-\sigma)}\Bigl(\int_{\mathcal A_R}\eta_R^{k}L_0\,dx\Bigr)^{\sigma},
\end{equation}
because $(k-4)/\sigma\geq k$ and $\eta_R\leq1$. The last integral is at most $L_R$, which is finite and positive. Hence $L_R\leq CR^{N-4/(1-\sigma)}=CR^{N-d-4}$.

If $d>N-4$, the right-hand side tends to zero, and $\int_{B_1}L_0\,dx\leq L_R\to0$. If $d=N-4$, then $L_R$ is bounded, so $L_0\in L^1(\R^N)$, and $-4+N(1-\sigma)=0$. Returning to \eqref{eq:annular},
\[
\int_{B_R}L_0\,dx\leq L_R\leq C\Bigl(\int_{\mathcal A_R}L_0\,dx\Bigr)^{\sigma}\longrightarrow0\qquad(R\to\infty),
\]
by the integrability of $L_0$. In both cases $L_0\equiv0$, which is impossible since $u,v>0$.
\end{proof}

\begin{theorem}\label{thm:criterion}
Let $u,v\in C^2(\Omega)$ be positive classical solutions of $-\Delta u=v^p$, $-\Delta v=u^q$ in an open set $\Omega\subset\R^N$, and let the data $\mathsf X$ be admissible at $(p,q)$ with margin $\tau>0$. Then for every integer $k\geq4$ there is a constant $C_*$, depending only on $N,p,q,r,s,k,\tau$ and the maxima on $[0,1]$ of $|K|$ and $|\lambda|$, such that for every $\eta\in C^\infty_c(\Omega)$ with $0\leq\eta\leq1$
\begin{equation}\label{eq:coercive}
\int_\Omega\eta^kW\bigl(|H^\circ|^2+|J^\circ|^2+F^2+G^2+A^2+B^2\bigr)dx\leq C_*\int_\Omega W\eta^{k-4}|\nabla\eta|^4\,dx .
\end{equation}
If moreover $\Omega=\R^N$, $r,s\geq0$, $r+s>0$ and
\[
d=\alpha r+\beta s\geq N-4,
\]
then \eqref{eq:LE} has no positive classical solution.
\end{theorem}
\begin{proof}
Put $\mathcal Q=|H^\circ|^2+|J^\circ|^2+F^2+G^2+A^2+B^2$. At each point we take $\theta=\theta(x)$. Since $E_i:E_j$ is the Gram matrix of the tensors $E_i$, the inequality $\Keff\geq\tau I$ gives
\[
\sum_{i,j}k^{\mathrm{eff}}_{ij}E_i:E_j\geq\tau\sum_i|E_i|^2\geq\tau\bigl(|H^\circ|^2+|J^\circ|^2\bigr).
\] By \eqref{eq:gram}, $\mathsf M\geq\tau I$, $S^2\geq F^2+G^2$, $S\geq0$, $\mathsf R\geq0$ and $AB-C^2\geq0$, we get $\mathcal P^{\mathrm{pol}}_\theta\geq\tau(F^2+G^2+A^2+B^2)$. Indeed the middle term of \eqref{eq:gram} is $S\sum_{\ell}(a_\ell,b_\ell)\mathsf R(a_\ell,b_\ell)^T\geq0$. Thus $\mathcal S_\theta+\mathcal P_\theta\geq\tau\mathcal Q$ by \cref{prop:closed-form}.

Next we bound the flux. The fields $V_{ij}$ and $Y_j$ are sums of products of a Hessian with a gradient, of a source with a gradient, and of three gradients. Since $H=H^\circ+\frac1N\delta_1\Id$ and $J=J^\circ+\frac1N\delta_2\Id$, with $|\delta_1|\leq F+A$ and $|\delta_2|\leq G+B$, the boundedness of $k_{ij},\lambda_j$ on $[0,1]$ gives
\[
|\mathcal V_\theta|\leq C\bigl[(|H^\circ|+|J^\circ|+F+G)(A+B)^{1/2}+(A+B)^{3/2}\bigr].
\]
We apply \cref{lem:theta-identity} with $\phi=\eta^k$, so that $|\nabla\phi|\leq k\eta^{k-1}|\nabla\eta|$. For the first group of terms we use Young's inequality with exponents $(2,4,4)$ on the factors
\[
\bigl(\eta^{k/2}|H^\circ|\bigr)\bigl(\eta^{k/4}(A+B)^{1/2}\bigr)\bigl(\eta^{k/4-1}|\nabla\eta|\bigr),
\]
and the same with $|J^\circ|$, $F$ or $G$ in place of $|H^\circ|$. For the cubic term we use Young's inequality with exponents $(4/3,4)$ on $\bigl(\eta^{3k/4}(A+B)^{3/2}\bigr)\bigl(\eta^{k/4-1}|\nabla\eta|\bigr)$. Since $(A+B)^2\leq2(A^2+B^2)$, each product is at most $\varepsilon\eta^kW\mathcal Q+C_\varepsilon W\eta^{k-4}|\nabla\eta|^4$. Choosing $\varepsilon$ small with respect to $\tau$ we absorb the first part, which proves \eqref{eq:coercive}.

The Liouville statement follows from \eqref{eq:coercive} and \cref{lem:cutoff}.
\end{proof}

\begin{remark}
For constant multipliers, $K'=0$ and $\lambda'=0$, \cref{thm:criterion} contains the criteria of \cref{sec:constant}. The novelty is that the multipliers may move from one value of $\theta$ to another. The price of this motion is the matrix $\Psi(K')$ and the coefficients $\varphi_m$, both explicit.
\end{remark}

\section{Constant multipliers}\label{sec:constant}
In this section $u,v$ are positive classical solutions of $-\Delta u=v^p$, $-\Delta v=u^q$ in an open set $\Omega\subset\R^N$, and the notation is that of \cref{sec:basic,sec:theta,sec:criterion}. We consider the special case in which the matrix $K=(k_{ij})$ and the vector $\lambda\in\R^4$ are constant. Then $K'=0$, $\lambda'=0$, $\Keff=K$, and \cref{lem:theta-identity} reduces to
\begin{equation}\label{eq:master}
\int_\Omega\phi W(\mathcal S+\mathcal P)\,dx=\int_\Omega W\mathcal V\cdot\nabla\phi\,dx,\qquad
\mathcal S=\sum_{i,j}k_{ij}E_i:E_j,\quad \mathcal P=-\sum_{i,j}k_{ij}R_{ij}+\sum_j\lambda_jZ_j,
\end{equation}
with $\mathcal V=\sum k_{ij}V_{ij}-\sum\lambda_jY_j$. The coefficients of $\mathcal P$ are the numbers $c_m=c_m(K,\lambda)$ of \cref{sec:theta}.

\subsection{Two modified Hessians}
The quadratic form $\mathcal S$ couples the Hessians with all three gradient tensors. Write
\[
K=\begin{pmatrix}M&L\\L^T&D\end{pmatrix},\qquad M\in\R^{2\times2},\quad L\in\R^{2\times3},\quad D\in\R^{3\times3},
\]
and put $\mathcal H=(E_1,E_2)^T$, $\mathcal Q=(E_3,E_4,E_5)^T$. For matrices $P,Q$ of compatible sizes we write $\mathcal H^TP\mathcal Q=\sum P_{ij}\,E_i:E_{j+2}$, and similarly in the other cases.

\begin{proposition}\label{prop:schur}
If $K$ is positive definite, then $M$ is positive definite and
\[
\mathcal S=\bigl(\mathcal H+M^{-1}L\mathcal Q\bigr)^TM\bigl(\mathcal H+M^{-1}L\mathcal Q\bigr)+\mathcal Q^T\bigl(D-L^TM^{-1}L\bigr)\mathcal Q,
\]
where the Schur complement $D-L^TM^{-1}L$ is positive definite. The two components of $\mathcal H+M^{-1}L\mathcal Q$ are the trace-free parts of
\[
H+\ell_{11}\,a\otimes a+\ell_{12}\,a\odot b+\ell_{13}\,b\otimes b,\qquad J+\ell_{21}\,a\otimes a+\ell_{22}\,a\odot b+\ell_{23}\,b\otimes b,
\]
with $(\ell_{ij})=M^{-1}L$.
\end{proposition}
\begin{proof}
The identity is the usual completion of squares, carried out with the bilinear form $(T,S)\mapsto T:S$ in place of the product of real numbers. The last statement follows from the linearity of $T\mapsto T^\circ$.
\end{proof}

Thus a positive definite $K$ produces two modified Hessians. Each of them contains all three gradient tensors, including the mixed tensor $a\odot b$; this coupling is what distinguishes the system from two scalar problems.

\subsection{A block criterion and a joint criterion}
Let $\xi\in\R$ and $\kappa_0=c_{12}-2\xi$, and define
\[
M_0=\begin{pmatrix}c_1&\frac12c_2\\\frac12c_2&c_3\end{pmatrix},\quad
M_F=\begin{pmatrix}c_4&\frac12c_5\\\frac12c_5&c_6\end{pmatrix},\quad
M_G=\begin{pmatrix}c_7&\frac12c_8\\\frac12c_8&c_9\end{pmatrix},
\]
\[
M_Q=\begin{pmatrix}c_{10}&\frac12c_{11}&\xi\\\frac12c_{11}&c_{13}+\kappa_0&\frac12c_{14}\\\xi&\frac12c_{14}&c_{15}\end{pmatrix}.
\]
Expanding gives the identity
\begin{equation}\label{eq:block}
\begin{aligned}
\mathcal P={}&(F,G)M_0(F,G)^T+F(c_4A+c_5C+c_6B)+G(c_7A+c_8C+c_9B)\\
&+(A,C,B)M_Q(A,C,B)^T+\kappa_0(AB-C^2).
\end{aligned}
\end{equation}
The joint criterion completes a single quadratic form in $z=(F,G,A,C,B)^T$. Let $\mathsf N$ be a symmetric $5\times5$ matrix, $\mathsf R_F,\mathsf R_G$ symmetric $2\times2$ matrices and $\kappa_0\in\R$ such that
\begin{equation}\label{eq:joint}
\mathcal P=z^T\mathsf Nz+F\,(a,b)\cdot\mathsf R_F\,(a,b)+G\,(a,b)\cdot\mathsf R_G\,(a,b)+\kappa_0(AB-C^2),
\end{equation}
where $(a,b)\cdot\mathsf R\,(a,b)=\rho_1A+2\rho_2C+\rho_3B$ for $\mathsf R=\bigl(\begin{smallmatrix}\rho_1&\rho_2\\\rho_2&\rho_3\end{smallmatrix}\bigr)$. Such a decomposition always exists, and \eqref{eq:joint} is a system of fifteen linear equations for the entries of $\mathsf N,\mathsf R_F,\mathsf R_G$ and for $\kappa_0$. The block decomposition \eqref{eq:block} is the particular case $\mathsf N=\operatorname{diag}(M_0,M_Q)$, $\mathsf R_F=M_F$, $\mathsf R_G=M_G$.

\begin{theorem}\label{thm:constant}
Let $K,\lambda$ be constant, and suppose that for some $\tau>0$
\[
K\geq\tau I_5,\qquad \mathsf N\geq\tau I_5,\qquad \mathsf R_F\geq0,\qquad \mathsf R_G\geq0,\qquad \kappa_0\geq0
\]
for a decomposition \eqref{eq:joint}. In particular this holds if $K\geq\tau I_5$, $M_0\geq\tau I_2$, $M_Q\geq\tau I_3$, $M_F\geq0$, $M_G\geq0$ and $\kappa_0\geq0$. Then the constant data $(K,\lambda,\mathsf R,\kappa)$ with
\[
\mathsf R(\theta)=\theta\mathsf R_F+(1-\theta)\mathsf R_G,\qquad \kappa(\theta)=\kappa_0
\]
are admissible in the sense of \cref{def:admissible} with margin $\tau/2$. Consequently the estimate \eqref{eq:coercive} holds, and if $\Omega=\R^N$, $r,s\geq0$, $r+s>0$ and $\alpha r+\beta s\geq N-4$, the system has no positive classical solution in $\R^N$.
\end{theorem}
\begin{proof}
Since $\Keff=K$, the first condition of \cref{def:admissible} holds. On the set of a given $\theta$ we have $z=T_\theta\zeta$ with $\zeta=(S,A,C,B)^T$ and $T_\theta\zeta=(\theta S,(1-\theta)S,A,C,B)^T$. Moreover
\[
F\,(a,b)\cdot\mathsf R_F(a,b)+G\,(a,b)\cdot\mathsf R_G(a,b)=S\,(a,b)\cdot\mathsf R(\theta)(a,b).
\]
Comparing \eqref{eq:joint} with \eqref{eq:gram} shows that both $\zeta^T\mathsf M(\theta)\zeta$ and $\zeta^TT_\theta^T\mathsf NT_\theta\zeta$ equal the same quadratic form in $\zeta$. Since both matrices are symmetric, $\mathsf M(\theta)=T_\theta^T\mathsf NT_\theta$. Since $|T_\theta\zeta|^2=(\theta^2+(1-\theta)^2)S^2+A^2+C^2+B^2\geq\frac12|\zeta|^2$, we get $\mathsf M(\theta)\geq\frac\tau2I_4$. Also $\mathsf R(\theta)\geq0$ and $\kappa\geq0$. The last assertions follow from \cref{thm:criterion}.
\end{proof}

\begin{remark}
Two nonnegative monomials may be added for free. If $\eta_0,\zeta_0\geq0$, then $\eta_0FG+\zeta_0AB\geq0$, and one may apply \cref{thm:constant} to $\mathcal P-\eta_0FG-\zeta_0AB$ in place of $\mathcal P$. The proof is unchanged, because the extra terms are nonnegative at every point. In the block form this replaces $c_2$ by $c_2-\eta_0$ and $\kappa_0$ by $c_{12}-2\xi-\zeta_0$. Conversely, the joint criterion is strictly more flexible than the block criterion for fixed $K,\lambda$, since the mixed source--gradient terms need not be assigned to separate nonnegative blocks. Constant data with the conditions of \cref{def:admissible} are in turn more flexible than the joint criterion, since positivity is required only on each set of constant $\theta$.
\end{remark}

\begin{figure}[t]
\centering
\begin{tikzpicture}[font=\small]
\draw[very thick,cviolet,fill=cviolet!10] (0,0) ellipse (7.4cm and 2.7cm);
\draw[very thick,cmag,fill=cmag!10] (-1.5,0) ellipse (5.8cm and 2.25cm);
\draw[very thick,cblue,fill=cblue!10] (-2.9,0) ellipse (4.3cm and 1.8cm);
\draw[very thick,corange,fill=corange!12] (-4.1,0) ellipse (3.0cm and 1.35cm);
\draw[very thick,cgreen!80!black,fill=cgreen!25] (-5.1,0) ellipse (1.85cm and 0.9cm);
\node[align=center] at (-5.1,0.15) {block\\ criterion};
\node[align=center] at (-2.25,0) {joint\\ criterion};
\node[align=center] at (0.2,0) {constant data\\ on the slices};
\node[align=center,text=cmag!80!black] at (2.95,0) {$K(\theta),\lambda(\theta)$};
\node[align=center,text=cviolet] at (5.6,0) {$K(\iota),\lambda(\iota)$};
\node[font=\footnotesize,text=cgreen!50!black] at (-5.1,-0.55) {\cref{thm:constant}};
\node[font=\footnotesize,text=cmag!80!black] at (2.95,-0.6) {\cref{thm:criterion}};
\node[font=\footnotesize,text=cviolet] at (5.6,-0.6) {\cref{sec:first-order}};
\end{tikzpicture}
\caption{The nested families of sufficient conditions. Each criterion contains the previous one: block decomposition, joint Gram decomposition, constant multipliers tested on each set of constant $\theta$, multipliers depending on the scale-invariant ratio $\theta$, and finally multipliers depending on the first-order invariants $\iota=(\theta,\alpha_A,\alpha_B,\alpha_C)$.}
\label{fig:hierarchy}
\end{figure}
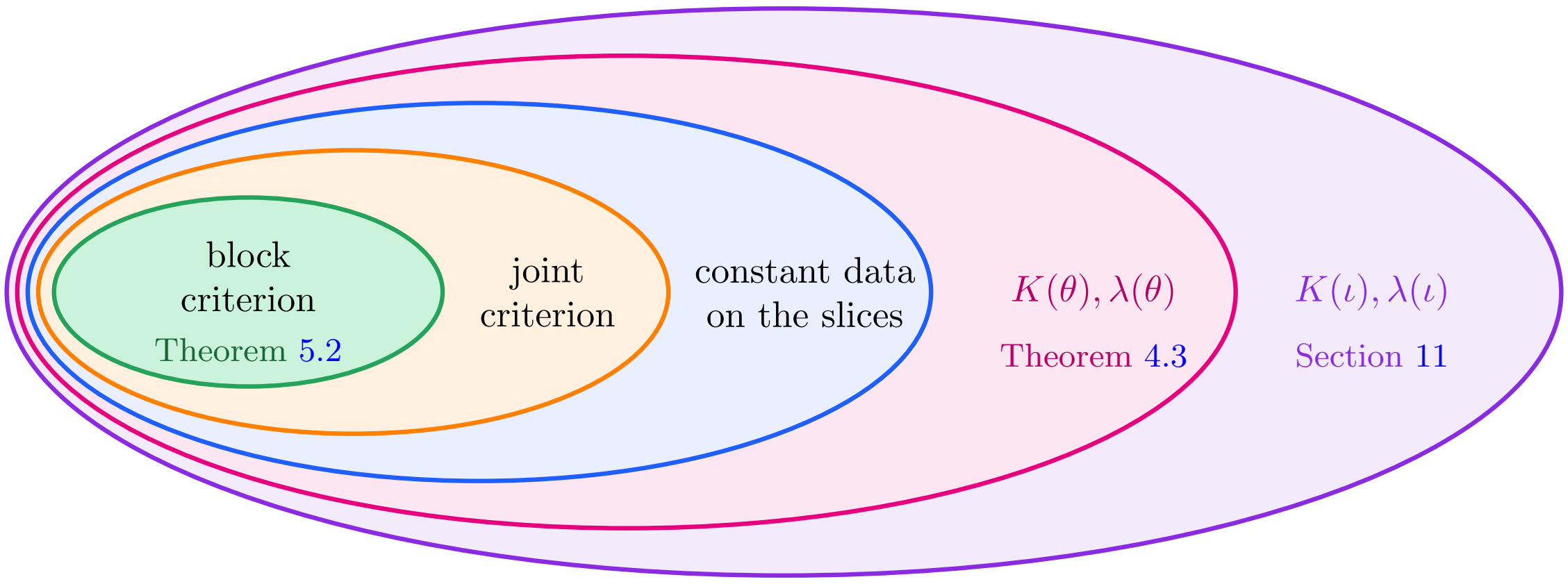

The inclusions between the criteria obtained so far are summarized in \cref{fig:hierarchy}.

\subsection{An obstruction to exact cancellation of the sources}
One may ask whether a constant $K$ of rank one can make all source terms disappear, leaving only gradient terms and the flux. At the critical point $(N,p,q)=(5,5,17/13)$, where $\frac16+\frac{13}{30}=\frac35=\frac{N-2}N$, consider
\[
v_0=\Bigl(\frac56,\frac{13}6,\frac56,-5,\frac{13}6\Bigr)^T,\qquad K=v_0v_0^T .
\]

\begin{proposition}\label{prop:rankone}
For $(N,p,q)=(5,5,17/13)$ and $K=v_0v_0^T$ there are no real $r,s$ and no $\lambda\in\R^4$ such that the coefficients $c_1,\ldots,c_9$ of all monomials containing $F$ or $G$ vanish simultaneously.
\end{proposition}
\begin{proof}
Here $\nu=\frac45$, $k_{11}=\frac{25}{36}$, $k_{12}=\frac{65}{36}$, $k_{22}=\frac{169}{36}$, $k_{13}=\frac{25}{36}$, $k_{14}=-\frac{25}6$, $k_{23}=\frac{65}{36}$, $k_{25}=\frac{169}{36}$. By the formulas of \cref{sec:theta}, $c_1=c_2=c_3=0$ forces
\[
\lambda_1=-\nu k_{11}=-\frac59,\qquad \lambda_4=-\nu k_{22}=-\frac{169}{45},\qquad \lambda_2+\lambda_3=-2\nu k_{12}=-\frac{26}9 .
\]
Put $\lambda_2=t$, so that $\lambda_3=-\frac{26}9-t$. Then
\[
c_4=\tfrac12\bigl(3r-\tfrac{16}5\bigr)\tfrac{25}{36}-\tfrac75\cdot\tfrac{25}{36}-\tfrac59(r-2)=\tfrac{35}{72}(r-2),
\]
and in the same way $c_9=\frac{1183}{360}(s-2)$. Hence $c_4=c_9=0$ forces $r=s=2$. For these values
\[
c_5=2k_{11}+4k_{12}-\tfrac25k_{14}-2k_{23}+7\lambda_1+\lambda_2=t+\tfrac{25}9,
\]
and similarly $c_7=-\frac{30}{13}t$. The two cannot vanish together.
\end{proof}

\Cref{prop:rankone} concerns only this rank-one construction; it says nothing about the general criterion. It is consistent, however, with \cref{prop:calibration} below: on the hyperbola the multipliers are forced to vanish along entire solutions, and a cancellation as rigid as the one attempted here leaves no room for that.

\section{Semidefinite multipliers and the limiting weight}\label{sec:semidefinite}
In this section the multipliers are again constant, and we use the notation of \cref{sec:constant}: $\mathcal S=\sum k_{ij}E_i:E_j$, $\mathcal P=-\sum k_{ij}R_{ij}+\sum\lambda_jZ_j$ and $\mathcal V=\sum k_{ij}V_{ij}-\sum\lambda_jY_j$, so that $W(\mathcal S+\mathcal P)=-\operatorname{div}(W\mathcal V)$ by \eqref{eq:master}. \Cref{thm:constant} requires $K\geq\tau I_5$, which controls each Hessian separately. Here we allow $K$ to be singular. What we require is a lower bound for the sum $\mathcal S+\mathcal P$ on all admissible jets, and positive semidefiniteness of $K$ is then enough to control the flux. We write $K\succeq0$ if $y^TKy\geq0$ for every $y\in\R^5$.

\begin{definition}\label{def:joint-coercive}
Fix $N,p,q,r,s$. Constant data $(K,\lambda)$ with $K\succeq0$ are \emph{jointly coercive} if there is $c_0>0$ such that
\begin{equation}\label{eq:joint-coercive}
\mathcal S+\mathcal P\geq c_0\bigl(F^2+G^2+A^2+B^2\bigr)
\end{equation}
for all $F,G\geq0$, all $a,b\in\R^N$ and all symmetric trace-free $N\times N$ matrices $H^\circ,J^\circ$. Here $A=|a|^2$, $B=|b|^2$, $C=a\cdot b$, and the tensors $E_1,\ldots,E_5$ are formed from these data as in \cref{sec:basic}.
\end{definition}

At each point of $\Omega$ the jet of a positive solution is one of the data allowed in \cref{def:joint-coercive}. So \eqref{eq:joint-coercive} holds along every positive solution. The polynomial $\mathcal P$ need not be nonnegative by itself.

\begin{theorem}\label{thm:semidefinite}
Let $(K,\lambda)$ be jointly coercive, and let $u,v$ be positive classical solutions of $-\Delta u=v^p$, $-\Delta v=u^q$ in an open set $\Omega\subset\R^N$. Then for every integer $k\geq4$ there is a constant $C_*$, depending only on $N,p,q,r,s,k,c_0,K,\lambda$, such that
\begin{equation}\label{eq:coercive-sd}
\int_\Omega\eta^kW(\mathcal S+\mathcal P)\,dx\leq C_*\int_\Omega W\eta^{k-4}|\nabla\eta|^4\,dx
\end{equation}
for every $\eta\in C^\infty_c(\Omega)$ with $0\leq\eta\leq1$. If moreover $\Omega=\R^N$, $r,s\geq0$, $r+s>0$ and $\alpha r+\beta s\geq N-4$, then \eqref{eq:LE} has no positive classical solution.
\end{theorem}

The proof rests on two lemmas. The first is the Cauchy--Schwarz inequality for a semidefinite form, applied to tensors.

\begin{lemma}\label{lem:bilinear}
If $K\succeq0$ and $E_1,\ldots,E_5$ are real matrices of the same size, then
\[
\sum_{i=1}^5\Bigl|\sum_{j=1}^5k_{ij}E_j\Bigr|^2\leq\operatorname{tr}(K)\sum_{i,j=1}^5k_{ij}E_i:E_j .
\]
\end{lemma}
\begin{proof}
For $x,y\in\R^5$ the nonnegativity of $(x+ty)^TK(x+ty)$ for every real $t$ gives $(x^TKy)^2\leq(x^TKx)(y^TKy)$. With $x$ the $i$-th coordinate vector this reads $((Ky)_i)^2\leq k_{ii}\,y^TKy$. Summing over $i$ gives $|Ky|^2\leq\operatorname{tr}(K)\,y^TKy$. We apply this to the vector $y=((E_1)_{mn},\ldots,(E_5)_{mn})$ for each pair of indices $(m,n)$, and sum.
\end{proof}

\begin{lemma}\label{lem:flux-sd}
Let $(K,\lambda)$ be jointly coercive and put $\mathcal T=\mathcal S+\mathcal P$. Along every positive solution,
\[
|\mathcal V|\leq C\,\mathcal T^{3/4},
\]
where $C$ depends only on $N,p,q,r,s,c_0,K,\lambda$.
\end{lemma}
\begin{proof}
Put $h=A+B$. Since $C^2\leq AB$, every monomial of $\mathcal P$ is bounded by a multiple of $F^2+G^2+A^2+B^2$, so $|\mathcal P|\leq C_1(F^2+G^2+A^2+B^2)\leq(C_1/c_0)\mathcal T$ by \eqref{eq:joint-coercive}. Hence
\begin{equation}\label{eq:S-control}
0\leq\mathcal S=\mathcal T-\mathcal P\leq(1+C_1/c_0)\,\mathcal T .
\end{equation}
Write $K=\bigl(\begin{smallmatrix}M&L\\L^T&D\end{smallmatrix}\bigr)$ as in \cref{prop:schur}, $\mathcal H=(E_1,E_2)$ and $\mathcal Q=(E_3,E_4,E_5)$. Since $|\mathcal Q|\leq C_Nh$, \cref{lem:bilinear} gives
\[
|M\mathcal H|\leq\Bigl|\Bigl(\sum_jk_{ij}E_j\Bigr)_{i=1,2}\Bigr|+|L\mathcal Q|\leq\sqrt{\operatorname{tr}(K)\,\mathcal S}+C_2h .
\]
By the definitions of $D_{ij}$ and $V_{ij}$ in \cref{sec:basic}, and since $Ha=H^\circ a+\frac1N\delta_1a$, the part of $\mathcal V$ that contains $H^\circ$ or $J^\circ$ is $-(M\mathcal H)_1a-(M\mathcal H)_2b$. All the other terms of $\mathcal V$ are linear combinations of $Fa,Fb,Ga,Gb$, of $\delta_1a,\delta_1b,\delta_2a,\delta_2b$ and of cubic expressions in $a,b$, with $|\delta_1|\leq F+A$ and $|\delta_2|\leq G+B$. Therefore
\[
|\mathcal V|\leq C_3\bigl[\mathcal S^{1/2}h^{1/2}+(F+G)h^{1/2}+h^{3/2}\bigr].
\]
Finally $F+G\leq C\mathcal T^{1/2}$ and $h\leq C\mathcal T^{1/2}$ by \eqref{eq:joint-coercive}, and \eqref{eq:S-control} bounds $\mathcal S$ by a multiple of $\mathcal T$.
\end{proof}

\begin{proof}[Proof of \cref{thm:semidefinite}]
By \eqref{eq:master} with $\phi=\eta^k$ and \cref{lem:flux-sd},
\[
\int\eta^kW\mathcal T\,dx\leq kC\int\bigl(\eta^kW\mathcal T\bigr)^{3/4}W^{1/4}\eta^{k/4-1}|\nabla\eta|\,dx .
\]
Young's inequality with exponents $4/3$ and $4$, and absorption of half of the left-hand side, give \eqref{eq:coercive-sd}. Since $\mathcal T\geq c_0(F^2+G^2)$, \eqref{eq:coercive-sd} implies \eqref{eq:cutoff-hyp}, and \cref{lem:cutoff} gives the conclusion.
\end{proof}

\subsection{Elimination of the Hessians}
The Hessians enter \eqref{eq:joint-coercive} only through $\mathcal S$, and they can be eliminated exactly. Let $K\succeq0$, with blocks $M,L,D$ as above. Write $M=O\operatorname{diag}(\mu_1,\mu_2)O^T$ with $O$ orthogonal and $\mu_i\geq0$, and let $M^\dagger=O\operatorname{diag}(\mu_1^\dagger,\mu_2^\dagger)O^T$, where $\mu^\dagger=\mu^{-1}$ if $\mu>0$ and $\mu^\dagger=0$ if $\mu=0$. This pseudo-inverse does not depend on the diagonalization. Put
\[
D_0=D-L^TM^\dagger L,\qquad
\widehat{\mathcal P}=\mathcal P+\sum_{i,j=1}^3(D_0)_{ij}R_{i+2,j+2},
\]
where the $R_{ij}$, $i,j\geq3$, are the explicit quadratic forms in $(A,C,B)$ of \cref{lem:reduction}. Let
\[
\mathcal C=\bigl\{(F,G,A,C,B)\in\R^5:\ F,G,A,B\geq0,\ C^2\leq AB\bigr\}
\]
be the cone of admissible values.

\begin{proposition}\label{prop:singular-schur}
Let $N\geq2$ and $K\succeq0$. Then $(K,\lambda)$ is jointly coercive if and only if
\begin{equation}\label{eq:strict-cone}
\widehat{\mathcal P}(z)>0\qquad\hbox{for every }z\in\mathcal C\setminus\{0\}.
\end{equation}
\end{proposition}
\begin{proof}
If $x\in\ker M$ and $y\in\R^3$, the nonnegativity of $(tx,y)^TK(tx,y)$ for all real $t$ gives $x^TLy=0$. Thus the columns of $L$ lie in the range of $M$, and $MM^\dagger L=L$. Completing the square with the bilinear form $T:S$ gives
\[
\mathcal S=\sum_{i,j=1}^2M_{ij}\bigl(\mathcal H+M^\dagger L\mathcal Q\bigr)_i:\bigl(\mathcal H+M^\dagger L\mathcal Q\bigr)_j+\sum_{i,j=1}^3(D_0)_{ij}\,\mathcal Q_i:\mathcal Q_j .
\]
The same computation for scalar vectors, with $x=-M^\dagger Ly$, shows that $D_0\succeq0$. The tensors in $\mathcal Q$ are symmetric and trace-free, so the choice $\mathcal H=-M^\dagger L\mathcal Q$ is allowed in \cref{def:joint-coercive}. Since $\mathcal Q_i:\mathcal Q_j=R_{i+2,j+2}$ pointwise, the minimum of $\mathcal S+\mathcal P$ over the Hessians is exactly $\widehat{\mathcal P}(F,G,A,C,B)$.

Every triple with $A,B\geq0$ and $C^2\leq AB$ is realized by two vectors of $\R^N$: if $A>0$ take $a=\sqrt A\,e_1$ and $b=(C/\sqrt A)e_1+\sqrt{B-C^2/A}\,e_2$, and if $A=0$ take $a=0$, $b=\sqrt B\,e_1$. Hence joint coercivity is equivalent to $\widehat{\mathcal P}\geq c_0(F^2+G^2+A^2+B^2)$ on $\mathcal C$. The set $\{z\in\mathcal C:F^2+G^2+A^2+B^2=1\}$ is compact, because $C^2\leq AB$. Under \eqref{eq:strict-cone} the continuous function $\widehat{\mathcal P}$ has a positive minimum on it, and homogeneity gives \eqref{eq:joint-coercive}. The converse is immediate.
\end{proof}

A convenient sufficient condition is a Gram decomposition \eqref{eq:joint} with semidefinite matrices.

\begin{corollary}\label{cor:gram-sd}
Let $r,s\geq0$, $r+s>0$, and $K\succeq0$. Suppose that $\mathcal P$ has a decomposition \eqref{eq:joint} with
\[
\mathsf N\succeq0,\qquad \mathsf R_F,\mathsf R_G\succeq0,\qquad \kappa_0\geq0,\qquad \ker\mathsf N\cap\mathcal C=\{0\}.
\]
If $\alpha r+\beta s\geq N-4$, then \eqref{eq:LE} has no positive classical solution in $\R^N$.
\end{corollary}
\begin{proof}
On $\mathcal C$ the terms $F(a,b)\cdot\mathsf R_F(a,b)$, $G(a,b)\cdot\mathsf R_G(a,b)$ and $\kappa_0(AB-C^2)$ are nonnegative, as in the proof of \cref{thm:criterion}, and $\mathcal S\geq0$. For a semidefinite matrix, $z^T\mathsf Nz=0$ if and only if $\mathsf Nz=0$, so $z^T\mathsf Nz>0$ on $\mathcal C\setminus\{0\}$. By compactness, as above, $z^T\mathsf Nz\geq c(F^2+G^2+A^2+B^2)$ on $\mathcal C$. Hence $(K,\lambda)$ is jointly coercive, and \cref{thm:semidefinite} applies.
\end{proof}

\Cref{cor:gram-sd} contains \cref{thm:constant} (\cref{fig:hierarchy}), and extends it in three ways: $K$ and $\mathsf N$ may be singular, and the limiting weight $\alpha r+\beta s=N-4$ is allowed. For instance, the singular matrix $\mathsf N=\operatorname{diag}(1,1,1,0,1)$ satisfies the kernel condition, since $C^2\leq AB\leq\frac12(A^2+B^2)$ gives $z^T\mathsf Nz\geq\frac23|z|^2$ on $\mathcal C$. Some coercivity is indispensable, however: the choice $K=0$, $\lambda=0$ gives $\mathcal P=0$ and the empty identity $0=0$.

\begin{remark}[Relation with the identities of Lu and Zhang]\label{rem:LuZhang}
The vector fields of \cite[Lemma~3.3]{LuZhang2026} are special cases of the fields $\mathcal V$ of this paper. For real $r,k,b,c$ they consider, with $X=\nabla u$ and $Y=\nabla v$,
\[
J_u=u^rD^2u\,X+\Bigl(k-\frac r2\Bigr)u^{r-1}|X|^2X+\Bigl(\frac1N-b\Bigr)u^rv^pX+c\,u^{r+1}v^{p-1}Y .
\]
Since $X=u\,a$, $D^2u=u(H+a\otimes a)$ and $\Delta f=-F-A$, a direct computation gives $J_u=-u^{r+2}\mathcal V$, where $\mathcal V$ is the field of \eqref{eq:master} with the weight exponents $(r+2,0)$, so that $W=u^{r+2}$, and with the data
\[
k_{11}=1,\qquad k_{13}=k_{31}=1+k,\qquad k_{33}=(1+k)^2,\qquad \lambda=\Bigl(\frac1N-b-1,\ c,\ 0,\ 0\Bigr),
\]
all other $k_{ij}$ being zero. The entry $k_{33}$ does not change $\mathcal V$, because $V_{33}=0$. We have also checked this symbolically. The terms of their identity correspond to ours as follows.
\begin{itemize}
\item Their trace-free square is $u^r|(D^2u+\frac kuX\otimes X)^\circ|^2=W|E_1+(1+k)E_3|^2$, the tensor part $\mathcal S$ of the rank-one matrix $K$ above.
\item Their Picone square is $c(p-1)u^{r+1}v^{p-2}|Y-\theta\frac vuX|^2=W\,F\,|b-\theta a|^2$, multiplied by $c(p-1)$. This is the term $F\,(a,b)\cdot\mathsf R_F(a,b)$ of \eqref{eq:joint} with the rank-one matrix $\mathsf R_F=c(p-1)\bigl(\begin{smallmatrix}\theta^2&-\theta\\-\theta&1\end{smallmatrix}\bigr)$.
\item The remaining terms $u^{r-2}|X|^4$, $u^rv^{2p}$ and $u^{r+q+1}v^{p-1}$ are $W A^2$, $W F^2$ and $W FG$.
\end{itemize}
Each component identity of \cite{LuZhang2026} is therefore a semidefinite certificate in the sense of this section, with $K$ and $\mathsf R_F$ of rank one, and the same holds for $J_v$.

Their argument goes beyond the single-weight identities of this paper in two respects. First, they add $J_u$ and $\omega J_v$, whose weights $u^{r+2}$ and $v^{s+2}$ are different but have the same scaling degree. The identities of \cref{sec:basic} use one weight $u^rv^s$, and sums of identities with several weights of equal degree are a natural extension. Second, the coupling terms are controlled through the ratio $\rho=v^{p+1}/u^{q+1}=F/G=\theta/(1-\theta)$, which is the scale-invariant variable of \cref{sec:theta}. Since their weights have negative exponents, the final step uses a local $L^1$ bound and the Gagliardo--Nirenberg inequality in place of \cref{lem:cutoff}.
\end{remark}

\begin{remark}\label{rem:corners-sd}
For fixed $K\succeq0$, $\lambda$, $r,s$, the polynomial $\mathcal P_{p,q}$ is affine in $(p,q)$ and $\mathcal S$ does not depend on $(p,q)$. If $(K,\lambda)$ is jointly coercive at the four corners of a rectangle $[P_0,P]\times[Q_0,Q]$, $1\leq P_0<P$, $1\leq Q_0<Q$, it is therefore jointly coercive at every point of it, with the smallest of the four constants. If moreover $\alpha r+\beta s\geq N-4$ at $(P,Q)$, the monotonicity of $d$ and \cref{thm:semidefinite} exclude positive solutions for every $(p,q)$ in the rectangle with $pq>1$. This is the semidefinite form of \cref{prop:corners}.
\end{remark}

\subsection{A rank-two example}
The following example shows that a singular $K$ can be enough. It lies inside the region of \cite{deFigueiredoFelmer}, since $1+\frac5{2N}<\frac{N+2}{N-2}$, and is given only to illustrate the criterion.

\begin{figure}[t]
\centering
\begin{tikzpicture}[declare function={crit(\x)=(\x+6)/(4*\x-1);}]
\begin{axis}[width=0.62\linewidth,height=0.62\linewidth,xmin=1,xmax=2.6,ymin=1,ymax=2.6,
  xlabel={$p$},ylabel={$q$},axis lines=left,font=\small,clip=true]
\addplot[fill=cpink,draw=none,domain=1:2.6,samples=200,forget plot] {min(crit(x),2.6)} -- (axis cs:2.6,2.6) -- (axis cs:1,2.6) -- cycle;
\addplot[fill=black!15,draw=black!50] coordinates {(1,1) (1.5,1) (1.5,1.5) (1,1.5)} --cycle;
\addplot[fill=corange!80,draw=black] coordinates {(1,1) (1.25,1) (1.25,1.25) (1,1.25)} --cycle;
\addplot[cmag,very thick,domain=1:2.6,samples=200] {crit(x)};
\draw[-{Stealth}] (axis cs:1.75,1.1) node[right,font=\footnotesize]{\cref{prop:rank-two}} -- (axis cs:1.2,1.12);
\node[font=\footnotesize,align=center] at (axis cs:1.36,1.4) {known \cite{deFigueiredoFelmer}};
\node[font=\footnotesize] at (axis cs:2.2,2.35) {supercritical};
\node[font=\footnotesize,text=cmag,anchor=west] at (axis cs:1.75,1.6) {critical hyperbola};
\node[font=\footnotesize,align=center] at (axis cs:1.75,1.32) {subcritical};
\end{axis}
\end{tikzpicture}
\caption{\Cref{prop:rank-two} for $N=10$. Orange: the square $1\leq p,q\leq1+\frac5{2N}=\frac54$, where the rank-two data are jointly coercive. Gray: the square $\max\{p,q\}<\frac{N+2}{N-2}=\frac32$ of \cite{deFigueiredoFelmer}, which contains it. Magenta: the critical hyperbola $\frac1{p+1}+\frac1{q+1}=\frac45$; pink: the supercritical side. The example is not new; it shows that a singular matrix $K$ can already give nonexistence.}
\label{fig:rank-two}
\end{figure}
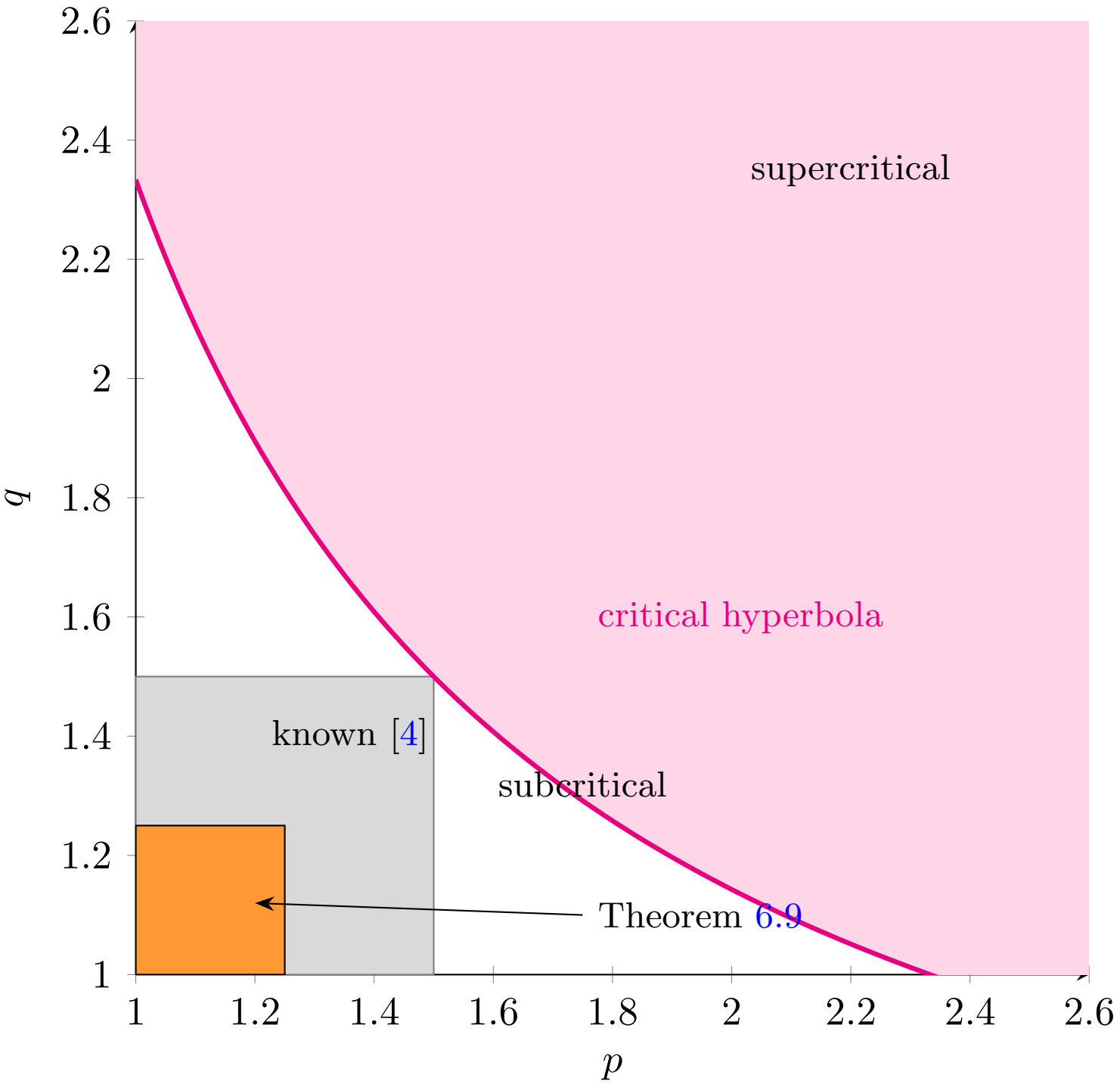

\begin{proposition}\label{prop:rank-two}
Let $N\geq3$ and $1\leq p,q\leq1+\frac5{2N}$, $pq>1$. Then the data $r=s=1$,
\[
K=\operatorname{diag}(1,1,0,0,0),\qquad \lambda=\bigl(-1,\tfrac t2,\tfrac t2,-1\bigr),\qquad t=\tfrac1N,
\]
are jointly coercive, and \eqref{eq:LE} has no positive classical solution in $\R^N$.
\end{proposition}
\begin{proof}
Here $\mathcal S=|H^\circ|^2+|J^\circ|^2\geq0$, and substitution in the formulas of \cref{sec:basic} gives
\begin{align*}
\mathcal P={}&t(F^2+G^2-FG)+t(A^2+B^2)\\
&+F\bigl[(\tfrac12+2t)A-pC+(\tfrac12+\tfrac{pt}2)B\bigr]+G\bigl[(\tfrac12+\tfrac{qt}2)A-qC+(\tfrac12+2t)B\bigr].
\end{align*}
Indeed, with these weights,
\begin{align*}
R_{11}&=(1-t)F^2+(\tfrac12-2t)FA-FC-\tfrac12GA-tA^2,\\
R_{22}&=(1-t)G^2+(\tfrac12-2t)GB-GC-\tfrac12FB-tB^2,
\end{align*}
and $Z_1=-F^2-FA+(p+1)FC$, $Z_2=-FG+pFB$, $Z_3=-FG+qGA$, $Z_4=-G^2+(q+1)GC-GB$. For $x\in[1,1+\frac{5t}2]$ consider
\[
\mathsf R(x)=\begin{pmatrix}\frac12+2t&-\frac x2\\[0.5mm]-\frac x2&\frac12+\frac{xt}2\end{pmatrix},\qquad
\det\mathsf R(x)=\bigl(\tfrac12+2t\bigr)\bigl(\tfrac12+\tfrac{xt}2\bigr)-\tfrac{x^2}4 .
\]
The determinant is a concave function of $x$, with values $\frac54t+t^2$ at $x=1$ and $\frac1{16}t^2+\frac52t^3$ at $x=1+\frac{5t}2$. It is therefore positive on the whole interval, and $\mathsf R(x)\succ0$. The first bracket in $\mathcal P$ equals $\sum_\ell(a_\ell,b_\ell)\mathsf R(p)(a_\ell,b_\ell)^T\geq0$, and the second equals $\sum_\ell(b_\ell,a_\ell)\mathsf R(q)(b_\ell,a_\ell)^T\geq0$. Since $F^2+G^2-FG\geq\frac12(F^2+G^2)$, we obtain $\mathcal S+\mathcal P\geq\frac t2(F^2+G^2+A^2+B^2)$. Finally $d=\alpha+\beta$ decreases in each exponent, and at $p=q=1+\frac5{2N}$ it equals $\frac{8N}5>N-4$. \Cref{thm:semidefinite} applies.
\end{proof}

\section{Dependence on the exponents}\label{sec:structure}
In this section $N\geq3$ and the weights $r,s\geq0$ are fixed. We use the notation of \cref{sec:criterion}, and we write $q_c(p)$ for the critical exponent on the line of fixed $p$, defined by $1/(p+1)+1/(q_c+1)=(N-2)/N$.

\begin{lemma}\label{lem:affine}
For fixed data $\mathsf X$ the matrices $\Keff(\theta)$ and $\mathsf M(\theta)$ depend affinely on $(p,q)$, for every $\theta\in[0,1]$. The set $\Sigma(\mathsf X)$ of the pairs $(p,q)\in(1,\infty)^2$ at which $\mathsf X$ is admissible with some positive margin is convex and open.
\end{lemma}
\begin{proof}
By the last remark of \cref{sec:theta}, all $c_m$ and $\varphi_m$, as well as $\Psi$, are affine in $(p,q)$, and so are the $\sigma_i$. The matrices $\mathsf R,\kappa$ do not depend on $(p,q)$. If $\mathsf X$ is admissible at two pairs with margins $\tau_1,\tau_2$, it is admissible on the segment joining them with margin $\min\{\tau_1,\tau_2\}$. Openness follows from the continuity of the entries in $(p,q)$, uniformly in $\theta$, since $[0,1]$ is compact.
\end{proof}

\begin{proposition}\label{prop:rigidity}
Let $\mathsf X$ be data with $\Sigma(\mathsf X)\neq\emptyset$. Then the closure of $\Sigma(\mathsf X)$ contains at most one point $(p,q_c(p))$ of the critical hyperbola at which $\alpha r+\beta s>N-4$.
\end{proposition}
\begin{proof}
Suppose that $P_1\neq P_2$ are two such points, and fix $P_0\in\Sigma(\mathsf X)$. The function $q_c(p)=1/g(p)-1$, with $g(p)=(N-2)/N-1/(p+1)$ positive and strictly concave, is strictly convex. Hence every point $M_t=(1-t)P_1+tP_2$, $0<t<1$, lies strictly on the supercritical side. Choose $t$ so small that $d(M_t)>N-4$. Since $\Sigma(\mathsf X)$ is open and convex and $M_t$ belongs to its closure, every point $(1-\varepsilon)M_t+\varepsilon P_0$ with $0<\varepsilon\leq1$ belongs to $\Sigma(\mathsf X)$. For $\varepsilon$ small this point is still supercritical, with $d>N-4$. \Cref{thm:criterion} then excludes positive solutions there, against the existence of positive radial entire solutions for supercritical pairs \cite{Mitidieri1993,SerrinZou1998}.
\end{proof}

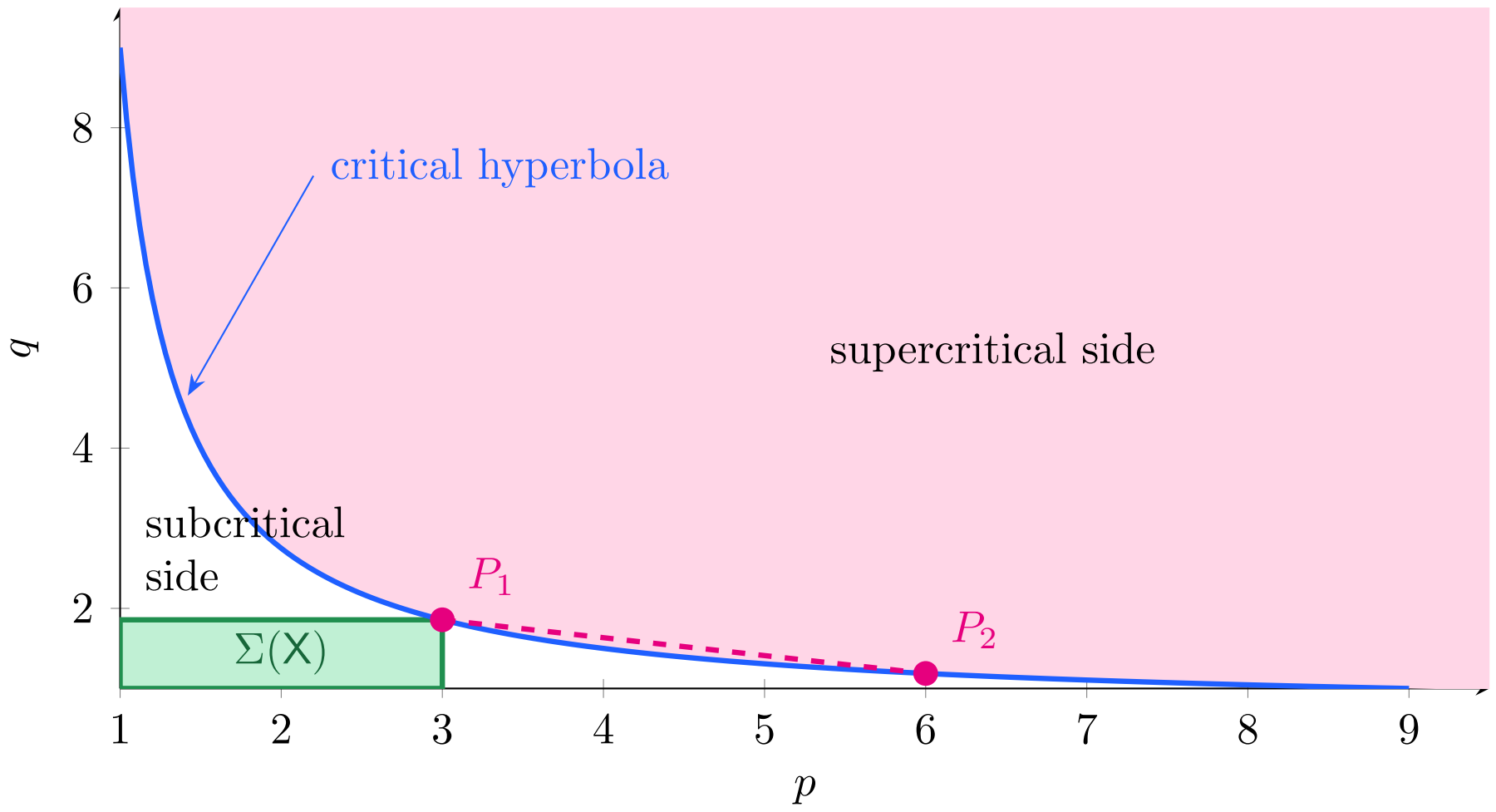
\begin{figure}[t]
\centering
\begin{tikzpicture}
\begin{axis}[width=0.78\linewidth,height=7cm,xmin=1,xmax=9.5,ymin=1,ymax=9.5,
  xlabel={$p$},ylabel={$q$},axis lines=left,font=\small,clip=true]
\addplot[draw=none,fill=cpink,domain=1:9.5,samples=200] {min(9.5,1/(3/5-1/(x+1))-1)} -- (axis cs:9.5,9.5) -- (axis cs:1,9.5) -- cycle;
\addplot[fill=cgreen!30,draw=cgreen!70!black,very thick] coordinates {(1,1) (3,1) (3,{1/(3/5-1/4)-1}) (1,{1/(3/5-1/4)-1}) (1,1)};
\addplot[cblue,very thick,domain=1:9,samples=200] {1/(3/5-1/(x+1))-1};
\addplot[cmag,very thick,dashed] coordinates {(3,{1/(3/5-1/4)-1}) (6,{1/(3/5-1/7)-1})};
\addplot[only marks,mark=*,mark size=2.6pt,cmag] coordinates {(3,{1/(3/5-1/4)-1}) (6,{1/(3/5-1/7)-1})};
\node[cmag,anchor=south west,font=\small] at (axis cs:3.05,{1/(3/5-1/4)-1+0.1}) {$P_1$};
\node[cmag,anchor=south west,font=\small] at (axis cs:6.05,{1/(3/5-1/7)-1+0.1}) {$P_2$};
\node[cgreen!50!black,font=\small] at (axis cs:2,1.45) {$\Sigma(\mathsf X)$};
\node[cblue,font=\small,anchor=west] at (axis cs:2.2,7.5) {critical hyperbola};
\draw[cblue,-{Stealth}] (axis cs:2.2,7.4) -- (axis cs:1.42,{1/(3/5-1/2.42)-1+0.3});
\node[font=\small,anchor=west] at (axis cs:5.3,5.2) {supercritical side};
\node[font=\small,anchor=west,align=left] at (axis cs:1.05,2.75) {subcritical\\ side};
\end{axis}
\end{tikzpicture}
\caption{\Cref{prop:rigidity} for $N=5$. The set $\Sigma(\mathsf X)$ of exponents covered by one fixed set of multipliers is convex. It may touch the critical hyperbola at one point $P_1$, but not at two: the chord from $P_1$ to $P_2$ lies on the supercritical side, where positive radial entire solutions exist.}
\label{fig:rigidity}
\end{figure}

Thus a single set of multipliers can touch the critical hyperbola at no more than one point, and a construction reaching the hyperbola along an arc must use multipliers depending on $(p,q)$. On a line of fixed $p$ the situation is more favourable.

\begin{proposition}\label{prop:segment}
Fix $p>1$ and assume $\alpha r+\beta s>N-4$ at $(p,q_c(p))$. Let $\mathsf X_0=(K,\lambda,\mathsf R_0,\kappa_0)$ be admissible at $(p,q_0)$, $q_0<q_c(p)$, with positive margin, and let $\mathsf X_1=(K,\lambda,\mathsf R_1,\kappa_1)$, with the same $K$ and $\lambda$, be admissible at $(p,q_c(p))$ with margin zero. Then \eqref{eq:LE} has no positive classical solution for every $q\in[q_0,q_c(p))$.
\end{proposition}
\begin{proof}
For $q\in[q_0,q_c)$ put $s_q=(q_c-q)/(q_c-q_0)\in(0,1]$, $\mathsf R=s_q\mathsf R_0+(1-s_q)\mathsf R_1$ and $\kappa=s_q\kappa_0+(1-s_q)\kappa_1$. By \cref{lem:affine}, the matrices $\Keff$ and $\mathsf M$ at $(p,q)$ are the corresponding convex combinations of those at $(p,q_0)$ and $(p,q_c)$. They are therefore bounded below by $s_q$ times a positive definite matrix, uniformly in $\theta$. Moreover $\partial_qd=-2(p+1)(pr+s)/(pq-1)^2\leq0$, so $d(p,q)\geq d(p,q_c)>N-4$. \Cref{thm:criterion} applies.
\end{proof}

The hypothesis that the same $K,\lambda$ serve both endpoints can be removed at the price of a condition on a third matrix. For data $\mathsf X_0$ at $q_0$ and $\mathsf X_1$ at $q_c$ we use $(1-z)\mathsf X_0+z\mathsf X_1$ at $q(z)=(1-z)q_0+zq_c$, $z\in[0,1]$. By \cref{lem:affine} each of $\Keff$ and $\mathsf M$ becomes a polynomial of degree at most two in $z$. Writing it in Bernstein form,
\[
(1-z)^2B_0+2z(1-z)B_1+z^2B_2,
\]
we have $B_0=(\cdot)(\mathsf X_0,q_0)$, $B_2=(\cdot)(\mathsf X_1,q_c)$ and
\[
B_1=2(\cdot)\Bigl(\tfrac12(\mathsf X_0+\mathsf X_1),\tfrac12(q_0+q_c)\Bigr)-\tfrac12(B_0+B_2),
\]
where $(\cdot)$ stands for $\Keff$ or $\mathsf M$.

\begin{proposition}\label{prop:strip}
Fix $p>1$ and assume $\alpha r+\beta s>N-4$ at $(p,q_c(p))$. Suppose that $\mathsf X_0$ satisfies the conditions on $\mathsf R,\kappa$ with positive margin and $\mathsf X_1$ in the weak sense. Suppose also that, for every $\theta\in[0,1]$, the Bernstein coefficients of both $\Keff$ and $\mathsf M$ satisfy $B_0>0$, $B_1\geq0$ and $B_2\geq0$. Then \eqref{eq:LE} has no positive classical solution for every $q\in[q_0,q_c(p))$.
\end{proposition}
\begin{proof}
For $0\leq z<1$ the quadratic family is at least $(1-z)^2B_0$, which is positive definite uniformly in $\theta$, by compactness of $[0,1]$. The affine families $\mathsf R$ and $\kappa$ are nonnegative. As before $d>N-4$ at $q(z)$, and \cref{thm:criterion} applies at every $q(z)$ with $z<1$.
\end{proof}

\begin{figure}[t]
\centering
\begin{tikzpicture}
\begin{axis}[name=left,width=0.47\linewidth,height=6.2cm,xmin=3,xmax=7,ymin=1,ymax=2.6,
  xlabel={$p$},ylabel={$q$},axis lines=left,font=\small]
\addplot[draw=none,fill=cpink,domain=3:7,samples=100] {1/(3/5-1/(x+1))-1} -- (axis cs:7,2.6) -- (axis cs:3,2.6) -- cycle;
\addplot[cblue,very thick,domain=3:7,samples=150] {1/(3/5-1/(x+1))-1};
\addplot[cmag,line width=2.4pt] coordinates {(5,1.12) (5,{1/(3/5-1/6)-1})};
\addplot[only marks,mark=*,mark size=2.8pt,cgreen!70!black] coordinates {(5,1.12)};
\addplot[only marks,mark=o,mark size=3.2pt,very thick,cblue] coordinates {(5,{1/(3/5-1/6)-1})};
\node[anchor=west,font=\footnotesize,cgreen!50!black] at (axis cs:5.12,1.1) {$q_0$, $\mathsf X_0$};
\node[anchor=south west,font=\footnotesize,cblue] at (axis cs:5.1,{1/(3/5-1/6)-1+0.03}) {$q_c(p)$, $\mathsf X_1$};
\node[anchor=east,font=\footnotesize,cmag,align=right] at (axis cs:4.85,1.2) {no positive\\ solutions};
\node[font=\footnotesize,anchor=west] at (axis cs:5.3,2.3) {supercritical};
\end{axis}
\begin{axis}[at={(left.east)},anchor=west,xshift=1.4cm,width=0.45\linewidth,height=6.2cm,
  xmin=0,xmax=1,ymin=0,ymax=1.05,xlabel={$z$},axis lines=left,font=\small,
  legend style={font=\footnotesize,at={(0.5,1.0)},anchor=south,legend columns=3,draw=none}]
\addplot[cgreen!70!black,very thick,domain=0:1,samples=80] {(1-x)^2};
\addplot[corange,very thick,domain=0:1,samples=80] {2*x*(1-x)};
\addplot[cblue,very thick,domain=0:1,samples=80] {x^2};
\legend{$(1-z)^2B_0$,$2z(1-z)B_1$,$z^2B_2$}
\end{axis}
\end{tikzpicture}
\caption{\Cref{prop:segment,prop:strip} for $N=5$, $p=5$. Left: one set of data with positive margin at $q_0$ and one degenerate set at $q_c(p)$, joined linearly, exclude positive solutions on the whole segment $[q_0,q_c(p))$ up to the hyperbola. Right: the Bernstein weights. Since $(1-z)^2>0$ for $z<1$, the conditions $B_0>0$, $B_1\geq0$, $B_2\geq0$ give positivity for every $z<1$.}
\label{fig:segment}
\end{figure}
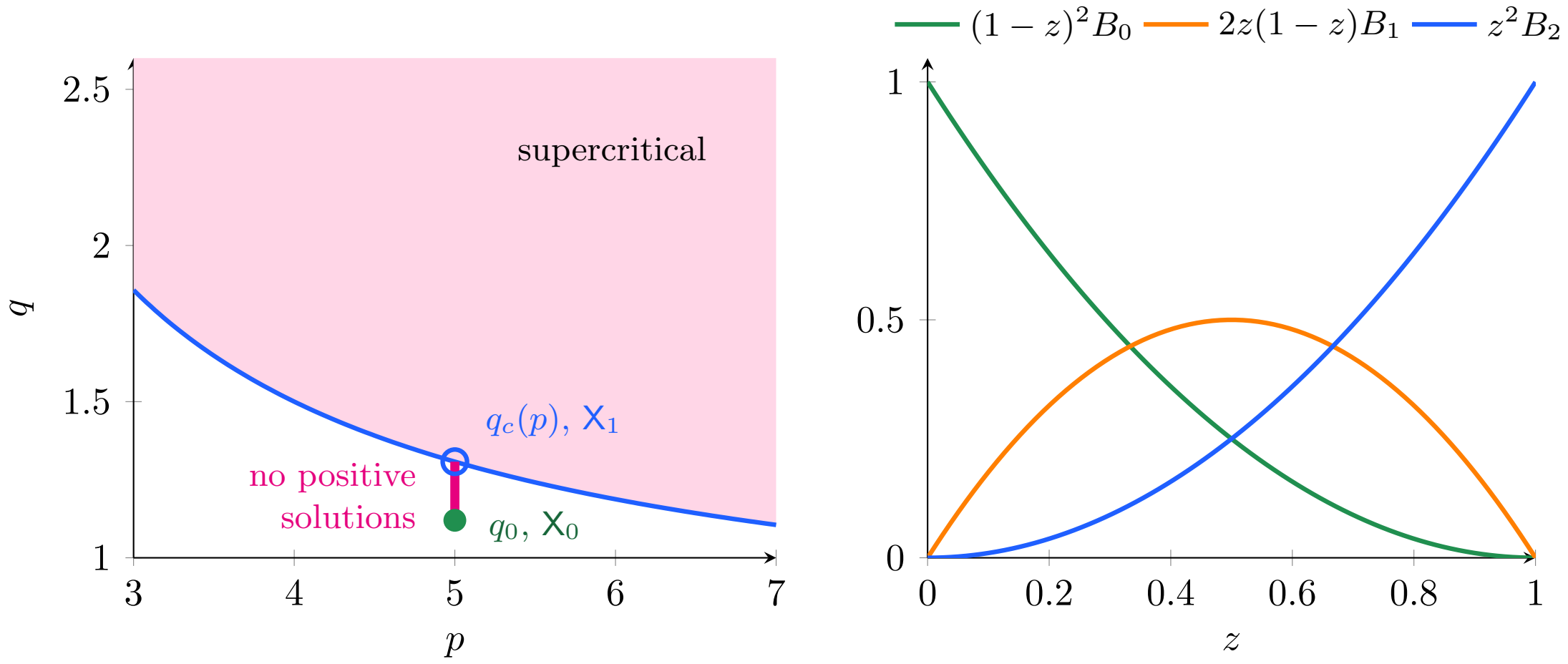

\Cref{prop:segment,prop:strip} reduce the conjecture on the segment $[q_0,q_c(p))$ to two objects: data with positive margin at one interior point, and data admissible with margin zero on the hyperbola, compatible with the first in the sense above. We call the latter a \emph{critical certificate}. The next result shows that a critical certificate is very rigid.

\subsection{Rectangles and strips for constant multipliers}
For constant data the dependence on the exponents is particularly simple. By the formulas of \cref{sec:theta}, the matrices $K$, $M_0$, $M_Q$ and the number $\kappa_0$ do not depend on $(p,q)$. The matrix $M_F$ depends only on $p$: its upper-left entry $c_4$ is independent of $p$, its off-diagonal entry is affine in $p$ with slope $\lambda_1/2$, and its lower-right entry $c_6$ is affine in $p$. Similarly, $M_G$ depends only on $q$: $c_9$ is independent of $q$, the off-diagonal entry has slope $\lambda_4/2$, and $c_7$ is affine in $q$. Hence
\begin{equation}\label{eq:concave}
\frac{d^2}{dp^2}\det M_F=-\frac{\lambda_1^2}2\leq0,\qquad \frac{d^2}{dq^2}\det M_G=-\frac{\lambda_4^2}2\leq0 .
\end{equation}
Moreover
\[
\partial_pd=-\frac{2(q+1)(r+qs)}{(pq-1)^2}\leq0,\qquad \partial_qd=-\frac{2(p+1)(pr+s)}{(pq-1)^2}\leq0
\]
for $r,s\geq0$, so $d$ is nonincreasing in each exponent.

\begin{proposition}\label{prop:rectangle}
Fix $N\geq3$, $r,s\geq0$, constant $K,\lambda$ and $\xi$. Suppose that $K\geq\tau I_5$, $M_0\geq\tau I_2$, $M_Q\geq\tau I_3$ and $\kappa_0\geq0$ for some $\tau>0$. Let $P,Q>1$, suppose that $c_4>0$ and $c_9>0$, and that
\[
\det M_F(1)>0,\quad \det M_F(P)>0,\quad \det M_G(1)>0,\quad \det M_G(Q)>0,
\]
and
\[
\frac{2\{(P+1)r+(Q+1)s\}}{PQ-1}>N-4 .
\]
Then the system has no positive classical solution in $\R^N$ for every pair $1<p\leq P$, $1<q\leq Q$.
\end{proposition}
\begin{proof}
By \eqref{eq:concave}, $\det M_F$ is concave on $[1,P]$ and positive at the endpoints, hence positive on $[1,P]$. Together with $c_4>0$ this gives $M_F(p)>0$ for $p\in[1,P]$. In the same way $M_G(q)>0$ for $q\in[1,Q]$. The remaining conditions do not depend on $(p,q)$. By the monotonicity of $d$, $d(p,q)\geq d(P,Q)>N-4$. \Cref{thm:constant} applies to each pair.
\end{proof}

\begin{proposition}\label{prop:corners}
Fix $N\geq3$, $r,s\geq0$ and constant $K,\lambda$. Regard $\mathcal P=\mathcal P_{p,q}$ as a polynomial in the formal variables $F,G,A,C,B$; its coefficients are affine in $(p,q)\in\R^2$. Let $1\leq P_0<P$, $1\leq Q_0<Q$, and suppose that at each of the four corners of $[P_0,P]\times[Q_0,Q]$ there is a decomposition \eqref{eq:joint} with $\mathsf N\geq\tau I_5$, $\mathsf R_F,\mathsf R_G\geq0$ and $\kappa_0\geq0$, the decompositions being allowed to differ from corner to corner. Suppose also that $K\geq\tau I_5$ and that $\alpha r+\beta s>N-4$ at $(P,Q)$. Then the system has no positive classical solution in $\R^N$ for every pair $(p,q)\in[P_0,P]\times[Q_0,Q]$ with $p,q>1$.
\end{proposition}
\begin{proof}
Every point of the rectangle is a convex combination of the corners with weights depending only on $(p,q)$; for bilinear interpolation these weights are nonnegative and sum to one. Since the coefficients of $\mathcal P_{p,q}$ are affine in $(p,q)$, the same combination of the four corner decompositions is a decomposition \eqref{eq:joint} at $(p,q)$. Its matrices are convex combinations of the corner matrices, so they satisfy the same inequalities. The corners with $p=1$ or $q=1$ enter only through these polynomial identities, never through the exponents $\alpha,\beta$. Finally $d(p,q)\geq d(P,Q)>N-4$ by monotonicity, and \cref{thm:constant} applies.
\end{proof}

The next statement joins two sets of constant data along a segment of exponents. Let $(p_0,q_0)$ and $(p_1,q_1)$ be two pairs with $p_0,q_0,p_1,q_1>1$, and let $(K^{(0)},\lambda^{(0)})$ and $(K^{(1)},\lambda^{(1)})$ be two sets of constant multipliers. For $t\in[0,1]$ put
\[
(p(t),q(t))=(1-t)(p_0,q_0)+t(p_1,q_1),\qquad (K(t),\lambda(t))=(1-t)(K^{(0)},\lambda^{(0)})+t(K^{(1)},\lambda^{(1)}).
\]
The parameter $t$ is constant in space. Then $K(t)$ is affine in $t$, while the coefficients $c_m(t)$, which are bilinear in the multipliers and in $(p,q)$, are polynomials of degree at most two in $t$. For a polynomial matrix $X(t)$ of degree at most two and an interval $[t_a,t_b]\subset[0,1]$, put $z=(t-t_a)/(t_b-t_a)$ and
\[
B_0=X(t_a),\qquad B_2=X(t_b),\qquad B_1=2X\Bigl(\frac{t_a+t_b}2\Bigr)-\frac{X(t_a)+X(t_b)}2 .
\]
Then the identity $X(t)=(1-z)^2B_0+2z(1-z)B_1+z^2B_2$ holds, so positive definiteness of $B_0,B_1,B_2$ implies positive definiteness of $X(t)$ on $[t_a,t_b]$.

\begin{proposition}\label{prop:interp}
In the setting just described, let $r,s\geq0$ be fixed. Suppose that $K^{(0)},K^{(1)}\geq\tau I_5$, that for each $t$ in a closed interval $I\subset[0,1]$ a decomposition \eqref{eq:joint} of $\mathcal P_{p(t),q(t)}$ exists whose matrix $\mathsf N(t)$ is a polynomial of degree at most two in $t$ with positive definite Bernstein coefficients on finitely many subintervals covering $I$, and whose $\mathsf R_F(t),\mathsf R_G(t),\kappa_0(t)$ are affine in $t$ and nonnegative at the endpoints of $I$. Suppose also that
\[
\mathcal D(t)=2\bigl\{(p(t)+1)r+(q(t)+1)s\bigr\}-(N-4)\bigl(p(t)q(t)-1\bigr)>0\qquad(t\in I).
\]
Then the system has no positive classical solution in $\R^N$ for every pair $(p(t),q(t))$, $t\in I$.
\end{proposition}
\begin{proof}
For each $t\in I$, $K(t)\geq\tau I_5$ by convexity, $\mathsf N(t)$ is positive definite by the Bernstein identity, and $\mathsf R_F(t),\mathsf R_G(t),\kappa_0(t)$ are nonnegative because they are affine. Since $p(t)q(t)>1$, the inequality $\mathcal D(t)>0$ is exactly $d>N-4$ at $(p(t),q(t))$. \Cref{thm:constant} applies at every $t\in I$.
\end{proof}

\begin{remark}
In \cref{prop:interp} the scalar function $\mathcal D$ is a polynomial of degree at most two in $t$, so its positivity on $I$ reduces to its values at the endpoints and, when it lies in $I$, at the vertex. If moreover $p_0\leq p_1$ and $q_0\geq q_1$, then \cref{prop:rectangle} applied at each $(p(t),q(t))$ gives nonexistence on the whole downward closure $\bigcup_{t\in I}\{(p,q):1<p\leq p(t),\ 1<q\leq q(t)\}$, provided the block form is used, $c_4(t),c_9(t)>0$, and the determinants of $M_F$ and $M_G$ are positive at exponent one.
\end{remark}

\section{Explicit regions in dimensions ten and one hundred}\label{sec:new-liouville}
In this section $N=10$, and $u,v$ denote positive classical solutions of $-\Delta u=v^p$, $-\Delta v=u^q$ in $\R^{10}$. The exponents $\alpha,\beta$ are those of the introduction, and the critical hyperbola is $\frac1{p+1}+\frac1{q+1}=\frac45$. For $N\geq5$ the following classical partial results were known before the recent preprint \cite{OpenAI2026}, which announces the whole subcritical range:
\begin{itemize}
\item $\max\{p,q\}<\frac{N+2}{N-2}$ \cite{deFigueiredoFelmer};
\item $\min\{\alpha,\beta\}\geq\frac{N-2}2$, with $(\alpha,\beta)\neq(\frac{N-2}2,\frac{N-2}2)$ \cite{BuscaManasevich};
\item $\max\{\alpha,\beta\}>N-3$ \cite{Souplet2009};
\item $p=1$ or $q=1$ \cite{Lin};
\item $p,q\geq1$ and $\frac1{p+1}+\frac1{q+1}\geq1-\frac2N+\frac4{N^2}$ \cite{LiLiWei};
\item $(p-\frac2{N-2})^2+(q-\frac2{N-2})^2\leq\frac{2N^2}{(N-2)^2}$, $(p,q)\neq(\frac{N+2}{N-2},\frac{N+2}{N-2})$ \cite{LuZhang2026}.
\end{itemize}
For $N=10$ these conditions read $\max\{p,q\}<\frac32$, $\min\{\alpha,\beta\}\geq4$, $\max\{\alpha,\beta\}>7$, $p=1$ or $q=1$, $\frac1{p+1}+\frac1{q+1}\geq\frac{21}{25}$, and $(p-\frac14)^2+(q-\frac14)^2\leq\frac{25}8$.

Let
\[
\mathcal R_1=\bigl(1,2\bigr]\times\bigl(1,\tfrac{28}{25}\bigr],\qquad
\mathcal R_2=\bigl(1,\tfrac{21}{10}\bigr]\times\bigl(1,\tfrac{107}{100}\bigr],\qquad
\mathcal R_3=\bigl(1,\tfrac{11}5\bigr]\times\bigl(1,\tfrac{103}{100}\bigr],
\]
and $\mathcal R=\mathcal R_1\cup\mathcal R_2\cup\mathcal R_3$. The upper right corners $(2,\frac{28}{25})$, $(\frac{21}{10},\frac{107}{100})$, $(\frac{11}5,\frac{103}{100})$ are subcritical, with $\frac1{p+1}+\frac1{q+1}-\frac45$ equal to $\frac{4}{795}$, $\frac{182}{32085}$, $\frac{83}{16240}$ respectively.

\begin{theorem}\label{thm:new}
Let $N=10$. If $(p,q)\in\mathcal R$ or $(q,p)\in\mathcal R$, then the system $-\Delta u=v^p$, $-\Delta v=u^q$ has no positive classical solution in $\R^{10}$. In particular this holds on the set
\[
\mathcal N=\Bigl\{p=2,\ 1<q\leq\tfrac{28}{25}\Bigr\}\cup\Bigl\{2<p\leq\tfrac{21}{10},\ 1<q\leq\tfrac{107}{100}\Bigr\}\cup\Bigl\{\tfrac{21}{10}<p\leq\tfrac{11}5,\ 1<q\leq\tfrac{103}{100}\Bigr\}
\]
and on its reflection, which are not contained in any of the six regions listed above.
\end{theorem}

\begin{proof}[Proof that $\mathcal N$ lies beyond the earlier partial results]
Let $(p,q)\in\mathcal N$, so that $p\geq2$ and $q>1$. Then $\max\{p,q\}\geq2>\frac32$. Next, $\beta<4$ is equivalent to $2(q+1)<4(pq-1)$, that is $q(2p-1)>3$, which holds because $2p-1\geq3$ and $q>1$; hence $\min\{\alpha,\beta\}<4$. Moreover $\alpha=\frac{2(p+1)}{pq-1}<\frac{2(p+1)}{p-1}\leq6$, so $\max\{\alpha,\beta\}<7$. Further, $\frac1{p+1}+\frac1{q+1}<\frac13+\frac12=\frac56<\frac{21}{25}$. Since $p-\frac14\geq\frac74$ and $q-\frac14>\frac34$, we have $(p-\frac14)^2+(q-\frac14)^2>\frac{49}{16}+\frac9{16}=\frac{29}8>\frac{25}8$, so $(p,q)$ lies outside the disk of \cite{LuZhang2026}. Finally $p,q\neq1$. The same arguments apply to the reflected set.
\end{proof}

\begin{proof}[Proof of \cref{thm:new}]
By symmetry of the system under the exchange of $(u,p)$ with $(v,q)$, it suffices to treat $(p,q)\in\mathcal R$. We apply \cref{prop:rectangle} to each rectangle $\mathcal R_i=(1,P]\times(1,Q]$, with the common weights $r=s=\frac{17}{20}$ and with the constant data $K,\lambda,\xi$ listed below. The coefficients $c_m$ are computed from the formulas of \cref{sec:theta} with $N=10$, $r=s=\frac{17}{20}$. They do not depend on $(p,q)$, except for $c_5,c_6$, which are affine in $p$, and $c_7,c_8$, which are affine in $q$. The matrices $M_0,M_F,M_G,M_Q$ and the number $\kappa_0=c_{12}-2\xi$ are those of \cref{sec:constant}. For each rectangle the listed leading principal minors are positive, so by Sylvester's criterion $K$, $M_0$, $M_Q$, $M_F(1)$, $M_F(P)$, $M_G(1)$, $M_G(Q)$ are positive definite; in particular $c_4>0$ and $c_9>0$. Since $K$, $M_0$, $M_Q$ do not depend on $(p,q)$, they are bounded below by $\tau I$ for some $\tau>0$. Moreover $\kappa_0>0$ and $\alpha r+\beta s>N-4$ at $(P,Q)$. All the hypotheses of \cref{prop:rectangle} are therefore satisfied, and the conclusion follows.

\medskip
{\small
\paragraph{The rectangle $\mathcal R_1$, $P=2$, $Q=\frac{28}{25}$.}
\[
K=\begin{pmatrix}810&13&-78&-188&42\\13&128&-23&3&-10\\-78&-23&12&17&-2\\-188&3&17&45&-10\\42&-10&-2&-10&4\end{pmatrix},\qquad \lambda=(-730,450,-473,-116),\qquad \xi=3.
\]
The coefficients that do not depend on $(p,q)$ are
\[
\begin{aligned}
&(c_1,c_2,c_3,c_4,c_9)=\bigl(1,\ - \frac{2}{5},\ \frac{4}{5},\ \frac{10157}{20},\ \frac{391}{5}\bigr),\\
&(c_{10},\ldots,c_{15})=\bigl(\frac{2211}{80},\ - \frac{30667}{400},\ \frac{24959}{400},\ - \frac{97}{200},\ - \frac{3129}{400},\ \frac{83}{50}\bigr),
\end{aligned}
\]
and
\[
\begin{aligned}
&(c_5,c_6)\big|_{p=1}=\bigl(- \frac{3119}{5},\ \frac{9103}{20}\bigr),\qquad (c_5,c_6)\big|_{p=P}=\bigl(- \frac{6769}{5},\ \frac{18103}{20}\bigr),\\
&(c_7,c_8)\big|_{q=1}=\bigl(\frac{1989}{20},\ - \frac{1947}{20}\bigr),\qquad (c_7,c_8)\big|_{q=Q}=\bigl(\frac{4269}{100},\ - \frac{11127}{100}\bigr).
\end{aligned}
\]
The leading principal minors are
\[
\begin{aligned}
K&:\ 810,\ 103511,\ 81534,\ 87571,\ 69612,\\
M_0&:\ 1,\ \frac{19}{25},\qquad \kappa_0=\frac{22559}{400},\\
M_Q&:\ \frac{2211}{80},\ \frac{48515411}{640000},\ \frac{25453199849}{256000000},\\
M_F(1)&:\ \frac{10157}{20},\ \frac{53546527}{400},\qquad M_F(P):\ \frac{10157}{20},\ \frac{594727}{400},\\
M_G(1)&:\ \frac{1989}{20},\ \frac{346095}{64},\qquad M_G(Q):\ \frac{4269}{100},\ \frac{9724191}{40000},
\end{aligned}
\]
all positive, and $\alpha r+\beta s-(N-4)=\frac{158}{155}$ at $(P,Q)$.

For this rectangle the positivity of $K$ and $M_Q$ can also be checked without computing determinants. Put $(d_0,\ldots,d_5)=(1,810,103511,81534,87571,69612)$ and
\[
T=\begin{pmatrix}810&0&0&0&0\\13&103511&0&0&0\\-78&-17616&81534&0&0\\-188&4874&-8245&87571&0\\42&-8646&23588&22324&69612\end{pmatrix}.
\]
Then, by direct multiplication,
\[
K=T\operatorname{diag}\Bigl(\frac1{d_0d_1},\frac1{d_1d_2},\frac1{d_2d_3},\frac1{d_3d_4},\frac1{d_4d_5}\Bigr)T^T .
\]
Similarly, with $(e_0,\ldots,e_3)=(1,22110,48515411,50906399698)$ and
\[
U=\begin{pmatrix}22110&0&0\\-30667&48515411&0\\2400&4418610&50906399698\end{pmatrix},\qquad
800M_Q=\begin{pmatrix}22110&-30667&2400\\-30667&44730&-3129\\2400&-3129&1328\end{pmatrix},
\]
one has $800M_Q=U\operatorname{diag}\bigl(\frac1{e_0e_1},\frac1{e_1e_2},\frac1{e_2e_3}\bigr)U^T$. Both factorizations exhibit the matrices as sums of squares with positive coefficients, and the matrices $T,U$ are invertible.

\paragraph{The rectangle $\mathcal R_2$, $P=\frac{21}{10}$, $Q=\frac{107}{100}$.}
\[
K=\begin{pmatrix}410&3&-43&-89&20\\3&59&-12&6&-6\\-43&-12&8&8&-1\\-89&6&8&21&-5\\20&-6&-1&-5&2\end{pmatrix},\qquad \lambda=(-370,248,-253,-54),\qquad \xi=1.
\]
The coefficients that do not depend on $(p,q)$ are
\[
\begin{aligned}
&(c_1,c_2,c_3,c_4,c_9)=\bigl(1,\ - \frac{2}{5},\ \frac{9}{10},\ \frac{5237}{20},\ \frac{1533}{40}\bigr),\\
&(c_{10},\ldots,c_{15})=\bigl(\frac{1079}{80},\ - \frac{15917}{400},\ \frac{24759}{800},\ \frac{573}{200},\ - \frac{949}{200},\ \frac{889}{800}\bigr),
\end{aligned}
\]
and
\[
\begin{aligned}
&(c_5,c_6)\big|_{p=1}=\bigl(- \frac{3263}{10},\ \frac{9721}{40}\bigr),\qquad (c_5,c_6)\big|_{p=P}=\bigl(- \frac{7333}{10},\ \frac{20633}{40}\bigr),\\
&(c_7,c_8)\big|_{q=1}=\bigl(\frac{143}{4},\ - \frac{479}{10}\bigr),\qquad (c_7,c_8)\big|_{q=Q}=\bigl(\frac{451}{25},\ - \frac{1292}{25}\bigr).
\end{aligned}
\]
The leading principal minors are
\[
\begin{aligned}
K&:\ 410,\ 24181,\ 28413,\ 26429,\ 9789,\\
M_0&:\ 1,\ \frac{43}{50},\qquad \kappa_0=\frac{23159}{800},\\
M_Q&:\ \frac{1079}{80},\ \frac{21265401}{640000},\ \frac{12083107929}{512000000},\\
M_F(1)&:\ \frac{5237}{20},\ \frac{29614539}{800},\qquad M_F(P):\ \frac{5237}{20},\ \frac{509243}{800},\\
M_G(1)&:\ \frac{143}{4},\ \frac{637213}{800},\qquad M_G(Q):\ \frac{451}{25},\ \frac{118387}{5000},
\end{aligned}
\]
all positive, and $\alpha r+\beta s-(N-4)=\frac{1307}{1247}$ at $(P,Q)$.

\paragraph{The rectangle $\mathcal R_3$, $P=\frac{11}{5}$, $Q=\frac{103}{100}$.}
\[
K=\begin{pmatrix}828&2&-92&-174&39\\2&110&-24&18&-11\\-92&-24&17&15&-2\\-174&18&15&41&-10\\39&-11&-2&-10&4\end{pmatrix},\qquad \lambda=(-747,534,-537,-100),\qquad \xi=3.
\]
The coefficients that do not depend on $(p,q)$ are
\[
\begin{aligned}
&(c_1,c_2,c_3,c_4,c_9)=\bigl(\frac{9}{5},\ - \frac{3}{5},\ 1,\ \frac{2139}{4},\ \frac{1409}{20}\bigr),\\
&(c_{10},\ldots,c_{15})=\bigl(\frac{5657}{200},\ - \frac{3327}{40},\ \frac{24539}{400},\ \frac{1021}{100},\ - \frac{213}{25},\ \frac{141}{80}\bigr),
\end{aligned}
\]
and
\[
\begin{aligned}
&(c_5,c_6)\big|_{p=1}=\bigl(- \frac{13441}{20},\ \frac{10239}{20}\bigr),\qquad (c_5,c_6)\big|_{p=P}=\bigl(- \frac{31369}{20},\ \frac{4611}{4}\bigr),\\
&(c_7,c_8)\big|_{q=1}=\bigl(\frac{967}{20},\ - \frac{1783}{20}\bigr),\qquad (c_7,c_8)\big|_{q=Q}=\bigl(\frac{806}{25},\ - \frac{1843}{20}\bigr).
\end{aligned}
\]
The leading principal minors are
\[
\begin{aligned}
K&:\ 828,\ 91076,\ 149156,\ 190120,\ 197776,\\
M_0&:\ \frac{9}{5},\ \frac{171}{100},\qquad \kappa_0=\frac{22139}{400},\\
M_Q&:\ \frac{5657}{200},\ \frac{19963797}{160000},\ \frac{11492341461}{64000000},\\
M_F(1)&:\ \frac{2139}{4},\ \frac{257363939}{1600},\qquad M_F(P):\ \frac{2139}{4},\ \frac{2278739}{1600},\\
M_G(1)&:\ \frac{967}{20},\ \frac{2270923}{1600},\qquad M_G(Q):\ \frac{806}{25},\ \frac{1187219}{8000},
\end{aligned}
\]
all positive, and $\alpha r+\beta s-(N-4)=\frac{1295}{1266}$ at $(P,Q)$.

}
\end{proof}

\begin{figure}[p]
\centering
\begin{tikzpicture}
\begin{axis}[
 width=0.88\textwidth,height=0.36\textwidth,
 xmin=1,xmax=2.22,ymin=1,ymax=2.22,
 xlabel={$p$},ylabel={$q$},
 axis lines=left,axis line style={black!65},
 tick label style={font=\small},label style={font=\large},
 grid=both,major grid style={black!10},minor grid style={black!4},
 minor tick num=1,clip=true,samples=220,
 legend style={at={(0.5,1.04)},anchor=south,legend columns=2,
 draw=none,font=\footnotesize,column sep=10pt,row sep=3pt},
 legend cell align=left,
]
\addplot[name path=base,draw=none,domain=1:2.22,forget plot] {1};
\addplot[name path=llw,draw=none,domain=1:2.22,forget plot] {1/(21/25-1/(x+1))-1};
\addplot[fill=llwblue!17,draw=none,forget plot] fill between[of=base and llw];
\addplot[name path=newlower,draw=none,domain=334/191:2,forget plot] {max(1,1/(21/25-1/(x+1))-1)};
\addplot[name path=newupper,draw=none,domain=334/191:2,forget plot] {11/10};
\addplot[fill=beyondorange!65,draw=none,forget plot] fill between[of=newlower and newupper];
\addplot[name path=reflectlower,draw=none,domain=1:1.1,forget plot] {1/(21/25-1/(x+1))-1};
\addplot[name path=reflectupper,draw=none,domain=1:1.1,forget plot] {2};
\addplot[fill=beyondorange!65,draw=none,forget plot] fill between[of=reflectlower and reflectupper];
\draw[regionpurple,line width=1.1pt] (axis cs:1,1) rectangle (axis cs:1.1,2);
\draw[regionpurple,line width=1.1pt] (axis cs:1,1) rectangle (axis cs:2,1.1);
\addplot[llwblue,line width=1.4pt,domain=1:2.22,forget plot] {1/(21/25-1/(x+1))-1};
\addplot[black!65,dashed,line width=1.1pt,domain=1:2.22,forget plot] {1/(4/5-1/(x+1))-1};
\addplot[only marks,mark=*,mark size=2.7pt,black,forget plot] coordinates {(2,1.1)};
\node[anchor=south east,font=\small,fill=white,inner sep=2pt] at (axis cs:2.01,1.13) {$(2,11/10)$};
\node[font=\small,text=black!60,rotate=-37] at (axis cs:1.65,1.49) {$S=4/5$};
\addlegendimage{area legend,fill=llwblue!17,draw=llwblue}
\addlegendentry{LLW region: $S\geq21/25$}
\addlegendimage{area legend,fill=beyondorange!65,draw=beyondorange}
\addlegendentry{Beyond LLW (\cref{thm:new})}
\addlegendimage{regionpurple,line width=1.1pt}
\addlegendentry{$(1,2]\times(1,\frac{11}{10}]\subset\mathcal R_1$}
\addlegendimage{black!65,dashed,line width=1.1pt}
\addlegendentry{Critical curve: $S=4/5$}
\end{axis}
\end{tikzpicture}

\par\vspace{8mm}
\begin{tikzpicture}
\begin{axis}[
 width=0.88\textwidth,height=0.36\textwidth,
 xmin=1.70,xmax=2.06,ymin=1,ymax=1.18,
 xlabel={$p$},ylabel={$q$},
 axis lines=left,axis line style={black!65},
 tick label style={font=\small},label style={font=\large},
 grid=both,major grid style={black!10},minor grid style={black!4},
 minor tick num=1,clip=true,samples=220,
 legend style={at={(0.5,1.04)},anchor=south,legend columns=2,
 draw=none,font=\footnotesize,column sep=10pt,row sep=3pt},
 legend cell align=left,
]
\addplot[name path=base,draw=none,domain=1.70:2.06,forget plot] {1};
\addplot[name path=llw,draw=none,domain=1.70:2.06,forget plot] {1/(21/25-1/(x+1))-1};
\addplot[fill=llwblue!17,draw=none,forget plot] fill between[of=base and llw];
\addplot[name path=newlower,draw=none,domain=334/191:2,forget plot] {max(1,1/(21/25-1/(x+1))-1)};
\addplot[name path=newupper,draw=none,domain=334/191:2,forget plot] {11/10};
\addplot[fill=beyondorange!65,draw=none,forget plot] fill between[of=newlower and newupper];
\draw[regionpurple,line width=1.1pt] (axis cs:1,1) rectangle (axis cs:2,1.1);
\addplot[llwblue,line width=1.4pt,domain=1.70:2.06,forget plot] {1/(21/25-1/(x+1))-1};
\addplot[black!65,dashed,line width=1.1pt,domain=1.70:2.06,forget plot] {1/(4/5-1/(x+1))-1};
\addplot[only marks,mark=*,mark size=2.7pt,black,forget plot] coordinates {(2,1.1)};
\node[anchor=south east,font=\small,fill=white,inner sep=3pt] at (axis cs:1.997,1.104) {$(2,11/10)$};
\node[font=\small,text=regionpurple,anchor=west] at (axis cs:1.82,1.112) {$q=11/10$};
\addlegendimage{area legend,fill=llwblue!17,draw=llwblue}
\addlegendentry{LLW region: $S\geq21/25$}
\addlegendimage{area legend,fill=beyondorange!65,draw=beyondorange}
\addlegendentry{Beyond LLW (\cref{thm:new})}
\addlegendimage{regionpurple,line width=1.1pt}
\addlegendentry{$(1,2]\times(1,\frac{11}{10}]\subset\mathcal R_1$}
\addlegendimage{black!65,dashed,line width=1.1pt}
\addlegendentry{Critical curve: $S=4/5$}
\end{axis}
\end{tikzpicture}

\caption{The pair $(2,\frac{11}{10})$ of \cref{rem:pair-2-11} and the Li--Li--Wei region for $N=10$, with $S=\frac1{p+1}+\frac1{q+1}$. Blue: the region $S\geq\frac{21}{25}$ of \cite[Theorem~1.1]{LiLiWei}. Purple: the rectangle $(1,2]\times(1,\frac{11}{10}]\subset\mathcal R_1$ and its reflection. Orange: their parts outside the blue region, where nonexistence follows from \cref{thm:new}. Dashed: the critical hyperbola $S=\frac45$. The lower panel enlarges the neighbourhood of $(2,\frac{11}{10})$. Unlike \cref{fig:N10}, this figure compares only with \cite{LiLiWei}; part of the orange set is covered by \cite{BuscaManasevich}.}
\label{fig:LLW-pair}
\end{figure}
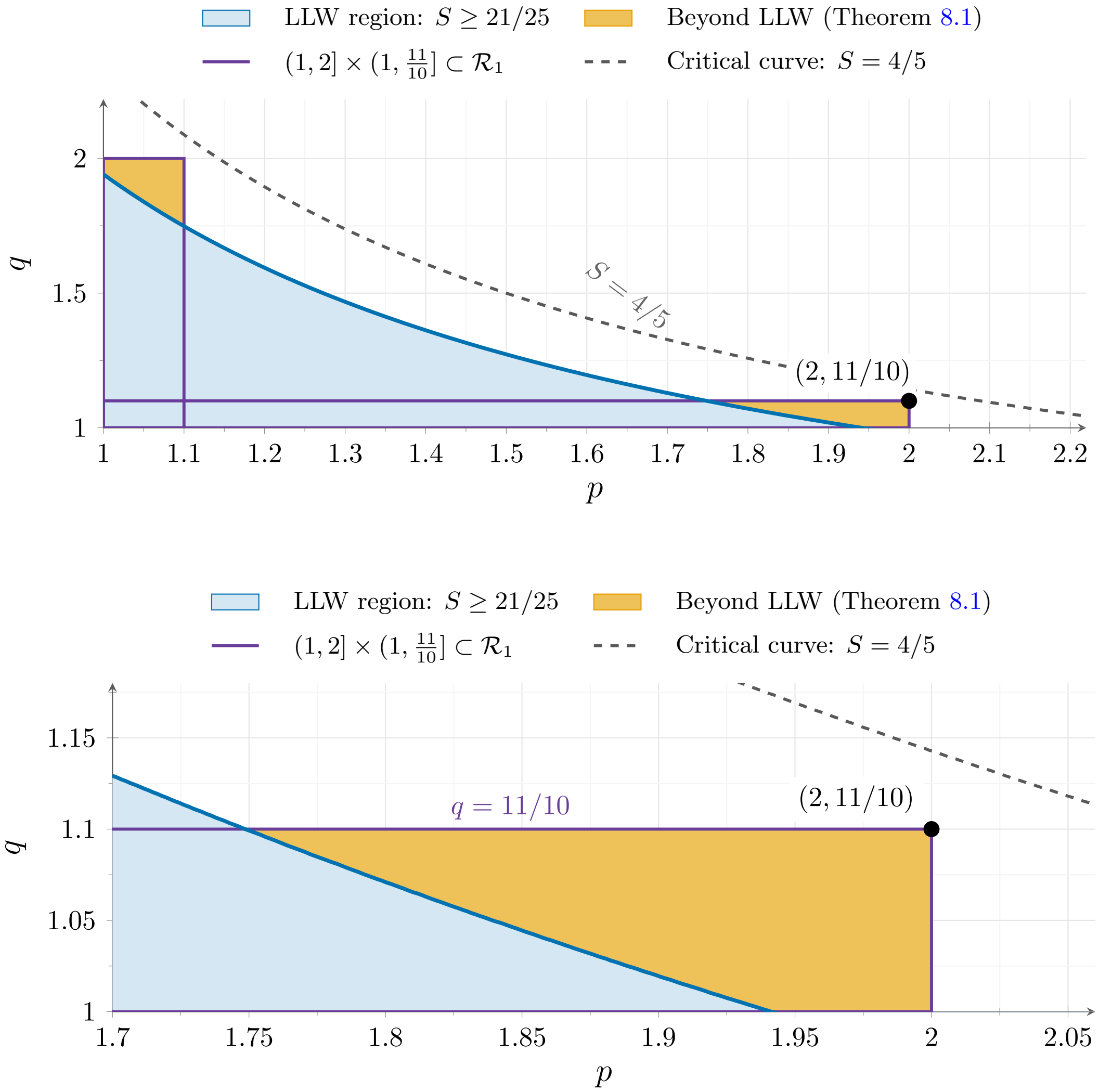

\begin{remark}\label{rem:pair-2-11}
The corner region of $\mathcal R_1$ contains, for instance, the pair $(p,q)=(2,\frac{11}{10})$, for which $\alpha=5$, $\beta=\frac72$ and $\alpha r+\beta s=\frac{289}{40}>6=N-4$. It is subcritical, since $\frac13+\frac{10}{21}=\frac{17}{21}$ and $\frac{17}{21}-\frac45=\frac1{105}>0$. On the other hand $\frac{21}{25}-\frac{17}{21}=\frac{16}{525}>0$, so the pair lies outside the region of \cite[Theorem~1.1]{LiLiWei}. In fact $\frac{17}{21}<\frac{41}{50}=1-\frac2{10}+\frac2{10^2}$, the difference being $\frac{11}{1050}$. So in dimension ten the pair lies below the thresholds $1-\frac2N+\frac{c_0}{N^2}$ for every $c_0>2$ as well. The refinement with such a constant in \cite[Remark~1.2 and Theorem~3.2]{LiLiWei} is stated only in dimensions large enough, depending on $c_0$, and we make no use of it. For this pair the whole proof is contained in the factorizations of $K$ and $M_Q$ given above, together with the first entries and determinants of $M_0$, $M_F(2)$ and $M_G(\frac{11}{10})$, which are $1,\frac{19}{25}$; $\frac{10157}{20},\frac{594727}{400}$; $\frac{1043}{20},\frac{1776967}{1600}$.
The pair and the rectangle containing it are shown in \cref{fig:LLW-pair}, which compares them with the region of \cite{LiLiWei} only.
\end{remark}

\begin{remark}
Every number in the proof is a rational number obtained from the integer data by the explicit formulas of \cref{sec:theta}, and every condition is the positivity of a determinant of order at most five. The verification can thus be carried out by hand. The rectangles $\mathcal R_i$ also cover pairs with $p<2$ that lie outside the six regions above, for instance pairs with $p$ slightly below $2$ and $q(2p-1)>3$; we have stated only the part $p\geq2$, where the verification is immediate.
\end{remark}

\subsection{Dimension one hundred}
In this subsection $N=100$, and $u,v$ denote positive classical solutions of $-\Delta u=v^p$, $-\Delta v=u^q$ in $\R^{100}$; $\alpha,\beta$ are the scaling exponents of the introduction. The critical hyperbola is $\frac1{p+1}+\frac1{q+1}=\frac{49}{50}$. For $N=100$ the first five regions listed at the beginning of this section read
\[
\max\{p,q\}<\tfrac{51}{49},\quad \min\{\alpha,\beta\}\geq49,\quad \max\{\alpha,\beta\}>97,\quad p=1\ \hbox{or}\ q=1,\quad \tfrac1{p+1}+\tfrac1{q+1}\geq\tfrac{2451}{2500}.
\]
In high dimension these regions cover most of the subcritical pairs with $p,q>1$ near the hyperbola, and a region beyond them can only be thin. Let
\[
\mathcal S_1=\bigl(1,\tfrac{2161}{2000}\bigr]\times\bigl(1,\tfrac{501}{500}\bigr],\qquad
\mathcal S_2=\bigl(1,\tfrac{10723}{10000}\bigr]\times\bigl(1,\tfrac{101}{100}\bigr],\qquad
\mathcal S_3=\bigl(1,\tfrac{2103}{2000}\bigr]\times\bigl(1,\tfrac{103}{100}\bigr],
\]
and $\mathcal S=\mathcal S_1\cup\mathcal S_2\cup\mathcal S_3$. The upper right corners are subcritical, with $\frac1{p+1}+\frac1{q+1}-\frac{49}{50}$ equal to $\frac{32111}{208258050}$, $\frac{14173}{208266150}$, $\frac{2459}{41645450}$ respectively.

\begin{theorem}\label{thm:new100}
Let $N=100$. If $(p,q)\in\mathcal S$ or $(q,p)\in\mathcal S$, then the system $-\Delta u=v^p$, $-\Delta v=u^q$ has no positive classical solution in $\R^{100}$. In particular this holds on the set
\[
\mathcal N_{100}=\Bigl[\tfrac{5401}{5000},\tfrac{2161}{2000}\Bigr]\times\Bigl[\tfrac{626}{625},\tfrac{501}{500}\Bigr]\ \cup\ \Bigl[\tfrac{2679}{2500},\tfrac{10723}{10000}\Bigr]\times\Bigl[\tfrac{10099}{10000},\tfrac{101}{100}\Bigr]
\]
and on its reflection, which are not contained in any of the six regions listed above.
\end{theorem}

\begin{figure}[t]
\centering
\begin{tikzpicture}[
  declare function={
    llw(\x)=(49*\x+2549)/(2451*\x-49);
    crit(\x)=(\x+51)/(49*\x-1);
    bm(\x)=min(51/(49*\x-2),(2*\x+51)/(49*\x));
    sou(\x)=max((2*\x+99)/(97*\x),99/(97*\x-2));
    known(\x)=max(max(llw(\x),bm(\x)),sou(\x));
  }]
\begin{axis}[width=0.86\linewidth,height=0.5\linewidth,xmin=1.066,xmax=1.0815,ymin=1,ymax=1.0125,
  xlabel={$p$},ylabel={$q$},axis lines=left,font=\small,clip=true,
  scaled x ticks=false,scaled y ticks=false,
  xticklabel style={/pgf/number format/fixed,/pgf/number format/precision=3},
  yticklabel style={/pgf/number format/fixed,/pgf/number format/precision=3}]
\addplot[fill=corange!80,draw=none,forget plot] coordinates {(1,1) (1.0805,1) (1.0805,1.002) (1,1.002)} --cycle;
\addplot[fill=corange!80,draw=none,forget plot] coordinates {(1,1) (1.0723,1) (1.0723,1.01) (1,1.01)} --cycle;
\addplot[fill=black!22,draw=none,domain=1.066:1.0815,samples=500,forget plot] {min(known(x),1.0125)} \closedcycle;
\addplot[fill=cpink,draw=none,domain=1.066:1.0815,samples=300,forget plot] {min(crit(x),1.0125)} -- (axis cs:1.0815,1.0125) -- (axis cs:1.066,1.0125) -- cycle;
\draw[black,thin] (axis cs:1,1) rectangle (axis cs:1.0805,1.002);
\draw[black,thin] (axis cs:1,1) rectangle (axis cs:1.0723,1.01);
\addplot[fill=cblue!25,draw=cblue,dashed,thick,domain=1.066:1.0815,samples=300,forget plot] {1/49+sqrt(20000/9604-(x-1/49)^2)} -- (axis cs:1.0815,1) -- (axis cs:1.066,1) -- cycle;
\addplot[cblue,thick,dashed,domain=1.066:1.0815,samples=300] {llw(x)};
\addplot[cmag,very thick,domain=1.066:1.0815,samples=300] {crit(x)};
\addplot[only marks,mark=*,mark size=1.6pt] coordinates {(1.0805,1.002) (1.0723,1.01)};
\node[font=\footnotesize,anchor=north east] at (axis cs:1.0803,1.0019) {$\mathcal S_1$};
\node[font=\footnotesize,anchor=north east] at (axis cs:1.0721,1.0099) {$\mathcal S_2$};
\node[font=\footnotesize,align=center,fill=white,inner sep=1pt] at (axis cs:1.071,1.0035) {disk \cite{LuZhang2026}};
\node[font=\footnotesize,text=cblue,anchor=west,fill=white,inner sep=1pt] at (axis cs:1.0665,1.0105) {LLW boundary};
\node[font=\footnotesize] at (axis cs:1.079,1.0115) {supercritical};
\draw[-{Stealth},thin] (axis cs:1.0775,1.0055) node[above,font=\footnotesize,fill=white,inner sep=1pt]{beyond earlier (\cref{thm:new100})} -- (axis cs:1.0801,1.0018);
\draw[-{Stealth},thin] (axis cs:1.0745,1.0075) -- (axis cs:1.0719,1.0096);
\end{axis}
\end{tikzpicture}
\caption{\Cref{thm:new100} for $N=100$, near the upper corners of $\mathcal S_1$ and $\mathcal S_2$. Gray: the union of the five classical partial results. Blue (dashed boundary): the disk of \cite{LuZhang2026}. Orange: the pairs of $\mathcal S_1$ and $\mathcal S_2$ that are not in the gray or blue regions, covered by \cref{thm:new100}; they are thin slivers next to the critical hyperbola (magenta), with sides of order $10^{-4}$ and $10^{-3}$. Pink: the supercritical side. Dashed blue: the boundary $\frac1{p+1}+\frac1{q+1}=\frac{2451}{2500}$ of the region of \cite{LiLiWei}.}
\label{fig:N100}
\end{figure}
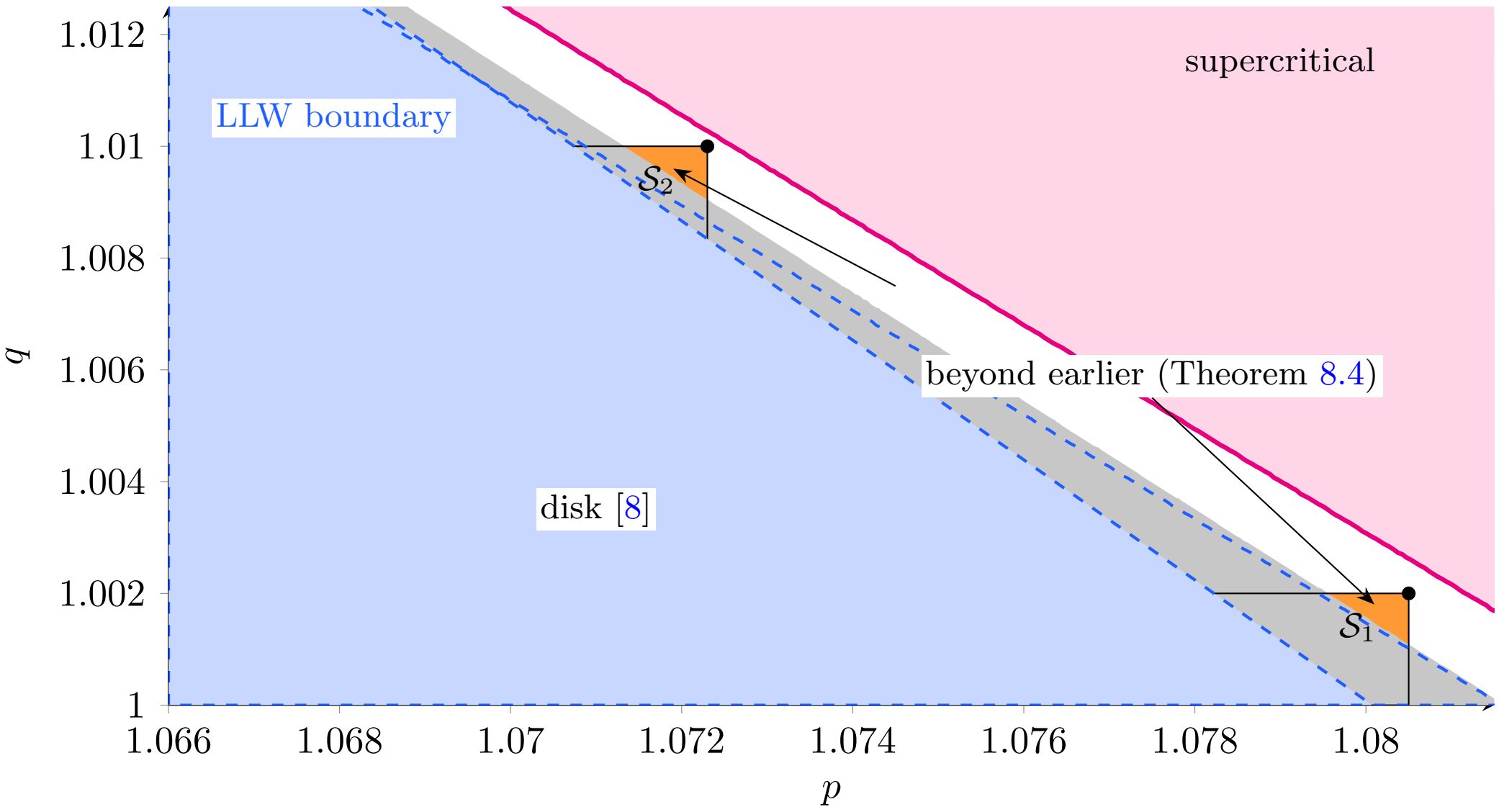

\begin{proof}[Proof that $\mathcal N_{100}$ lies beyond the earlier partial results]
The functions $\frac1{p+1}+\frac1{q+1}$, $\alpha=\frac{2(p+1)}{pq-1}$ and $\beta=\frac{2(q+1)}{pq-1}$ are decreasing in $p$ and in $q$ on $\{pq>1\}$. It is therefore enough to check the lower left corners $(p_0,q_0)$ of the two boxes, which are $(\frac{5401}{5000},\frac{626}{625})$ and $(\frac{2679}{2500},\frac{10099}{10000})$. At these points
\[
\frac1{p_0+1}+\frac1{q_0+1}=\frac{4251875}{4337217}\quad\hbox{and}\quad\frac{102037500}{104092721},
\]
both smaller than $\frac{2451}{2500}$, and
\[
\beta=\frac{2085000}{42671}\quad\hbox{and}\quad\frac{100495000}{2055221},
\]
both smaller than $49$. Hence on $\mathcal N_{100}$ the sum $\frac1{p+1}+\frac1{q+1}$ is below the threshold of \cite{LiLiWei} and $\min\{\alpha,\beta\}<49$. Moreover $p\geq\frac{2679}{2500}>\frac{51}{49}$, and $\alpha=\beta\frac{p+1}{q+1}<49\cdot\frac{2.1}2<97$, so $\max\{\alpha,\beta\}<97$. Each box lies in the quadrant $p,q>\frac2{98}$, so its point closest to the centre $(\frac1{49},\frac1{49})$ of the disk of \cite{LuZhang2026} is the lower left corner. At the two lower left corners $(p_0-\frac1{49})^2+(q_0-\frac1{49})^2-\frac{20000}{9604}$ is about $3.4\cdot10^{-3}$ and $1.6\cdot10^{-3}$, hence positive, and $\mathcal N_{100}$ lies outside that disk. Finally $p,q\neq1$. The same arguments apply to the reflected set.
\end{proof}

\begin{proof}[Proof of \cref{thm:new100}]
The argument is the same as in the proof of \cref{thm:new}, with $N=100$ and the common weights $r=s=\frac{99}{100}$. For each rectangle we list the integer data, the coefficients $c_m$ computed from the formulas of \cref{sec:theta}, and the leading principal minors.

\medskip
{\small
\paragraph{The rectangle $\mathcal S_1$, $P=\frac{2161}{2000}$, $Q=\frac{501}{500}$.}
\[
K=\begin{pmatrix}55277&4281&1910&-5797&2688\\4281&43444&1942&-4356&1462\\1910&1942&144&-363&145\\-5797&-4356&-363&965&-396\\2688&1462&145&-396&170\end{pmatrix},
\]
\[
\lambda=(-54733,3498,-11963,-43018),\qquad \xi=0.
\]
The coefficients that do not depend on $(p,q)$ are
\[
\begin{aligned}
&(c_1,c_2,c_3,c_4,c_9)=\bigl(\frac{877}{100},\ - \frac{569}{50},\ \frac{211}{25},\ \frac{5194003}{200},\ \frac{511304}{25}\bigr),\\
&(c_{10},c_{11},c_{12})=\bigl(\frac{1475223}{20000},\ - \frac{735279}{5000},\ \frac{1285979}{20000}\bigr),\\
&(c_{13},c_{14},c_{15})=\bigl(\frac{64669}{5000},\ \frac{771}{400},\ \frac{14439}{5000}\bigr),
\end{aligned}
\]
and
\[
\begin{aligned}
&(c_5,c_6)\big|_{p=1}=\bigl(- \frac{495211}{10},\ \frac{554397}{20}\bigr),\qquad (c_5,c_6)\big|_{p=P}=\bigl(- \frac{107854213}{2000},\ \frac{28001439}{1000}\bigr),\\
&(c_7,c_8)\big|_{q=1}=\bigl(\frac{3796143}{200},\ - \frac{3928913}{100}\bigr),\qquad (c_7,c_8)\big|_{q=Q}=\bigl(\frac{18956789}{1000},\ - \frac{19687583}{500}\bigr).
\end{aligned}
\]
The leading principal minors are
\[
\begin{aligned}
K&:\ 55277,\ 2383127027,\ 7970889300,\\
&\phantom{:\ }23759211817,\ 65241459631,\\
M_0&:\ \frac{877}{100},\ \frac{416427}{10000},\qquad \kappa_0=\frac{1285979}{20000},\\
M_Q&:\ \frac{1475223}{20000},\ \frac{116169751701}{400000000},\\
&\phantom{:\ }\frac{6161417032153581}{8000000000000},\\
M_F(1)&:\ \frac{5194003}{200},\ \frac{427200335981}{4000},\qquad M_F(P):\ \frac{5194003}{200},\ \frac{2633391775991}{16000000},\\
M_G(1)&:\ \frac{3796143}{200},\ \frac{91507442207}{40000},\qquad M_G(Q):\ \frac{18956789}{1000},\ \frac{106357332351}{1000000},
\end{aligned}
\]
all positive, and $\alpha r+\beta s-(N-4)=\frac{147894}{82661}$ at $(P,Q)$.

\paragraph{The rectangle $\mathcal S_2$, $P=\frac{10723}{10000}$, $Q=\frac{101}{100}$.}
\[
K=\begin{pmatrix}491029&46266&18321&-54966&25822\\46266&494314&24492&-53872&18500\\18321&24492&1754&-4314&1710\\-54966&-53872&-4314&11005&-4488\\25822&18500&1710&-4488&1897\end{pmatrix},
\]
\[
\lambda=(-486141,-32644,-58942,-489394),\qquad \xi=-10.
\]
The coefficients that do not depend on $(p,q)$ are
\[
\begin{aligned}
&(c_1,c_2,c_3,c_4,c_9)=\bigl(\frac{2229}{100},\ - \frac{517}{25},\ \frac{1157}{50},\ \frac{45851127}{200},\ \frac{23073251}{100}\bigr),\\
&(c_{10},c_{11},c_{12})=\bigl(\frac{2890071}{20000},\ - \frac{503739}{2000},\ - \frac{112243}{20000}\bigr),\\
&(c_{13},c_{14},c_{15})=\bigl(\frac{148321}{1250},\ \frac{10131}{500},\ \frac{138243}{10000}\bigr),
\end{aligned}
\]
and
\[
\begin{aligned}
&(c_5,c_6)\big|_{p=1}=\bigl(- \frac{10931336}{25},\ \frac{24574209}{100}\bigr),\qquad (c_5,c_6)\big|_{p=P}=\bigl(- \frac{4724014343}{10000},\ \frac{304227411}{1250}\bigr),\\
&(c_7,c_8)\big|_{q=1}=\bigl(\frac{43574319}{200},\ - \frac{22144683}{50}\bigr),\qquad (c_7,c_8)\big|_{q=Q}=\bigl(\frac{8691287}{40},\ - \frac{2238938}{5}\bigr).
\end{aligned}
\]
The leading principal minors are
\[
\begin{aligned}
K&:\ 491029,\ 240581966350,\ 3032868160994,\\
&\phantom{:\ }38878243885314,\ 472981605974794,\\
M_0&:\ \frac{2229}{100},\ \frac{3271}{8},\qquad \kappa_0=\frac{287757}{20000},\\
M_Q&:\ \frac{2890071}{20000},\ \frac{673172595189}{200000000},\\
&\phantom{:\ }\frac{87823398913869827}{2000000000000},\\
M_F(1)&:\ \frac{45851127}{200},\ \frac{273283718119}{32},\qquad M_F(P):\ \frac{45851127}{200},\ \frac{2359940957793551}{400000000},\\
M_G(1)&:\ \frac{43574319}{200},\ \frac{24627229100091}{20000},\qquad M_G(Q):\ \frac{8691287}{40},\ \frac{22511750277}{4000},
\end{aligned}
\]
all positive, and $\alpha r+\beta s-(N-4)=\frac{112746}{83023}$ at $(P,Q)$.

\paragraph{The rectangle $\mathcal S_3$, $P=\frac{2103}{2000}$, $Q=\frac{103}{100}$.}
\[
K=\begin{pmatrix}493468&46525&18573&-55041&25588\\46525&491736&24979&-54330&18510\\18573&24979&1819&-4415&1730\\-55041&-54330&-4415&11107&-4478\\25588&18510&1730&-4478&1870\end{pmatrix},
\]
\[
\lambda=(-489244,-39399,-51323,-487529),\qquad \xi=-34.
\]
The coefficients that do not depend on $(p,q)$ are
\[
\begin{aligned}
&(c_1,c_2,c_3,c_4,c_9)=\bigl(\frac{17767}{25},\ - \frac{2795}{2},\ \frac{17759}{25},\ \frac{5773133}{25},\ \frac{23011477}{100}\bigr),\\
&(c_{10},c_{11},c_{12})=\bigl(\frac{423333}{5000},\ - \frac{839093}{10000},\ - \frac{270501}{5000}\bigr),\\
&(c_{13},c_{14},c_{15})=\bigl(\frac{877}{40},\ \frac{358939}{10000},\ \frac{68733}{2500}\bigr),
\end{aligned}
\]
and
\[
\begin{aligned}
&(c_5,c_6)\big|_{p=1}=\bigl(- \frac{44140593}{100},\ \frac{1188754}{5}\bigr),\qquad (c_5,c_6)\big|_{p=P}=\bigl(- \frac{116650499}{250},\ \frac{471443503}{2000}\bigr),\\
&(c_7,c_8)\big|_{q=1}=\bigl(\frac{5672939}{25},\ - \frac{22041037}{50}\bigr),\qquad (c_7,c_8)\big|_{q=Q}=\bigl(\frac{22537787}{100},\ - \frac{45544661}{100}\bigr).
\end{aligned}
\]
The leading principal minors are
\[
\begin{aligned}
K&:\ 493468,\ 240491404823,\ 3095992435855,\\
&\phantom{:\ }39258835888397,\ 447631527101430,\\
M_0&:\ \frac{17767}{25},\ \frac{165870823}{10000},\qquad \kappa_0=\frac{69499}{5000},\\
M_Q&:\ \frac{423333}{5000},\ \frac{509188542023}{400000000},\\
&\phantom{:\ }\frac{56048675999081}{3200000000},\\
M_F(1)&:\ \frac{5773133}{25},\ \frac{247715232418591}{40000},\qquad M_F(P):\ \frac{5773133}{25},\ \frac{595653537747}{125000},\\
M_G(1)&:\ \frac{5672939}{25},\ \frac{36363509248243}{10000},\qquad M_G(Q):\ \frac{22537787}{100},\ \frac{7796924827}{1600},
\end{aligned}
\]
all positive, and $\alpha r+\beta s-(N-4)=\frac{21810}{16609}$ at $(P,Q)$.

}
\end{proof}

\begin{remark}
The set $\mathcal N_{100}$ is thin: its two boxes have sides of order $10^{-4}$ and $10^{-3}$. This is consistent with \cref{rem:averaging-limit}: in high dimension the gap between the hyperbola and the threshold of \cite{LiLiWei} is of order $N^{-2}$ in the variable $\frac1{p+1}+\frac1{q+1}$. Li, Li and Wei also show that the constant $4$ in their threshold can be replaced by any $c_0>2$ in dimensions large enough, depending on $c_0$ \cite[Remark~1.2 and Theorem~3.2]{LiLiWei}. The smaller box $\bigl[\frac{21609}{20000},\frac{2161}{2000}\bigr]\times\bigl[\frac{20039}{20000},\frac{501}{500}\bigr]\subset\mathcal S_1$ lies outside this refinement as well, for every $c_0>2$. At its lower left corner $\frac1{p+1}+\frac1{q+1}=\frac{1632960000}{1665982751}$, which is smaller than $1-\frac2N+\frac2{N^2}=\frac{4901}{5000}$, and $\beta=\frac{1601560000}{33022751}<49$.
\end{remark}

\section{Critical certificates and entire solutions}\label{sec:calibration}
In this section $(p,q)$ lies on the critical hyperbola, $r,s\geq0$, and $(u,v)$ is a positive classical solution of \eqref{eq:LE} in $\R^N$. The notation is that of \cref{sec:basic,sec:theta,sec:criterion}.

\begin{proposition}\label{prop:calibration}
Let $\mathsf X$ be admissible at $(p,q)$ with margin zero, and assume that
\begin{equation}\label{eq:flux}
\liminf_{R\to\infty}\frac1R\int_{B_{2R}\setminus B_R}W|\mathcal V_\theta|\,dx=0 .
\end{equation}
Then $\mathcal S_\theta+\mathcal P_\theta=0$ in $\R^N$. More precisely, at every point of $\R^N$
\[
\sum_{i,j=1}^5k^{\mathrm{eff}}_{ij}E_i:E_j=0,\qquad \zeta^T\mathsf M\zeta=0,\qquad S(\rho_1A+2\rho_2C+\rho_3B)=0,\qquad \kappa(AB-C^2)=0,
\]
where all coefficients are evaluated at $\theta(x)$.
\end{proposition}
\begin{proof}
By \cref{prop:closed-form} and \eqref{eq:gram}, $\mathcal S_\theta+\mathcal P_\theta$ is the sum of the four displayed quantities, and each of them is nonnegative because the margin is zero. Let $\eta_R$ be as in the proof of \cref{thm:criterion}. By \cref{lem:theta-identity} with $\phi=\eta_R$,
\[
\int\eta_RW(\mathcal S_\theta+\mathcal P_\theta)\,dx\leq\frac{\|\nabla\eta\|_\infty}R\int_{B_{2R}\setminus B_R}W|\mathcal V_\theta|\,dx .
\]
Along a sequence $R_j\to\infty$ the right-hand side tends to zero by \eqref{eq:flux}. By monotone convergence $\int_{\R^N}W(\mathcal S_\theta+\mathcal P_\theta)dx=0$. The integrand is continuous and nonnegative, hence it vanishes, and so does each of its four nonnegative parts.
\end{proof}

\begin{remark}
By \cite{Mitidieri1993,SerrinZou1998}, positive radial entire solutions exist on the critical hyperbola. Whenever one of them satisfies \eqref{eq:flux}, \cref{prop:calibration} forces every critical certificate to vanish along it. For a radial solution, with $e=x/|x|$ and $\rho=|x|$,
\[
E_1=\bigl(f''-\tfrac{f'}\rho\bigr)(e\otimes e)^\circ,\quad E_2=\bigl(h''-\tfrac{h'}\rho\bigr)(e\otimes e)^\circ,\quad (E_3,E_4,E_5)=(A,C,B)\,(e\otimes e)^\circ,
\]
and $C^2=AB$. The first identity of \cref{prop:calibration} then says that the vector
\[
\bigl(f''-f'/\rho,\;h''-h'/\rho,\;A,\;C,\;B\bigr)
\]
lies in the kernel of $\Keff(\theta)$ at every point. The second says that $(S,A,C,B)$ lies in the kernel of $\mathsf M(\theta)$. Since $f''+(N-1)f'/\rho=-F-A$, the first component equals $-F-A-Nf'/\rho$, which involves the Emden--Fowler quantity $\rho f'$ and not only the jet $(F,G,A,C,B)$. A critical certificate is therefore calibrated by the radial entire solutions, to second order. This is the analogue, for the system, of the fact that the classical integral proofs for the scalar Lane--Emden equation become identities on the explicit bubbles at the critical exponent.
\end{remark}

\begin{remark}
Some further facts are relevant to the construction of critical certificates. A natural way to obtain pointwise constraints satisfied by all solutions is the maximum principle for a $P$-function such as $A-a(\theta)(F+G)$. Since $\Delta f=\delta_1$, the Bochner formula and \eqref{eq:gradFG} give
\[
\Delta A=2|H|^2+2F(A-pC)-4H(a,a),\qquad \Delta B=2|J|^2+2G(B-qC)-4J(b,b),
\]
and $\nabla\theta$ is given by \eqref{eq:gradtheta}. At an interior maximum of such a $P$-function, the condition $\nabla P=0$ fixes $Ha$, and the Bochner term $2|H|^2$ has the favourable sign. On the other hand, any constraint valid for every entire solution on the hyperbola holds in particular for the radial ones. By \cref{prop:calibration}, it can enlarge the set of admissible data only if equality holds along those solutions. Finally, the Rellich--Pohozaev identity of \cite{Mitidieri1990,Mitidieri1993}, with the vector field $x$, has bulk coefficient
\[
\frac N{p+1}+\frac N{q+1}-(N-2)=N\Bigl(\frac1{p+1}+\frac1{q+1}-\frac{N-2}N\Bigr),
\]
which is $N$ times the subcritical margin. It vanishes exactly on the hyperbola, and it is positive below it. Since $x$ is not translation invariant, this identity does not enter the pointwise conditions of \cref{def:admissible}. It is, however, the natural quantity to combine with a critical certificate in order to produce the positive margin required in \cref{prop:segment,prop:strip}.
\end{remark}

\section{The Emden--Fowler cylinder and the threshold of Li, Li and Wei}\label{sec:cylinder}
In this section $N\geq3$, $p,q>1$, $\alpha,\beta$ are the scaling exponents of \eqref{eq:LE}, and $(u,v)$ is a positive classical solution of \eqref{eq:LE} in $\R^N$. We write $S^{N-1}$ for the unit sphere, $d\sigma$ for its surface measure, $\omega_N=|S^{N-1}|$, and $\Delta_\sigma$, $\nabla_\sigma$ for the Laplace--Beltrami operator and the tangential gradient on $S^{N-1}$. The number
\[
\delta=\alpha+\beta-(N-2)
\]
measures the distance from the critical hyperbola. Indeed, since $\alpha+\beta=2(p+q+2)/(pq-1)$ and $\alpha+\beta+2=2(p+1)(q+1)/(pq-1)$,
\begin{equation}\label{eq:delta-S}
\frac1{p+1}+\frac1{q+1}=\frac{\alpha+\beta}{\alpha+\beta+2}=1-\frac2{N+\delta},
\end{equation}
so that $(p,q)$ is subcritical, critical or supercritical according as $\delta$ is positive, zero or negative.

The change of variables we use goes back to Emden and Fowler, and it is the one through which the radial problem was understood in \cite{Mitidieri1993,SerrinZou1998}. Here we keep the angular variable. The aim is to see where the difficulty of the non-radial problem lies in these variables, and to compare it with the threshold of \cite{LiLiWei}.

\subsection{The system on the cylinder}
For $t\in\R$ and $\sigma\in S^{N-1}$ put
\[
U(t,\sigma)=e^{\alpha t}u(e^t\sigma),\qquad V(t,\sigma)=e^{\beta t}v(e^t\sigma).
\]

\begin{lemma}\label{lem:cylinder}
The functions $U,V$ are positive, of class $C^2$ on $\R\times S^{N-1}$, and
\begin{equation}\label{eq:cyl}
\begin{aligned}
&U_{tt}+a\,U_t-A\,U+\Delta_\sigma U+V^p=0,\qquad a=N-2-2\alpha,\quad A=\alpha(N-2-\alpha),\\
&V_{tt}+b\,V_t-B\,V+\Delta_\sigma V+U^q=0,\qquad b=N-2-2\beta,\quad B=\beta(N-2-\beta).
\end{aligned}
\end{equation}
\end{lemma}
\begin{proof}
With $r=|x|=e^t$ we have $r^2\bigl(\partial_{rr}+\tfrac{N-1}r\partial_r\bigr)=\partial_{tt}+(N-2)\partial_t$, hence
\[
r^2\Delta u=e^{-\alpha t}\bigl[(\partial_t-\alpha)^2U+(N-2)(\partial_t-\alpha)U+\Delta_\sigma U\bigr]
=e^{-\alpha t}\bigl[U_{tt}+aU_t-AU+\Delta_\sigma U\bigr].
\]
On the other hand $r^2v^p=e^{(2-p\beta)t}V^p=e^{-\alpha t}V^p$, because $p\beta=\alpha+2$. This gives the first equation; the second follows in the same way from $q\alpha=\beta+2$.
\end{proof}

The system \eqref{eq:cyl} is autonomous: dilations of $\R^N$ about the origin become translations in $t$. In particular, the scale-invariant multipliers of \cref{sec:theta} become translation-invariant ones on the cylinder. The ratio $\theta$, for instance, equals $V^{p+1}/(V^{p+1}+U^{q+1})$, since $(p+1)\beta=(q+1)\alpha=\alpha+\beta+2$.

\subsection{The energy identity}
Let
\[
E(t)=\int_{S^{N-1}}\Bigl[U_tV_t-\nabla_\sigma U\cdot\nabla_\sigma V-\frac{A+B}2\,UV+\frac{V^{p+1}}{p+1}+\frac{U^{q+1}}{q+1}\Bigr]d\sigma .
\]

\begin{proposition}\label{prop:energy}
For every $t\in\R$,
\begin{equation}\label{eq:energy}
E'(t)=\delta\int_{S^{N-1}}\Bigl[\,2\,U_tV_t-\frac{\alpha-\beta}2\,\bigl(UV_t-VU_t\bigr)\Bigr]d\sigma .
\end{equation}
\end{proposition}
\begin{proof}
Differentiating under the integral sign and integrating by parts on $S^{N-1}$, the two gradient terms give $\int(\Delta_\sigma V\,U_t+\Delta_\sigma U\,V_t)\,d\sigma$, so that
\[
E'=\int_{S^{N-1}}\Bigl[(U_{tt}+\Delta_\sigma U+V^p)V_t+(V_{tt}+\Delta_\sigma V+U^q)U_t-\frac{A+B}2\,(UV)_t\Bigr]d\sigma .
\]
By \eqref{eq:cyl}, $U_{tt}+\Delta_\sigma U+V^p=-aU_t+AU$ and $V_{tt}+\Delta_\sigma V+U^q=-bV_t+BV$. Therefore
\begin{align*}
E'&=\int_{S^{N-1}}\Bigl[-(a+b)\,U_tV_t+A\,UV_t+B\,VU_t-\frac{A+B}2\,(UV_t+VU_t)\Bigr]d\sigma\\
&=\int_{S^{N-1}}\Bigl[-(a+b)\,U_tV_t+\frac{A-B}2\,(UV_t-VU_t)\Bigr]d\sigma .
\end{align*}
Finally $a+b=2(N-2)-2(\alpha+\beta)=-2\delta$ and $A-B=(\alpha-\beta)(N-2-\alpha-\beta)=-(\alpha-\beta)\delta$.
\end{proof}

All the terms that break the conservation of $E$ carry the factor $\delta$. On the critical hyperbola $E$ is constant, and \eqref{eq:energy} is then the Rellich--Pohozaev identity of \cite{Mitidieri1990,Mitidieri1993}, read on the cylinder. Below the hyperbola $E$ would be monotone if the flux
\[
\mathcal Q(t)=\int_{S^{N-1}}\Bigl[\,2\,U_tV_t-\frac{\alpha-\beta}2\,\bigl(UV_t-VU_t\bigr)\Bigr]d\sigma
\]
had a sign. It has none in general. For the scalar equation $u=v$, $p=q$, the flux reduces to $2\int U_t^2\,d\sigma\geq0$, and this is one way of seeing, on the cylinder, why the integral method of Gidas and Spruck \cite{GidasSpruck} reaches every subcritical exponent. For the system the whole difficulty is the sign of the cross term $U_tV_t$, and no change of variables can supply it.

\subsection{The threshold of Li, Li and Wei}
By \eqref{eq:delta-S}, a condition of the form $\frac1{p+1}+\frac1{q+1}\geq1-\frac2N+\frac{c_0}{N^2}$ with $0<c_0<2N$ is equivalent to
\[
\delta\geq\frac{c_0N}{2N-c_0}.
\]
The theorem of \cite{LiLiWei}, valid for $p,q\geq1$ and $N\geq5$, corresponds to $c_0=4$, that is,
\begin{equation}\label{eq:LLW-delta}
\alpha+\beta\geq N-2+\frac{2N}{N-2},\qquad\hbox{equivalently}\qquad \delta\geq2+\frac4{N-2}.
\end{equation}
The refinement of \cite[Remark~1.2 and Theorem~3.2]{LiLiWei}, with any $c_0>2$ in dimensions large enough depending on $c_0$, corresponds to thresholds $\delta\geq c_0N/(2N-c_0)$, which tend to $c_0/2>1$. In this language, the known results for $N\geq5$ and $p,q$ near the hyperbola say that there is no positive solution when the subcritical margin $\delta$ is at least of order one, and the conjecture asks for every $\delta>0$. With constant multipliers and computer-assisted certificates, the criterion of \cref{sec:semidefinite} reaches $\delta\geq\frac N{N-1}$ for every $N\geq5$ (see the Introduction), which is still of order one. The whole range $\delta>0$ is announced in \cite{OpenAI2026} by a different method. The region of \cref{thm:new} lies at $\delta<2$ in dimension ten, below the threshold $\delta\geq\frac52$ of \eqref{eq:LLW-delta}.

\begin{figure}[t]
\centering
\begin{tikzpicture}
\begin{axis}[width=0.8\linewidth,height=0.5\linewidth,xmode=log,xmin=5,xmax=120,ymin=0,ymax=4,
  xlabel={$N$},ylabel={$\delta=\alpha+\beta-(N-2)$},axis lines=left,font=\small,
  xtick={5,10,20,50,100},xticklabels={5,10,20,50,100},clip=true]
\addplot[fill=cgreen!25,draw=none,domain=5:120,samples=100,forget plot] {2+4/(x-2)} -- (axis cs:120,4) -- (axis cs:5,4) -- cycle;
\addplot[fill=corange!20,draw=none,domain=5:120,samples=100,forget plot] {2+4/(x-2)} -- (axis cs:120,0) -- (axis cs:5,0) -- cycle;
\addplot[cblue,very thick,domain=5:120,samples=100] {2+4/(x-2)};
\addplot[cblue,thick,dashed,domain=5:120,samples=100] {x/(x-1)};
\addplot[cmag,very thick,domain=5:120] {0};
\addplot[only marks,mark=*,mark size=2.4pt,black] coordinates {(10,0.258) (10,0.262) (10,0.292)};
\addplot[only marks,mark=square*,mark size=2.4pt,black] coordinates {(100,0.777) (100,0.341)};
\node[font=\footnotesize,align=center] at (axis cs:22,3.3) {$\delta\geq2+\frac4{N-2}$: \cite{LiLiWei}};
\node[font=\footnotesize,text=cblue,anchor=south] at (axis cs:40,1.05) {$\delta=\frac N{N-1}$ ($c_0=2$): constant multipliers, see Introduction};
\node[font=\footnotesize,align=center] at (axis cs:28,0.55) {not reached by \cite{LiLiWei}};
\node[font=\footnotesize,anchor=west,align=left] at (axis cs:10.5,0.27) {\cref{thm:new}};
\node[font=\footnotesize,anchor=east,align=right] at (axis cs:95,0.56) {\cref{thm:new100}};
\node[font=\footnotesize,text=cmag,anchor=south west] at (axis cs:16,0.0) {critical hyperbola $\delta=0$};
\end{axis}
\end{tikzpicture}
\caption{The subcritical margin $\delta$ of \eqref{eq:delta-S} as a function of the dimension, near the critical hyperbola. Green: the strip $\delta\geq2+\frac4{N-2}$ of \cite{LiLiWei}, written as in \eqref{eq:LLW-delta}. Dashed blue: the threshold $\delta=\frac N{N-1}$, which corresponds to $c_0=2$. It is reached for large $N$, for every $c_0>2$, by \cite[Remark~1.2 and Theorem~3.2]{LiLiWei}, and for every $N\geq5$ by the computer-assisted certificates for constant multipliers described in the Introduction. Orange: subcritical margins not reached by \cite{LiLiWei}; the whole orange region is covered by the result announced in \cite{OpenAI2026}, which is not shown. Dots ($N=10$) and squares ($N=100$): the value of $\delta$ at the upper corners of the rectangles of \cref{thm:new,thm:new100}, which is the smallest margin reached by the pairs of these theorems. These pairs fill only small regions; see \cref{fig:N10,fig:N100}. The other known results of \cref{sec:new-liouville} are not expressed through $\delta$ alone and are not shown.}
\label{fig:delta}
\end{figure}
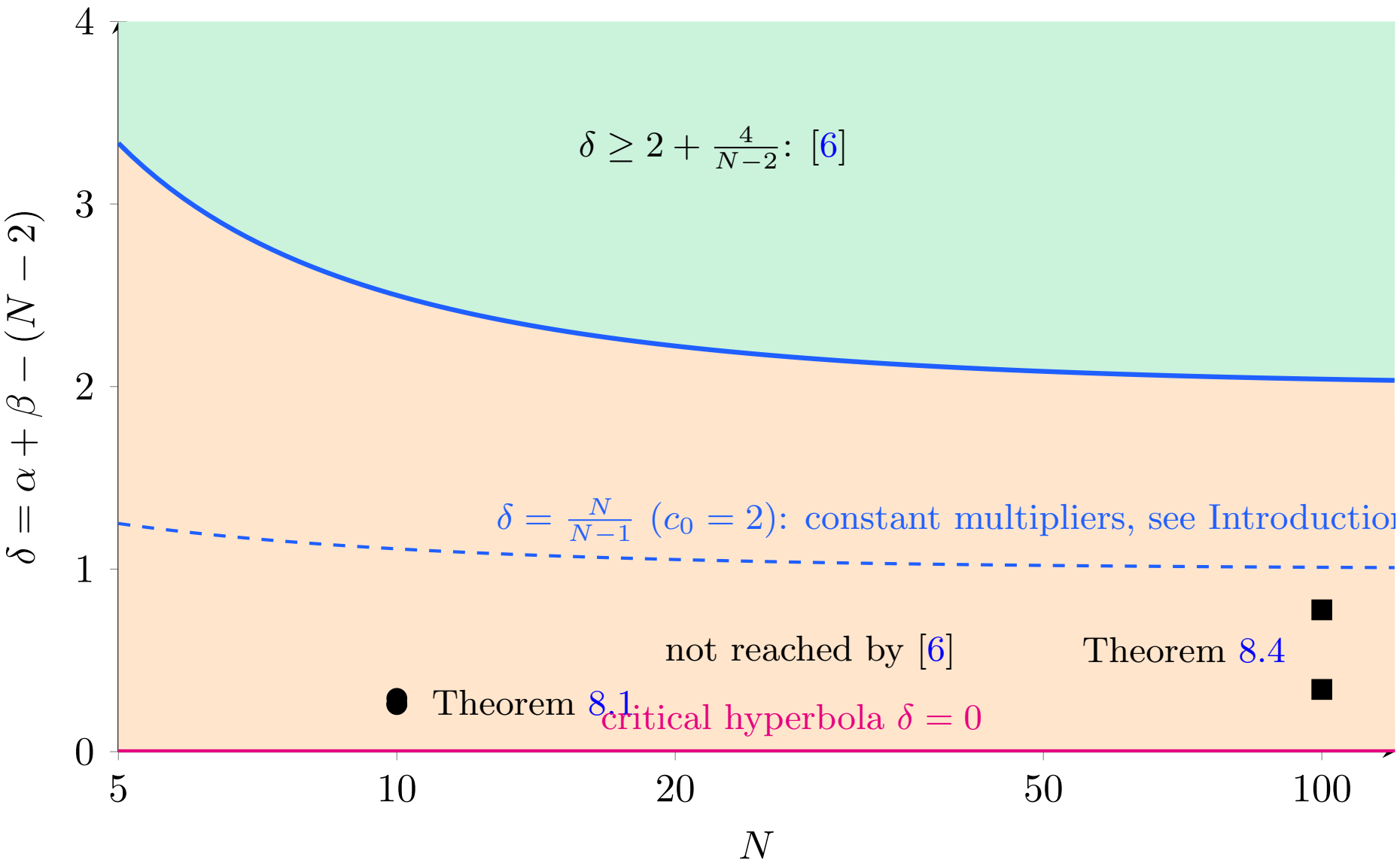

The margins reached by the theorems of \cref{sec:new-liouville} are compared with this threshold in \cref{fig:delta}. The pairs concerned are close to $(1,1)$ in high dimension.

\begin{lemma}\label{lem:pq-near-one}
Let $N\geq5$, and let $p,q>1$ be such that $(p,q)$ is subcritical. Then
\[
1<p,q<\frac{N+4}{N-4},\qquad\hbox{in particular}\qquad p-1,\ q-1<\frac8{N-4}.
\]
\end{lemma}
\begin{proof}
Since $q>1$, $\frac1{q+1}<\frac12$, and subcriticality gives $\frac1{p+1}>\frac{N-2}N-\frac12=\frac{N-4}{2N}$, that is, $p<\frac{N+4}{N-4}$. The bound for $q$ is symmetric.
\end{proof}

\subsection{Radial and angular parts}
For a function $W$ on $\R\times S^{N-1}$ let $\overline W(t)=\omega_N^{-1}\int_{S^{N-1}}W(t,\sigma)\,d\sigma$ be its spherical mean and $W^\perp=W-\overline W$. Then $\int_{S^{N-1}}W^\perp d\sigma=0$, and the Poincar\'e inequality on the sphere, whose first nonzero eigenvalue is $N-1$, gives
\begin{equation}\label{eq:poincare}
\int_{S^{N-1}}|\nabla_\sigma W^\perp|^2d\sigma\geq(N-1)\int_{S^{N-1}}|W^\perp|^2d\sigma .
\end{equation}
Since the mixed terms integrate to zero, the flux splits as
\[
\mathcal Q=\omega_N\Bigl[2\,\overline U_t\,\overline V_t-\frac{\alpha-\beta}2\bigl(\overline U\,\overline V_t-\overline V\,\overline U_t\bigr)\Bigr]
+\int_{S^{N-1}}\Bigl[2\,U^\perp_tV^\perp_t-\frac{\alpha-\beta}2\bigl(U^\perp V^\perp_t-V^\perp U^\perp_t\bigr)\Bigr]d\sigma .
\]
The first part is the flux of the radial problem. The angular part is controlled through \eqref{eq:poincare} by an energy carrying the factor $N-1$, which is large compared with $\delta$ in high dimension. The two parts are coupled only through the nonlinear terms. Averaging \eqref{eq:cyl} over the sphere gives
\begin{equation}\label{eq:mean}
\overline U_{tt}+a\,\overline U_t-A\,\overline U+\overline V^{\,p}+e_1=0,\qquad
\overline V_{tt}+b\,\overline V_t-B\,\overline V+\overline U^{\,q}+e_2=0,
\end{equation}
with
\[
e_1=\overline{V^p}-\overline V^{\,p},\qquad e_2=\overline{U^q}-\overline U^{\,q}.
\]
By Jensen's inequality $e_1,e_2\geq0$. Thus the mean pair solves the radial system up to nonnegative sources. Returning to $\R^N$, the spherical means $\bar u,\bar v$ of $u,v$ satisfy $-\Delta\bar u\geq\bar v^p$, $-\Delta\bar v\geq\bar u^q$. This is the averaging argument of \cite{Mitidieri1996}. Used alone, it leads to the optimal result for the inequalities, nonexistence if and only if $\max\{\alpha,\beta\}\geq N-2$, and it cannot reach the hyperbola, because the defects $e_1,e_2$ are discarded. An improvement of \eqref{eq:LLW-delta} along these lines therefore requires an upper bound for $e_1,e_2$ in terms of the angular parts.

By \cref{lem:pq-near-one} the exponents are nearly linear in high dimension, and for a nearly linear power the Jensen defect is small, provided the function stays comparable to its mean. The next lemma gives the comparison that holds for every positive superharmonic function, and shows that it is sharp.

\begin{lemma}\label{lem:sph-harnack}
Let $N\geq3$ and let $w$ be a positive superharmonic function of class $C^2$ in $\R^N$. Then, for every $x\neq0$,
\[
w(x)\geq2^{2-N}\,\bar w(|x|),\qquad \bar w(\rho)=\frac1{\omega_N\rho^{N-1}}\int_{|y|=\rho}w\,d\sigma_\rho(y).
\]
The constant $2^{2-N}$ cannot be replaced by a larger one in the class of positive superharmonic functions.
\end{lemma}
\begin{proof}
Let $\Gamma(z)=c_N|z|^{2-N}$ be the fundamental solution of $-\Delta$. By the Riesz decomposition theorem and Liouville's theorem for positive harmonic functions (see \cite[Chapter~4]{ArmitageGardiner}),
\[
w(x)=c+\int_{\R^N}\Gamma(x-y)\,d\mu(y),\qquad c=\inf_{\R^N}w\geq0,\qquad \mu=-\Delta w\,dx\geq0 .
\]
Fix $\rho>0$. By Newton's theorem the mean of $\Gamma(\cdot-y)$ over the sphere $\{|x|=\rho\}$ equals $c_N\max\{\rho,|y|\}^{2-N}$. If $|x|=\rho$, then $|x-y|\leq|x|+|y|\leq2\max\{\rho,|y|\}$, hence
\[
\Gamma(x-y)\geq2^{2-N}c_N\max\{\rho,|y|\}^{2-N}.
\]
Integrating in $\mu$ and using Fubini's theorem we get $w(x)-c\geq2^{2-N}\bigl(\bar w(\rho)-c\bigr)$, and the claim follows since $c\geq0$ and $2^{2-N}\leq1$.

For the sharpness, fix $y_0$ with $|y_0|=\rho$, let $\varphi_\varepsilon\geq0$ be a smooth function supported in the ball of radius $\varepsilon$ about $y_0$ with $\int\varphi_\varepsilon=1$, and put $w_\varepsilon=\Gamma*\varphi_\varepsilon$. Then $w_\varepsilon$ is positive, smooth and superharmonic. As $\varepsilon\to0$, $w_\varepsilon(-y_0)\to c_N(2\rho)^{2-N}$ while $\bar w_\varepsilon(\rho)\to c_N\rho^{2-N}$, so the ratio tends to $2^{2-N}$.
\end{proof}

Applied to $v$, which is positive and superharmonic, \cref{lem:sph-harnack} gives $V\geq\kappa_N\overline V$ on $\R\times S^{N-1}$ with $\kappa_N=2^{2-N}$, and similarly for $U$.

\begin{proposition}\label{prop:defect}
Let $1<p\leq2$. Then, for every $t\in\R$,
\[
0\leq e_1(t)\leq\frac{p(p-1)}2\,\kappa_N^{p-2}\,\overline V(t)^{p-2}\;\overline{(V^\perp)^2}(t),\qquad \kappa_N=2^{2-N},
\]
and the same bound holds for $e_2$ with $q,U$ in place of $p,V$ when $1<q\leq2$.
\end{proposition}
\begin{proof}
Fix $(t,\sigma)$ and write $V=\overline V+V^\perp$. By Taylor's formula with integral remainder,
\[
V^p=\overline V^{\,p}+p\,\overline V^{\,p-1}V^\perp+p(p-1)\,(V^\perp)^2\int_0^1(1-\tau)\bigl(\overline V+\tau V^\perp\bigr)^{p-2}d\tau .
\]
For $0\leq\tau\leq1$ the number $\overline V+\tau V^\perp=(1-\tau)\overline V+\tau V$ is at least $\min\{\overline V,V\}\geq\kappa_N\overline V$, by \cref{lem:sph-harnack} and $\kappa_N\leq1$. Since $p-2\leq0$, the integrand is at most $(1-\tau)(\kappa_N\overline V)^{p-2}$, and $\int_0^1(1-\tau)d\tau=\frac12$. Averaging over the sphere, the linear term disappears, and the claim follows.
\end{proof}

\begin{remark}\label{rem:coupling}
In the range of \cref{lem:pq-near-one} the factor $p(p-1)/2$ is smaller than $8/(N-4)$, while the Poincar\'e inequality \eqref{eq:poincare} gains the factor $N-1$ on the angular part. Taken together, these two facts would make the coupling in \eqref{eq:mean} small compared with the angular energy, of relative size $O(N^{-2})$. The obstruction is the factor $\kappa_N^{p-2}=2^{(N-2)(2-p)}$. Since $2-p>1-\frac8{N-4}$ by \cref{lem:pq-near-one}, this factor grows exponentially with $N$, and by the sharpness part of \cref{lem:sph-harnack} no argument based only on superharmonicity can remove it. What would be needed is a comparison
\[
v(x)\geq c_N\,\bar v(|x|),\qquad u(x)\geq c_N\,\bar u(|x|)\qquad\hbox{for all }x\neq0,
\]
for positive solutions of \eqref{eq:LE}, with $c_N^{-1}$ growing at most polynomially in $N$. The extremal configuration of \cref{lem:sph-harnack} is a measure concentrated at one point of a sphere. For a solution of the system the measure $-\Delta v\,dx=u^q\,dx$ is spread out, and $u$ is itself superharmonic, so the extremal configuration cannot occur. We have not been able to turn this into a quantitative estimate. Once such a comparison is available, \cref{prop:defect} bounds the defects $e_1,e_2$ by the angular parts with a constant that is small in high dimension, and the problem is reduced to the radial system \eqref{eq:mean} with small nonnegative sources, coupled to the angular flux. We do not pursue here the question of how small these sources must be for the radial argument to close.
\end{remark}

\subsection{Comparison with the linearized system}
We keep the setting of this section: $N\geq3$, $p,q>1$, and $(u,v)$ is a positive classical solution of \eqref{eq:LE} in $\R^N$. Here we measure the angular oscillation in mean square rather than pointwise. For a continuous function $w$ on $\R^N$ and $s>0$ let
\[
\bar w(s)=\fint_{S^{N-1}}w(s\eta)\,d\eta,\qquad \|w^\perp(s)\|=\Bigl(\fint_{S^{N-1}}|w(s\eta)-\bar w(s)|^2d\eta\Bigr)^{1/2},
\]
where $\fint_{S^{N-1}}$ is the mean over the sphere, and, when $\bar w(s)>0$,
\[
\varrho_w(s)=\frac{\|w^\perp(s)\|}{\bar w(s)},\qquad \Lambda_w=\sup_{s>0}\frac{\max_{|x|=s}w(x)}{\bar w(s)}\in[1,\infty].
\]
The idea is to compare the oscillation of $v$ with that of $u^q$, and the oscillation of $u$ with that of $v^p$, through the linear operator $-\Delta$. This is done mode by mode in spherical harmonics. We write $\mathcal H_k$ for the space of spherical harmonics of degree $k$ on $S^{N-1}$. We recall the Funk--Hecke formula for the Newtonian kernel; see \cite[Chapter~IV]{SteinWeiss}. For $r,s>0$, $r\neq s$, $\xi\in S^{N-1}$ and $Y\in\mathcal H_k$,
\begin{equation}\label{eq:funk-hecke}
\fint_{S^{N-1}}|r\xi-s\eta|^{2-N}\,Y(\eta)\,d\eta=\frac{N-2}{2k+N-2}\,\frac{\min\{r,s\}^k}{\max\{r,s\}^{k+N-2}}\,Y(\xi).
\end{equation}
For $k=0$ this is Newton's theorem used in \cref{lem:sph-harnack}. The factor $(N-2)/(2k+N-2)$ is the gain coming from the linear operator. It equals $1$ on the means, $(N-2)/N$ on the harmonics of degree one, and is at most $(N-2)/(N+2)$ on all higher degrees.

\begin{lemma}\label{lem:oscillation-transfer}
Let $f\geq0$ be continuous in $\R^N$, let $w=c+\Gamma*f$ with $c\geq0$ and $\Gamma*f$ finite, and assume that the components of $f(s\,\cdot)$ in $\mathcal H_k$ vanish for $k=1,\dots,m-1$ and every $s>0$, where $m\in\{1,2\}$. Then, for every $r>0$,
\[
\varrho_w(r)\leq\frac{N-2}{2m+N-2}\,\sup_{s>0}\varrho_f(s),
\]
where the supremum is taken over the $s$ with $\bar f(s)>0$; if $\bar f\equiv0$ there is nothing to prove.
\end{lemma}
\begin{proof}
Write $\Gamma=c_N|z|^{2-N}$. In polar coordinates $y=s\eta$,
\[
\Gamma*f(r\xi)=c_N\,\omega_N\int_0^\infty\Bigl(\fint_{S^{N-1}}|r\xi-s\eta|^{2-N}f(s\eta)\,d\eta\Bigr)s^{N-1}ds .
\]
For fixed $r\neq s$ the zonal kernel $\eta\mapsto|r\xi-s\eta|^{2-N}$ is bounded, and by \eqref{eq:funk-hecke} the inner integral, as an operator on $L^2(S^{N-1})$, acts on $\mathcal H_k$ as multiplication by
\[
m_k(r,s)=\frac{N-2}{2k+N-2}\,\min\{r,s\}^k\max\{r,s\}^{-k-N+2}.
\] Since $0<m_k(r,s)\leq\frac{N-2}{2m+N-2}\max\{r,s\}^{2-N}$ for $k\geq m$, the mean-zero part of the inner integral has $L^2$ mean norm at most
\[
\frac{N-2}{2m+N-2}\,\max\{r,s\}^{2-N}\,\|f^\perp(s)\|,
\]
and its mean equals $\max\{r,s\}^{2-N}\bar f(s)$. The set $s=r$ has measure zero. By Minkowski's integral inequality and the bound $\|f^\perp(s)\|\leq\bigl(\sup\varrho_f\bigr)\bar f(s)$,
\begin{align*}
\|w^\perp(r)\|&\leq\frac{N-2}{2m+N-2}\Bigl(\sup\varrho_f\Bigr)\,c_N\omega_N\int_0^\infty\max\{r,s\}^{2-N}\bar f(s)\,s^{N-1}ds\\
&=\frac{N-2}{2m+N-2}\Bigl(\sup\varrho_f\Bigr)\bigl(\bar w(r)-c\bigr),
\end{align*}
and $\bar w(r)-c\leq\bar w(r)$.
\end{proof}

The nonlinear step costs the factor $q\Lambda_u^{q-1}$.

\begin{lemma}\label{lem:power-oscillation}
For every $s>0$, $\varrho_{u^q}(s)\leq q\,\Lambda_u^{\,q-1}\,\varrho_u(s)$, and similarly $\varrho_{v^p}(s)\leq p\,\Lambda_v^{\,p-1}\,\varrho_v(s)$.
\end{lemma}
\begin{proof}
The mean minimizes the mean-square distance to constants, so $\|(u^q)^\perp(s)\|\leq\bigl(\fint|u^q-\bar u^{\,q}|^2\bigr)^{1/2}$. By the mean value theorem $|a^q-b^q|\leq q\max\{a,b\}^{q-1}|a-b|$ for $a,b>0$, and $\max\{u(s\eta),\bar u(s)\}\leq\Lambda_u\bar u(s)$. Hence $\|(u^q)^\perp(s)\|\leq q\Lambda_u^{q-1}\bar u(s)^{q-1}\|u^\perp(s)\|$. Finally $\overline{u^q}(s)\geq\bar u(s)^q$ by Jensen's inequality.
\end{proof}

\begin{theorem}\label{thm:even-rigidity}
Let $N\geq3$, $p,q>1$, and let $(u,v)$ be a positive classical solution of \eqref{eq:LE} in $\R^N$ which is even, $u(-x)=u(x)$, $v(-x)=v(x)$, and satisfies $\Lambda_u,\Lambda_v<\infty$ and
\begin{equation}\label{eq:even-condition}
\Bigl(\frac{N-2}{N+2}\Bigr)^2pq\,\Lambda_u^{\,q-1}\Lambda_v^{\,p-1}<1 .
\end{equation}
Then $u$ and $v$ are radial. In particular, if $(p,q)$ is subcritical, no positive solution of \eqref{eq:LE} is even and satisfies \eqref{eq:even-condition}.
\end{theorem}
\begin{proof}
By the Riesz decomposition, as in the proof of \cref{lem:sph-harnack}, $v=c_v+\Gamma*u^q$ and $u=c_u+\Gamma*v^p$ with $c_u,c_v\geq0$. The functions $u^q,v^p$ are even, so their components of odd degree vanish, in particular those of degree one, and \cref{lem:oscillation-transfer} applies with $m=2$. Together with \cref{lem:power-oscillation} it gives
\[
\sup\varrho_v\leq\frac{N-2}{N+2}\,q\Lambda_u^{q-1}\sup\varrho_u\leq\Bigl(\frac{N-2}{N+2}\Bigr)^2pq\,\Lambda_u^{q-1}\Lambda_v^{p-1}\sup\varrho_v .
\]
Since $\varrho_v\leq\Lambda_v<\infty$, \eqref{eq:even-condition} forces $\varrho_v\equiv0$, that is, $v$ is radial. Then $u^q=-\Delta v$ is radial, hence so is $u$. Positive radial solutions do not exist below the critical hyperbola \cite{Mitidieri1993}.
\end{proof}

\begin{remark}\label{rem:linearized}
\Cref{thm:even-rigidity} shows what the comparison with the linearized system gives, and where it stops.

First, the harmonics of degree one cannot be treated in this way. Without evenness, \cref{lem:oscillation-transfer} only gives the factor $(N-2)/N$, and the corresponding product $\bigl(\frac{N-2}N\bigr)^2pq$ is larger than one near the hyperbola; for $p=q=\frac{N+2}{N-2}$ it equals $\bigl(\frac{N+2}N\bigr)^2$. This is not a defect of the method. On the critical hyperbola the translates of the positive radial solutions of \cite{Mitidieri1993,SerrinZou1998} are entire solutions that are not radial about the origin, and translating by a small vector introduces, to first order, exactly a harmonic of degree one. The same configuration shows that the comparison $v\geq c_N\bar v$ of \cref{rem:coupling} cannot hold with a subexponential constant for an arbitrary choice of the origin: rescaled translates of a critical ground state concentrate $-\Delta v=u^q$ near one point of a sphere, which is the extremal configuration of \cref{lem:sph-harnack}. In a proof by contradiction the origin must therefore be chosen in relation to the solution, for instance at a point where $u+v$ is close to its supremum, as in the doubling argument of \cite{PQS2007}.

Second, on the harmonics of degree at least two the linear gain is exactly balanced by the nonlinearity at the critical exponent of the scalar case: for $p=q=\frac{N+2}{N-2}$,
\[
\Bigl(\frac{N-2}{N+2}\Bigr)^2pq=1 .
\]
So, with this crude measure of oscillation, the linearized comparison has no margin at the critical point. Below the hyperbola the margin is positive but small. Condition \eqref{eq:even-condition} then asks for $\Lambda_u^{q-1}\Lambda_v^{p-1}$ to be close to one. Because $p-1,q-1<\frac8{N-4}$ (\cref{lem:pq-near-one}), this allows $\Lambda_u,\Lambda_v$ to be large, but only by a factor of order $\exp(O(\varepsilon N))$ when the margin is $\varepsilon$. The factors $\min\{r,s\}^k/\max\{r,s\}^k$ in \eqref{eq:funk-hecke}, which we discarded, are the natural source of additional room. To keep them one must replace the supremum of $\varrho$ by a weighted norm in the radial variable adapted to the radial linearized operator, and this is the point at which the comparison with the linearized system has to be carried out in earnest.
\end{remark}

\subsection{Keeping the radial factors: comparison with the singular solution}
We keep the setting and the notation of the previous subsection. The radial factors in \eqref{eq:funk-hecke}, namely the ratios $\min\{r,s\}^k/\max\{r,s\}^k$, are invisible when the oscillation is measured relative to the spherical mean, because the mean may be concentrated at one radius. They become effective when the oscillation is measured on the Emden--Fowler scale, that is, in the norms $\sup_s s^\gamma\|w^\perp(s)\|$. The reason is that powers of $|x|$ are eigenfunctions of the radial part of the problem.

\begin{lemma}\label{lem:powers}
Let $k\geq1$ and $1<\gamma<N+1$. For every $r>0$,
\[
\frac{N-2}{2k+N-2}\int_0^\infty\frac{\min\{r,s\}^k}{\max\{r,s\}^{k+N-2}}\,s^{-\gamma}s^{N-1}\,ds=\frac{(N-2)\,r^{2-\gamma}}{(k+N-\gamma)(k+\gamma-2)}\leq\frac{(N-2)\,r^{2-\gamma}}{(\gamma-1)(N+1-\gamma)} .
\]
\end{lemma}
\begin{proof}
The integral over $(0,r)$ equals $r^{2-\gamma}/(k+N-\gamma)$ and the integral over $(r,\infty)$ equals $r^{2-\gamma}/(k+\gamma-2)$; both converge since $k+N-\gamma>0$ and $k+\gamma-2>0$. Their sum is $(2k+N-2)r^{2-\gamma}/\bigl((k+N-\gamma)(k+\gamma-2)\bigr)$. Finally
\[
(k+N-\gamma)(k+\gamma-2)=k(k+N-2)+(\gamma-2)(N-\gamma)
\]
is increasing in $k\geq1$, and for $k=1$ it equals $(\gamma-1)(N+1-\gamma)$.
\end{proof}

The identity $(k+N-\gamma)(k+\gamma-2)=k(k+N-2)+(\gamma-2)(N-\gamma)$ simply says that $-\Delta\bigl(|x|^{2-\gamma}Y\bigr)=\bigl(k(k+N-2)+(\gamma-2)(N-\gamma)\bigr)|x|^{-\gamma}Y$ for $Y\in\mathcal H_k$. For $\gamma=\beta+2$ and $\gamma=\alpha+2$ the numbers $(\gamma-2)(N-\gamma)$ are the coefficients $B$ and $A$ of \eqref{eq:cyl}, and
\[
B+N-1=(\beta+1)(N-1-\beta),\qquad A+N-1=(\alpha+1)(N-1-\alpha).
\]

\begin{theorem}\label{thm:below-singular}
Let $N\geq3$, $p,q>1$, $\alpha,\beta<N-1$, and let $(u,v)$ be a positive classical solution of \eqref{eq:LE} in $\R^N$. Assume that there are constants $C_u,C_v>0$ such that
\[
u(x)\leq C_u|x|^{-\alpha},\qquad v(x)\leq C_v|x|^{-\beta}\qquad\hbox{for all }x\neq0,
\]
and that
\begin{equation}\label{eq:below-singular}
pq\,C_u^{\,q-1}C_v^{\,p-1}<(\alpha+1)(N-1-\alpha)(\beta+1)(N-1-\beta).
\end{equation}
Then $u$ and $v$ are radial. In particular, if $(p,q)$ is subcritical, there is no such solution.
\end{theorem}
\begin{proof}
Put $a_u=\sup_{s>0}s^\alpha\|u^\perp(s)\|$ and $a_v=\sup_{s>0}s^\beta\|v^\perp(s)\|$. Since $\|u^\perp(s)\|\leq\max_{|x|=s}u\leq C_us^{-\alpha}$, we have $a_u\leq C_u$, and similarly $a_v\leq C_v$. As in the proof of \cref{lem:power-oscillation},
\[
\|(u^q)^\perp(s)\|\leq q\,\bigl(\max_{|x|=s}u\bigr)^{q-1}\|u^\perp(s)\|\leq q\,C_u^{q-1}a_u\,s^{-\alpha(q-1)-\alpha}=q\,C_u^{q-1}a_u\,s^{-(\beta+2)},
\]
because $q\alpha=\beta+2$. The decay of $v$ gives $\inf v=0$, so $v=\Gamma*u^q$ by the Riesz decomposition, as in the proof of \cref{lem:sph-harnack}. We argue as in the proof of \cref{lem:oscillation-transfer}, with $m=1$. The multipliers $m_k(r,s)$ decrease in $k$, so the mean-zero part of the inner integral has mean norm at most $m_1(r,s)\|(u^q)^\perp(s)\|$. Using $c_N\omega_N=1/(N-2)$ and \cref{lem:powers} with $k=1$, $\gamma=\beta+2\in(1,N+1)$, we get
\[
\|v^\perp(r)\|\leq q\,C_u^{q-1}a_u\,\frac{r^{-\beta}}{(\beta+1)(N-1-\beta)} ,\qquad\hbox{that is,}\qquad a_v\leq\frac{q\,C_u^{q-1}}{(\beta+1)(N-1-\beta)}\,a_u .
\]
In the same way $a_u\leq p\,C_v^{p-1}a_v/\bigl((\alpha+1)(N-1-\alpha)\bigr)$. By \eqref{eq:below-singular} the two inequalities give $a_v<a_v$ unless $a_v=0$. Hence $v$ is radial, so is $u^q=-\Delta v$, and so is $u$. The last assertion follows from \cite{Mitidieri1993}.
\end{proof}

The comparison function in \cref{thm:below-singular} is the singular solution. When $\alpha,\beta<N-2$, the pair $U_0|x|^{-\alpha}$, $V_0|x|^{-\beta}$ solves \eqref{eq:LE} in $\R^N\setminus\{0\}$ exactly when $V_0^p=AU_0$ and $U_0^q=BV_0$, that is, when $(U_0,V_0)$ is the constant solution of \eqref{eq:cyl}. Then $U_0^{q-1}V_0^{p-1}=AB$, and with $C_u=\lambda U_0$, $C_v=\mu V_0$ condition \eqref{eq:below-singular} reads
\begin{equation}\label{eq:mode-one}
pq\,AB\,\lambda^{q-1}\mu^{p-1}<(A+N-1)(B+N-1).
\end{equation}
For $\lambda=\mu=1$, equality in \eqref{eq:mode-one} is exactly the condition for the linearization of \eqref{eq:cyl} at the constant solution to have a time-independent mode of degree one; the strict inequality says that these modes are damped. In the symmetric case $p=q$, where $\alpha=\beta=2/(p-1)$ and $(p-1)A=2(N-2-\alpha)$, it reads
\[
pA<A+N-1\iff 2(N-2-\alpha)<N-1\iff p<\frac{N+1}{N-3}\quad(N>3),
\]
which contains the whole subcritical range $p<\frac{N+2}{N-2}$. At the critical point $p=q=\frac{N+2}{N-2}$ one has $A=B=\frac{(N-2)^2}4$, and the ratio of the two sides of \eqref{eq:mode-one} with $\lambda=\mu=1$ equals $\bigl(1-\frac4{N^2}\bigr)^2$.

\begin{remark}\label{rem:below-singular}
Compared with \cref{thm:even-rigidity}, \cref{thm:below-singular} needs neither evenness nor a bound on $\Lambda_u,\Lambda_v$. The harmonics of degree one are now controlled. They no longer meet the obstruction of \cref{rem:linearized}, because a translate of a solution is not bounded by $C|x|^{-\alpha}$ with a constant independent of the translation. The theorem holds on the hyperbola as well, so its whole content lies in the pointwise bound below a multiple of the singular solution, and the subcritical margin $\delta$ has to enter there. The room left by \eqref{eq:mode-one} is small in high dimension. Near the symmetric critical point, \cref{lem:pq-near-one} and the value $\bigl(1-\frac4{N^2}\bigr)^2$ show that \eqref{eq:mode-one} allows $\lambda^{q-1}\mu^{p-1}$ to exceed one only by about $\frac8{N^2}$, that is, $\lambda$ and $\mu$ may exceed one only by a factor $1+O(N^{-1})$. What is needed to improve \eqref{eq:LLW-delta} along these lines is therefore an estimate
\[
u(x)\leq(1+\varepsilon_N)\,U_0|x-x_0|^{-\alpha},\qquad v(x)\leq(1+\varepsilon_N)\,V_0|x-x_0|^{-\beta},
\]
with $\varepsilon_N=O(N^{-1})$, for a suitable centre $x_0$ and for positive solutions with subcritical margin $\delta\geq\delta_0$, where $\delta_0<1$ is fixed. For the spherical means, estimates of this type with some constant follow from the supersolution inequalities $-\Delta\bar u\geq\bar v^p$, $-\Delta\bar v\geq\bar u^q$ by the method of \cite{Mitidieri1996}. The difficulty is the sharp constant, together with the passage from the means to the maxima on spheres, which is again the problem of \cref{rem:coupling}.
\end{remark}

\subsection{Taylor's formula around the spherical means}
We keep the setting and the notation of the two previous subsections. In the proofs of \cref{lem:power-oscillation} and \cref{thm:below-singular} the angular part of $u^q$ was estimated through the maximum of $u$ on spheres. Expanding $u^q$ around the spherical mean separates a linear part, which involves the mean only, from a quadratic remainder carrying the factor $q-1$. The remainder is controlled by the following elementary inequality, in which no lower bound for $u$ is needed.

\begin{lemma}\label{lem:taylor}
Let $1<q\leq2$, $y>0$ and $x\geq0$. Then
\[
0\leq x^q-y^q-q\,y^{q-1}(x-y)\leq(q-1)\,y^{q-2}(x-y)^2 .
\]
\end{lemma}
\begin{proof}
The left inequality is the convexity of $x\mapsto x^q$. If $x\geq y$, Taylor's formula with integral remainder gives
\[
x^q-y^q-q\,y^{q-1}(x-y)=q(q-1)(x-y)^2\int_0^1(1-\tau)\bigl(y+\tau(x-y)\bigr)^{q-2}d\tau\leq\frac{q(q-1)}2\,y^{q-2}(x-y)^2,
\]
since $q-2\leq0$, and $q/2\leq1$. If $0\leq x<y$, write $x=y(1-\sigma)$ with $0<\sigma\leq1$. The claim becomes $F(\sigma)\geq0$, where
\[
F(\sigma)=(q-1)\sigma^2-(1-\sigma)^q+1-q\sigma .
\]
We have $F(0)=F'(0)=0$, $F(1)=0$, and $F''(\sigma)=(q-1)\bigl(2-q(1-\sigma)^{q-2}\bigr)$. The function $\sigma\mapsto q(1-\sigma)^{q-2}$ is nondecreasing, so $F$ is convex on an interval $[0,\sigma_*]$ and concave on $[\sigma_*,1]$, with $\sigma_*\in[0,1]$. On $[0,\sigma_*]$ convexity and $F(0)=F'(0)=0$ give $F\geq0$. On $[\sigma_*,1]$ concavity gives $F\geq\min\{F(\sigma_*),F(1)\}\geq0$.
\end{proof}

For $s>0$ we measure the relative oscillation of $u$ on the sphere of radius $s$ in the uniform norm,
\[
b_u=\sup_{s>0}\ \max_{|x|=s}\frac{|u(x)-\bar u(s)|}{\bar u(s)},
\]
and similarly $b_v$. If $\Lambda_u$ is the quantity of the previous subsections, then $b_u\leq\max\{\Lambda_u-1,1\}$.

\begin{theorem}\label{thm:taylor}
Let $N\geq3$, $1<p,q\leq2$, $\alpha,\beta<N-1$, and let $(u,v)$ be a positive classical solution of \eqref{eq:LE} in $\R^N$ with $b_u,b_v<\infty$. Assume that the spherical means satisfy
\[
\bar u(s)\leq C_u\,s^{-\alpha},\qquad \bar v(s)\leq C_v\,s^{-\beta}\qquad\hbox{for all }s>0,
\]
and that
\begin{equation}\label{eq:taylor-condition}
\bigl(q+(q-1)b_u\bigr)\bigl(p+(p-1)b_v\bigr)\,C_u^{\,q-1}C_v^{\,p-1}<(\alpha+1)(N-1-\alpha)(\beta+1)(N-1-\beta).
\end{equation}
Then $u$ and $v$ are radial. In particular, if $(p,q)$ is subcritical, there is no such solution.
\end{theorem}
\begin{proof}
Fix $s>0$ and put $R=u^q-\bar u^{\,q}-q\,\bar u^{\,q-1}u^\perp$ on the sphere of radius $s$. Then
\[
(u^q)^\perp=q\,\bar u^{\,q-1}u^\perp+R^\perp .
\]
Removing the mean does not increase the $L^2$ mean norm, so $\|R^\perp(s)\|\leq\|R(s)\|$. By \cref{lem:taylor}, $0\leq R\leq(q-1)\bar u^{\,q-2}(u^\perp)^2\leq(q-1)\,b_u\,\bar u^{\,q-1}|u^\perp|$, hence
\[
\|(u^q)^\perp(s)\|\leq\bigl(q+(q-1)b_u\bigr)\,\bar u(s)^{q-1}\,\|u^\perp(s)\|\leq\bigl(q+(q-1)b_u\bigr)\,C_u^{q-1}\,s^{-\alpha(q-1)}\|u^\perp(s)\|.
\]
Since $v\leq(1+b_v)\bar v$ and $\bar v(s)\to0$ as $s\to\infty$, we have $\inf v=0$ and $v=\Gamma*u^q$. Put $a_u=\sup_s s^\alpha\|u^\perp(s)\|\leq b_uC_u$ and $a_v=\sup_ss^\beta\|v^\perp(s)\|\leq b_vC_v$. Arguing as in the proof of \cref{thm:below-singular}, with the last display in place of the estimate through the maximum, we obtain
\[
a_v\leq\frac{q+(q-1)b_u}{(\beta+1)(N-1-\beta)}\,C_u^{q-1}a_u,\qquad a_u\leq\frac{p+(p-1)b_v}{(\alpha+1)(N-1-\alpha)}\,C_v^{p-1}a_v .
\]
By \eqref{eq:taylor-condition}, $a_v=0$. The conclusion follows as before.
\end{proof}

\begin{remark}\label{rem:taylor}
Two things have changed with respect to \cref{thm:below-singular}. The constants $C_u,C_v$ now bound only the spherical means, so the passage from the means to the maxima on spheres has disappeared from the main term. The oscillation enters only through the factors $q+(q-1)b_u$ and $p+(p-1)b_v$. For small oscillation these are $q\bigl(1+\frac{q-1}qb_u\bigr)$, compared with $q(1+b_u)^{q-1}\approx q\bigl(1+(q-1)b_u\bigr)$ in \cref{thm:below-singular}, so the correction is smaller by the factor $q$.

When $C_u,C_v$ are the singular constants $U_0,V_0$, condition \eqref{eq:taylor-condition} reads
\[
\Bigl(1+\frac{q-1}q\,b_u\Bigr)\Bigl(1+\frac{p-1}p\,b_v\Bigr)\,pq\,AB<(A+N-1)(B+N-1).
\]
At the symmetric critical point the ratio $pqAB/\bigl((A+N-1)(B+N-1)\bigr)$ equals $\bigl(1-\frac4{N^2}\bigr)^2$, and $\frac{p-1}p=\frac4{N+2}$. The condition then allows a relative oscillation $b_u=b_v$ up to about $\frac1N$. The Liouville problem is thus reduced to two estimates of different nature:
\begin{enumerate}
\item a sharp bound for the spherical means, $\bar u\leq U_0r^{-\alpha}$ and $\bar v\leq V_0r^{-\beta}$, which concerns the radial supersolution system satisfied by the means, as in \cite{Mitidieri1996};
\item a bound $b_u,b_v=O(N^{-1})$ for the relative angular oscillation, for a suitable choice of the origin.
\end{enumerate}
The second estimate is a smallness statement on the angular part, which \cref{lem:taylor} does not provide. The first is an inequality for an ordinary differential system, and the room left by \eqref{eq:taylor-condition} allows a small loss in it.
\end{remark}

\subsection{Bounds for the spherical means}
We keep the setting and the notation of this section, and we now look at the first of the two estimates of \cref{rem:taylor}. By \cref{eq:mean} and Jensen's inequality, the spherical means $\bar u,\bar v$ of a positive solution are positive radial functions of class $C^2$ on $\R^N$ satisfying
\begin{equation}\label{eq:mean-super}
-\Delta\bar u\geq\bar v^{\,p},\qquad -\Delta\bar v\geq\bar u^{\,q}\qquad\hbox{in }\R^N .
\end{equation}
Only this information is used below. For $p>2/(N-2)$ put
\[
\kappa_p=\frac{N-2}{\dfrac1N+\dfrac1{(N-2)p-2}}=\frac{N(N-2)\bigl((N-2)p-2\bigr)}{(N-2)p-2+N},
\]
and define $\kappa_q$ in the same way.

\begin{lemma}\label{lem:radial-super}
Let $w$ be a positive radial superharmonic function of class $C^2$ in $\R^N$, $N\geq3$, and write $w=w(r)$. Then, for $0<s\leq r$,
\[
w(s)\geq w(r)\qquad\hbox{and}\qquad w(t)\geq\Bigl(\frac rt\Bigr)^{N-2}w(r)\quad\hbox{for }t\geq r .
\]
\end{lemma}
\begin{proof}
Since $(r^{N-1}w')'=r^{N-1}\Delta w\leq0$ and $r^{N-1}w'(r)\to0$ as $r\to0$, we have $w'\leq0$, which is the first inequality. Put $\xi=r^{2-N}$. Then $\frac{dw}{d\xi}=-\frac{r^{N-1}w'}{N-2}$, and
\[
\frac{d^2w}{d\xi^2}=\frac{r^{N-1}}{(N-2)^2}\,(r^{N-1}w')'\leq0 .
\]
Thus $w$ is a concave function of $\xi\in(0,\infty)$, and it is positive. For $0<\xi\leq\xi_0$ concavity gives $w(\xi)\geq\frac\xi{\xi_0}w(\xi_0)+\bigl(1-\frac\xi{\xi_0}\bigr)\liminf_{\eta\to0}w(\eta)\geq\frac\xi{\xi_0}w(\xi_0)$. With $\xi=t^{2-N}$, $\xi_0=r^{2-N}$, this is the second inequality.
\end{proof}

\begin{proposition}\label{prop:mean-bound}
Let $N\geq3$, $p,q>1$ with $pq>1$ and $(N-2)p>2$, $(N-2)q>2$, and let $\bar u,\bar v$ be positive radial functions of class $C^2$ in $\R^N$ satisfying \eqref{eq:mean-super}. Then, for every $r>0$,
\[
r^\alpha\bar u(r)\leq\bigl(\kappa_p\,\kappa_q^{\,p}\bigr)^{\frac1{pq-1}},\qquad r^\beta\bar v(r)\leq\bigl(\kappa_q\,\kappa_p^{\,q}\bigr)^{\frac1{pq-1}} .
\]
For the constants $C_u,C_v$ on the right-hand sides, $C_u^{\,q-1}C_v^{\,p-1}=\kappa_p\kappa_q$.
\end{proposition}
\begin{proof}
By the Riesz decomposition, as in the proof of \cref{lem:sph-harnack}, $\bar u\geq\Gamma*\bar v^{\,p}$. For radial functions this reads
\[
\bar u(r)\geq\frac1{N-2}\Bigl(r^{2-N}\int_0^r\bar v(s)^p\,s^{N-1}ds+\int_r^\infty\bar v(t)^p\,t\,dt\Bigr).
\]
By \cref{lem:radial-super} applied to $\bar v$, the first integral is at least $\bar v(r)^pr^N/N$, and the second is at least
\[
\bar v(r)^p\,r^{(N-2)p}\int_r^\infty t^{1-(N-2)p}dt=\frac{\bar v(r)^p\,r^2}{(N-2)p-2}.
\]
Hence $\bar u(r)\geq\bar v(r)^pr^2/\kappa_p$, and in the same way $\bar v(r)\geq\bar u(r)^qr^2/\kappa_q$. Put $\varphi(r)=r^\alpha\bar u(r)$ and $\psi(r)=r^\beta\bar v(r)$. Since $p\beta=\alpha+2$ and $q\alpha=\beta+2$, the two inequalities become
\[
\psi(r)^p\leq\kappa_p\,\varphi(r),\qquad \varphi(r)^q\leq\kappa_q\,\psi(r).
\]
Therefore $\varphi^{pq}\leq\kappa_q^p\psi^p\leq\kappa_q^p\kappa_p\varphi$, which gives the bound for $\varphi$; the bound for $\psi$ is symmetric. Finally, the exponent of $\kappa_p$ in $C_u^{q-1}C_v^{p-1}$ is $\frac{(q-1)+q(p-1)}{pq-1}=1$, and the same holds for $\kappa_q$.
\end{proof}

The singular constants are the natural limit of \eqref{eq:mean-super}, as the following explicit family shows.

\begin{proposition}\label{prop:mean-sharp}
Let $\alpha,\beta<N-2$, and let $U_0,V_0$ be the singular constants, $V_0^p=AU_0$, $U_0^q=BV_0$. For $c>0$ the pair
\[
\bar u_c(x)=U_0\,(c^2+|x|^2)^{-\alpha/2},\qquad \bar v_c(x)=V_0\,(c^2+|x|^2)^{-\beta/2}
\]
satisfies \eqref{eq:mean-super}, and $r^\alpha\bar u_c(r)\to U_0$, $r^\beta\bar v_c(r)\to V_0$ as $r\to\infty$. Consequently no bound of the form $r^\alpha\bar u\leq C_u$, $r^\beta\bar v\leq C_v$ valid for all solutions of \eqref{eq:mean-super} can have $C_u<U_0$ or $C_v<V_0$.
\end{proposition}
\begin{proof}
For $\gamma>0$, $-\Delta(c^2+r^2)^{-\gamma/2}=\gamma(c^2+r^2)^{-\gamma/2-2}\bigl(Nc^2+(N-2-\gamma)r^2\bigr)$. With $\gamma=\alpha$ and $p\beta=\alpha+2$,
\begin{align*}
-\Delta\bar u_c-\bar v_c^{\,p}&=(c^2+r^2)^{-\alpha/2-2}\Bigl(U_0\alpha\bigl(Nc^2+(N-2-\alpha)r^2\bigr)-V_0^p(c^2+r^2)\Bigr)\\
&=U_0\,\alpha(\alpha+2)\,c^2\,(c^2+r^2)^{-\alpha/2-2},
\end{align*}
because $V_0^p=AU_0=\alpha(N-2-\alpha)U_0$. This is positive, and the computation for $\bar v_c$ is the same.
\end{proof}

\begin{remark}\label{rem:mean-gap}
\Cref{prop:mean-bound} bounds the constants of \cref{thm:taylor} by $C_u^{q-1}C_v^{p-1}=\kappa_p\kappa_q$, whereas \cref{prop:mean-sharp} shows that $C_u^{q-1}C_v^{p-1}=U_0^{q-1}V_0^{p-1}=AB$ is the best one can hope for from \eqref{eq:mean-super}. At the symmetric critical point $p=q=\frac{N+2}{N-2}$ one has $(N-2)p-2=N$, so $\kappa_p=\frac{N(N-2)}2$, while $A=\frac{(N-2)^2}4$, and
\[
\frac{\kappa_p\kappa_q}{AB}=\Bigl(\frac{2N}{N-2}\Bigr)^2 .
\]
Even with $b_u=b_v=0$, the left-hand side of \eqref{eq:taylor-condition} computed with the constants of \cref{prop:mean-bound} exceeds the right-hand side by the factor
\[
\Bigl(\frac{2N}{N-2}\Bigr)^2\Bigl(1-\frac4{N^2}\Bigr)^2=\frac{4(N+2)^2}{N^2},
\]
which tends to $4$ as $N\to\infty$. The loss comes from \cref{lem:radial-super}, which replaces $\bar v$ by its value at $r$ on both sides of $r$. Closing this gap requires a bound for the supremum of $r^\alpha\bar u$ over the solutions of \eqref{eq:mean-super} that is within a factor $1+O(N^{-2})$ of $U_0$ after raising to the power $q-1$. By \cref{prop:mean-sharp}, $U_0$ is a lower bound for this supremum.

We do not expect the supremum to be $U_0$, and the sign of the damping works against equality. Consider the scalar case $p=q$, $\bar u=\bar v$, and write the family of \cref{prop:mean-sharp} with $c=1$ in the variables of \cref{lem:cylinder}: $W_1(t)=U_0(1+e^{-2t})^{-\alpha/2}$. Its defect is $\alpha(\alpha+2)U_0e^{-2t}(1+e^{-2t})^{-\alpha/2-2}$. Look for perturbations $W=W_1+e^{-2t}\chi(t)$. To leading order as $t\to\infty$, the inequality \eqref{eq:mean-super} becomes
\[
\chi''+(a-4)\chi'+(2\alpha+4)\chi\leq\alpha(\alpha+2)U_0,\qquad a=N-2-2\alpha .
\]
The constant $\chi=\frac\alpha2U_0$ gives equality and corresponds to $W_1$ itself, while $W>U_0$ at some large time requires $\chi>\frac\alpha2U_0$ there. In the subcritical range $a<0$, so both characteristic roots of the operator on the left have positive real part. The constant solution is therefore unstable, and the solution with $\chi(0)=\chi'(0)=0$ of the equation with right-hand side slightly smaller than $\alpha(\alpha+2)U_0$ rises above $\frac\alpha2U_0$. Cutting this solution off after its first passage above that level, and placing it far out, should produce positive radial supersolutions with $\sup r^\alpha\bar u$ slightly larger than $U_0$. The excess obtained in this way is small, of the order of the perturbation. Thus the subcritical sign $a<0$, which is responsible for the nonexistence of radial solutions, also allows the means to rise above the singular level. The relevant question is quantitative: how far above $U_0$ the supremum can lie. We do not know the answer.
\end{remark}

The quantitative question has a simple answer on the critical hyperbola, at least in the symmetric case, and the answer shows the limit of the averaging method.

\begin{proposition}\label{prop:bubble-obstruction}
Let $N\geq3$ and $p=q=\frac{N+2}{N-2}$, so that $\alpha=\beta=\frac{N-2}2$ and $A=B=\frac{(N-2)^2}4$. Let $C>0$ be such that $r^\alpha\bar u(r)\leq C$ for every positive radial solution $\bar u=\bar v$ of \eqref{eq:mean-super} and every $r>0$. Then
\[
C^{\,p-1}\geq\frac N{N-2}\,A,
\]
and, with $C_u=C_v=C$ and $b_u=b_v=0$, the left-hand side of \eqref{eq:taylor-condition} is at least $\bigl(\frac{N+2}N\bigr)^2$ times the right-hand side.
\end{proposition}
\begin{proof}
The function $w(x)=\bigl(N(N-2)\bigr)^{\frac{N-2}4}\bigl(1+|x|^2\bigr)^{-\frac{N-2}2}$ is a positive radial solution of $-\Delta w=w^{\frac{N+2}{N-2}}$ in $\R^N$, hence $\bar u=\bar v=w$ satisfies \eqref{eq:mean-super}. At $r=1$,
\[
r^\alpha w(r)=\bigl(N(N-2)\bigr)^{\frac{N-2}4}2^{-\frac{N-2}2}=\Bigl(\frac{N(N-2)}4\Bigr)^{\frac{N-2}4}.
\]
Since $p-1=\frac4{N-2}$, this gives $C^{p-1}\geq\frac{N(N-2)}4=\frac N{N-2}A$. The left-hand side of \eqref{eq:taylor-condition} is then at least $p^2\bigl(\frac N{N-2}\bigr)^2A^2$. By the computation after \eqref{eq:mode-one}, $p^2A^2=\bigl(1-\frac4{N^2}\bigr)^2(A+N-1)^2$, and the right-hand side of \eqref{eq:taylor-condition} is $(A+N-1)^2$. Finally $\frac N{N-2}\bigl(1-\frac4{N^2}\bigr)=\frac{N+2}N$.
\end{proof}

\begin{remark}\label{rem:averaging-limit}
\Cref{prop:bubble-obstruction} explains why the spherical means alone cannot be enough near the hyperbola. On the critical hyperbola the radial entire solutions are themselves solutions of \eqref{eq:mean-super}. They reach $\frac N{N-2}A$ in the quantity $C^{p-1}$, whereas \cref{thm:taylor} needs a value within a factor $1+O(N^{-2})$ of $A$. The discrepancy factor $\bigl(\frac{N+2}N\bigr)^2$ is independent of the method used to bound the means, and it does not tend to one faster than $1+\frac4N$.

Below the hyperbola the same mechanism persists. In the variables of \cref{lem:cylinder}, a regular radial supersolution may follow the regular orbit of the scalar equation, which rises above $U_0$. A downward push, which the inequality allows, can then steer it onto the stable manifold of the origin. That manifold is the continuation of the critical bubble and also rises above $U_0$. Along it the supersolution decays like $|x|^{2-N}$ and stays positive. Constructions of this kind should give, for pairs $(p,q)$ close to the hyperbola, values of $C^{p-1}$ close to $\frac N{N-2}A$.

The conclusion is that, to improve \eqref{eq:LLW-delta} along the lines of \cref{thm:taylor}, one must use that the means come from a solution of \eqref{eq:LE} and not merely from a solution of \eqref{eq:mean-super}. The Jensen defects $e_1,e_2$ in \eqref{eq:mean} are quadratic in the angular parts by \cref{lem:taylor}. The means of a nearly radial solution are therefore nearly solutions of the radial system, which has no positive solution below the hyperbola. What is needed is a version of the radial nonexistence theorem of \cite{Mitidieri1993} that is stable under small nonnegative sources of this quadratic size. We prove it in the next subsection.
\end{remark}

\subsection{Radial nonexistence with small sources}
In this subsection $N\geq3$, $p,q>1$, $pq>1$, $(N-2)p>2$, $(N-2)q>2$, and $\alpha,\beta$ are the scaling exponents. We write
\[
D=N\Bigl(\frac1{p+1}+\frac1{q+1}\Bigr)-(N-2)=\frac{2\delta}{N+\delta},
\]
which is $N$ times the subcritical margin of the introduction; the second expression follows from \eqref{eq:delta-S}. The radial theorem of \cite{Mitidieri1993} says that for $D>0$ the radial system has no positive solution. The next result shows that this survives the addition of nonnegative sources, provided they are small compared with the nonlinear terms. In the proof the sources enter the Pohozaev identity with a sign, and the decay needed to remove the boundary terms is supplied by \cref{prop:mean-bound}, which uses only the superharmonicity.

\begin{theorem}\label{thm:radial-sources}
Assume $D>0$. Let $\bar u,\bar v$ be positive radial functions of class $C^2$ in $\R^N$, and let $e_1,e_2\geq0$ be continuous radial functions such that
\begin{equation}\label{eq:radial-sources}
-\Delta\bar u=\bar v^{\,p}+e_1,\qquad -\Delta\bar v=\bar u^{\,q}+e_2\qquad\hbox{in }\R^N .
\end{equation}
Assume that $e_1\leq\varepsilon_1\bar v^{\,p}$ and $e_2\leq\varepsilon_2\bar u^{\,q}$ in $\R^N$, with constants $\varepsilon_1,\varepsilon_2\geq0$ such that
\begin{equation}\label{eq:small-sources}
\frac{N\varepsilon_1}{(p+1)(1+\varepsilon_1)}+\frac{N\varepsilon_2}{(q+1)(1+\varepsilon_2)}<D .
\end{equation}
Then there is a contradiction; that is, no such $\bar u,\bar v,e_1,e_2$ exist.
\end{theorem}
\begin{proof}
Write $u=\bar u(\rho)$, $v=\bar v(\rho)$, $\rho=|x|$. Let $a_1,a_2$ be real numbers with $a_1+a_2=N-2$, and put
\[
\mathcal P(\rho)=\rho^N\Bigl[u'v'+\frac{v^{p+1}}{p+1}+\frac{u^{q+1}}{q+1}\Bigr]+\rho^{N-1}\bigl[a_1\,vu'+a_2\,uv'\bigr].
\]
Using $u''=-v^p-e_1-\frac{N-1}\rho u'$ and $v''=-u^q-e_2-\frac{N-1}\rho v'$, a direct computation gives
\[
\mathcal P'(\rho)=\rho^{N-1}\Bigl[\theta_1v^{p+1}+\theta_2u^{q+1}\Bigr]-\rho^{N-1}\Bigl[e_1\bigl(\rho v'+a_1v\bigr)+e_2\bigl(\rho u'+a_2u\bigr)\Bigr],
\]
where $\theta_1=\frac N{p+1}-a_1$ and $\theta_2=\frac N{q+1}-a_2$, so that $\theta_1+\theta_2=D$. The computation is the one of \cref{lem:pohozaev}: the terms with $(N-1)\rho^{N-2}u'v'$ cancel, the coefficient of $\rho^{N-1}u'v'$ is $a_1+a_2-(N-2)=0$, and the sources produce the last bracket.

By \cref{lem:radial-super}, $u'\leq0$ and $v'\leq0$. Hence $\rho v'+a_1v\leq a_1^+v$ and $\rho u'+a_2u\leq a_2^+u$, where $a^+=\max\{a,0\}$, and by the assumptions on the sources
\[
e_1\bigl(\rho v'+a_1v\bigr)\leq a_1^+\varepsilon_1v^{p+1},\qquad e_2\bigl(\rho u'+a_2u\bigr)\leq a_2^+\varepsilon_2u^{q+1}.
\]
Since $\mathcal P(0)=0$, integration over $(0,R)$ gives
\begin{equation}\label{eq:poho-sources}
\int_0^R\rho^{N-1}\Bigl[\bigl(\theta_1-a_1^+\varepsilon_1\bigr)v^{p+1}+\bigl(\theta_2-a_2^+\varepsilon_2\bigr)u^{q+1}\Bigr]d\rho\leq\mathcal P(R).
\end{equation}
We choose $a_1,a_2$. The condition $\theta_1-a_1^+\varepsilon_1>0$ holds if $a_1\leq0$, and if $a_1>0$ it reads $\theta_1(1+\varepsilon_1)>\frac{N\varepsilon_1}{p+1}$. In both cases it holds as soon as $\theta_1>\frac{N\varepsilon_1}{(p+1)(1+\varepsilon_1)}$, and similarly for $\theta_2$. By \eqref{eq:small-sources} we can choose $\theta_1,\theta_2$ with these two properties and $\theta_1+\theta_2=D$, and we set $a_1=\frac N{p+1}-\theta_1$, $a_2=\frac N{q+1}-\theta_2$. Then the left-hand side of \eqref{eq:poho-sources} is at least a positive constant $c_0$ for $R\geq1$.

It remains to show that $\mathcal P(R)\to0$. Since $e_1,e_2\geq0$, the pair $\bar u,\bar v$ satisfies \eqref{eq:mean-super}, and \cref{prop:mean-bound} gives $u\leq C_u\rho^{-\alpha}$ and $v\leq C_v\rho^{-\beta}$. By \cref{lem:radial-super}, $w(t)\geq(\rho/t)^{N-2}w(\rho)$ for $t\geq\rho$, hence $0\leq-\rho w'(\rho)\leq(N-2)w(\rho)$ for $w=u,v$. Using $p\beta=\alpha+2$ and $q\alpha=\beta+2$, every term of $\mathcal P(R)$ is bounded by a constant times $R^{N-2-\alpha-\beta}=R^{-\delta}$. Since $\delta>0$, $\mathcal P(R)\to0$ as $R\to\infty$, which contradicts $\mathcal P(R)\geq c_0$.
\end{proof}

For $\varepsilon_1=\varepsilon_2=0$ this is the radial theorem of \cite{Mitidieri1993}. Applied to the spherical means of a solution of \eqref{eq:LE}, it gives a quantitative statement: every positive solution must oscillate on spheres around every point.

\begin{corollary}\label{cor:oscillation}
Let $N\geq3$, $1<p,q\leq2$, with $(p,q)$ subcritical and $(N-2)p>2$, $(N-2)q>2$, and let $(u,v)$ be a positive classical solution of \eqref{eq:LE} in $\R^N$. For $x_0\in\R^N$ let $b_u(x_0),b_v(x_0)$ be the relative angular oscillations of $u,v$ about $x_0$, defined as before \cref{thm:taylor} but with spheres centred at $x_0$. Then, for every $x_0\in\R^N$,
\[
\frac{N(p-1)b_v(x_0)^2}{(p+1)\bigl(1+(p-1)b_v(x_0)^2\bigr)}+\frac{N(q-1)b_u(x_0)^2}{(q+1)\bigl(1+(q-1)b_u(x_0)^2\bigr)}\geq D .
\]
\end{corollary}
\begin{proof}
By translation invariance we may take $x_0=0$; if $b_u$ or $b_v$ is infinite there is nothing to prove. The spherical means satisfy \eqref{eq:radial-sources} with $e_1=\overline{v^p}-\bar v^{\,p}$ and $e_2=\overline{u^q}-\bar u^{\,q}$, which are nonnegative by Jensen's inequality. By \cref{lem:taylor}, applied pointwise with $y=\bar v(\rho)$ and then averaged, the linear term disappearing,
\[
e_1\leq(p-1)\,\bar v^{\,p-2}\,\overline{(v^\perp)^2}\leq(p-1)\,b_v^2\,\bar v^{\,p},
\]
and similarly $e_2\leq(q-1)b_u^2\bar u^{\,q}$. If the inequality of the statement failed, \cref{thm:radial-sources} with $\varepsilon_1=(p-1)b_v^2$ and $\varepsilon_2=(q-1)b_u^2$ would give a contradiction.
\end{proof}

\begin{remark}\label{rem:oscillation}
In the symmetric case near the critical point, $p-1\approx\frac4{N-2}$ and $\frac N{p+1}\approx\frac{N-2}2$. The inequality of \cref{cor:oscillation} then says, to leading order, that
\[
b_u^2+b_v^2\gtrsim\frac{\delta}{N+\delta}.
\]
Thus a positive solution with subcritical margin $\delta$ has, about every point, a relative angular oscillation at least of order $\sqrt{\delta/N}$. No bound on the spherical means is needed here, and \cref{prop:bubble-obstruction} does not apply, because the sources are controlled by the oscillation itself. The Liouville theorem is therefore reduced to the following question. Can a positive solution of \eqref{eq:LE} oscillate by a relative amount of order $\sqrt{\delta/N}$ around every point of $\R^N$? An estimate $\inf_{x_0}\bigl(b_u(x_0)^2+b_v(x_0)^2\bigr)=o(\delta/N)$ for some solution, or even for a limit of solutions obtained by the doubling argument of \cite{PQS2007}, would give a contradiction. Compared with \cref{thm:taylor}, the required smallness has improved from $O(N^{-1})$ to $O(\sqrt{\delta/N})$, and the condition on the means has disappeared.
\end{remark}

\subsection{An integral form of the oscillation condition}
We keep the setting of the previous subsection: $N\geq3$, $1<p,q\leq2$, $(N-2)p>2$, $(N-2)q>2$, $(p,q)$ subcritical, and $(u,v)$ a positive classical solution of \eqref{eq:LE} in $\R^N$. By translation invariance we place the centre at the origin, and $\bar u(x)$, $\bar v(x)$ stand for the spherical means at radius $|x|$. In \cref{cor:oscillation} the angular oscillation was measured by its supremum over all spheres. The proof of \cref{thm:radial-sources} uses only an integral of the sources, so the supremum can be replaced by a weighted mean. For $R>0$ put
\[
M_u(R)=\int_{B_R}\bar u^{\,q+1}dx,\qquad J_u(R)=\int_{B_R}\bar u^{\,q-1}\,(u-\bar u)^2\,dx,
\]
\[
M_v(R)=\int_{B_R}\bar v^{\,p+1}dx,\qquad J_v(R)=\int_{B_R}\bar v^{\,p-1}\,(v-\bar v)^2\,dx .
\]
Thus $J_v(R)/M_v(R)$ is the mean of the relative angular variance $(v-\bar v)^2/\bar v^{\,2}$ with respect to the measure $\bar v^{\,p+1}dx$ on $B_R$, and similarly for $u$.

\begin{theorem}\label{thm:integral-oscillation}
Let $\theta_1,\theta_2$ be real numbers with $\theta_1+\theta_2=D$, and put $a_1=\frac N{p+1}-\theta_1$, $a_2=\frac N{q+1}-\theta_2$. Then
\begin{equation}\label{eq:integral-oscillation}
\theta_1M_v(R)+\theta_2M_u(R)\leq(p-1)\,a_1^+J_v(R)+(q-1)\,a_2^+J_u(R)+O(R^{-\delta})\qquad(R\to\infty).
\end{equation}
In particular, there is no positive solution of \eqref{eq:LE} for which there exist a point of $\R^N$, numbers $\theta_1,\theta_2>0$ as above, a constant $\eta>0$ and a sequence $R_j\to\infty$ such that, with the centre at that point,
\begin{equation}\label{eq:integral-condition}
(p-1)\,a_1^+J_v(R_j)+(q-1)\,a_2^+J_u(R_j)\leq(1-\eta)\bigl(\theta_1M_v(R_j)+\theta_2M_u(R_j)\bigr).
\end{equation}
\end{theorem}
\begin{proof}
The spherical means satisfy \eqref{eq:radial-sources} with $e_1=\overline{v^p}-\bar v^{\,p}\geq0$ and $e_2=\overline{u^q}-\bar u^{\,q}\geq0$. In the proof of \cref{thm:radial-sources} we did not yet use the bounds on the sources when we obtained
\[
\int_0^R\rho^{N-1}\bigl[\theta_1\bar v^{\,p+1}+\theta_2\bar u^{\,q+1}\bigr]d\rho\leq\mathcal P(R)+\int_0^R\rho^{N-1}\bigl[a_1^+e_1\bar v+a_2^+e_2\bar u\bigr]d\rho .
\]
By \cref{lem:taylor}, applied pointwise with $y=\bar v(\rho)$ and averaged over the sphere of radius $\rho$, $e_1\bar v\leq(p-1)\bar v^{\,p-1}\,\overline{(v-\bar v)^2}$, and similarly for $e_2\bar u$. Multiplying by $\omega_N$ and writing the radial integrals as integrals over $B_R$ we obtain \eqref{eq:integral-oscillation}, because $\omega_N\mathcal P(R)=O(R^{-\delta})$, as shown in the proof of \cref{thm:radial-sources}. If \eqref{eq:integral-condition} held, then $\eta\bigl(\theta_1M_v(R_j)+\theta_2M_u(R_j)\bigr)\leq O(R_j^{-\delta})$. Since $\theta_1,\theta_2>0$, the left-hand side is nondecreasing in $R_j$ and positive, and letting $j\to\infty$ gives a contradiction.
\end{proof}

Since $J_v\leq b_v^2M_v$ and $J_u\leq b_u^2M_u$, \cref{thm:integral-oscillation} contains \cref{cor:oscillation}. It is stronger in two respects. Large oscillation is allowed on spheres that carry little of the measure $\bar v^{\,p+1}dx$. And only a sequence of radii is needed.

The variance on each sphere is controlled by the tangential gradient. On the sphere of radius $\rho$ the first nonzero eigenvalue of the Laplace--Beltrami operator is $(N-1)/\rho^2$, so
\[
\fint_{|x|=\rho}(v-\bar v)^2\leq\frac{\rho^2}{N-1}\fint_{|x|=\rho}|\nabla_Tv|^2,
\]
where $\nabla_Tv=\nabla v-(\nabla v\cdot\frac x{|x|})\frac x{|x|}$ is the component of the gradient tangent to the sphere. Hence
\[
J_v(R)\leq\frac1{N-1}\int_{B_R}\bar v^{\,p-1}\,|x|^2\,|\nabla_Tv|^2\,dx,
\]
and similarly for $J_u$. In the symmetric case near the critical point, $(p-1)a_1\approx\frac{4}{N-2}\cdot\frac{N-2}2=2$ when $\theta_1$ is small, while $\theta_1+\theta_2=D\approx\frac{2\delta}N$. Condition \eqref{eq:integral-condition} with $\theta_1=\theta_2$ then holds as soon as, along a sequence of radii,
\begin{equation}\label{eq:tangential}
\frac{\displaystyle\int_{B_R}\bar v^{\,p-1}\,|x|^2|\nabla_Tv|^2\,dx}{\displaystyle\int_{B_R}\bar v^{\,p+1}\,dx}\ \leq\ (1-\eta)\,\frac{\delta}{2}\,\bigl(1+o(1)\bigr),
\end{equation}
and similarly for $u$, where $o(1)$ refers to $N\to\infty$ with $\delta$ bounded. The factor $N-1$ from the Poincar\'e inequality has cancelled the factor $\frac1N$ in $D$.

\begin{remark}\label{rem:centre}
\Cref{thm:integral-oscillation} reduces the Liouville theorem below the threshold \eqref{eq:LLW-delta} to an upper bound for a weighted tangential energy about one point, of size $O(\delta)$ in the scale-invariant form \eqref{eq:tangential}. For the radial solutions on the hyperbola the tangential gradient about the centre vanishes. For the translates considered in \cref{rem:linearized} it does not, and the ratio in \eqref{eq:tangential} is not small in general. So the centre must be chosen in terms of the solution.

Two choices are natural. The first is a point where $u+v$ is close to its supremum, as in the doubling argument of \cite{PQS2007}. The second is a point that minimizes the left-hand side of \eqref{eq:tangential}, for instance after averaging over centres in a ball. In both cases the needed estimate is a quantitative form of approximate radial symmetry about one point, in an integral norm. The classical way to prove radial symmetry, the method of moving planes after a Kelvin transform, applies when $\max\{p,q\}\leq\frac{N+2}{N-2}$, which is the range of \cite{deFigueiredoFelmer}. Beyond that range the Kelvin transform produces weights of the wrong monotonicity. We have not found an argument that gives \eqref{eq:tangential} for $\delta$ below the threshold \eqref{eq:LLW-delta}, and \cref{thm:integral-oscillation} should be read as the reduction, within the present framework, to this single estimate. The proof announced in \cite{OpenAI2026} proceeds by a different route, and it would be interesting to know whether it yields an estimate of the form \eqref{eq:tangential}.
\end{remark}

\section{First-order invariants and the Pohozaev relation}\label{sec:first-order}
In this section $N\geq3$, $p,q>1$, and the notation is that of \cref{sec:basic,sec:theta}: $u,v$ are positive classical solutions of $-\Delta u=v^p$, $-\Delta v=u^q$ in an open set $\Omega\subset\R^N$, $S=F+G$, and $\theta=F/S$. Besides $\theta$, the quotients
\[
\alpha_A=\frac AS,\qquad \alpha_B=\frac BS,\qquad \alpha_C=\frac CS
\]
are invariant under the scaling of the introduction, since $A,B,C,F,G$ are all multiplied by $\mu^2$. They involve first derivatives of $u,v$; we call them first-order invariants. By the Cauchy--Schwarz inequality $\alpha_C^2\leq\alpha_A\alpha_B$.

The calibration of \cref{prop:calibration} involves, for radial solutions, the second-order quantities
\[
\kappa_1=\frac{f''-f'/\rho}{S},\qquad \kappa_2=\frac{h''-h'/\rho}{S},\qquad \rho=|x|,
\]
which are scale invariant but not functions of $\theta$ alone. We show that on the critical hyperbola they are explicit algebraic functions of $(\theta,\alpha_A,\alpha_B)$.

\begin{lemma}\label{lem:pohozaev}
Let $(u,v)$ be a positive radial solution of $-\Delta u=v^p$, $-\Delta v=u^q$ in a ball $B_{R_0}$, of class $C^2$ up to the origin, and write $u=u(\rho)$, $v=v(\rho)$. Put $a_*=N/(q+1)$, $b_*=N/(p+1)$, and
\[
\mathcal P(\rho)=\rho^N\Bigl[u'v'+\frac{v^{p+1}}{p+1}+\frac{u^{q+1}}{q+1}\Bigr]+\rho^{N-1}\bigl[a_*\,uv'+b_*\,vu'\bigr].
\]
Then $\mathcal P'(\rho)=\bigl(a_*+b_*-(N-2)\bigr)\rho^{N-1}u'v'$ for $0<\rho<R_0$. In particular, if $(p,q)$ lies on the critical hyperbola, then $\mathcal P\equiv0$ on $(0,R_0)$.
\end{lemma}
\begin{proof}
We use $u''=-v^p-(N-1)u'/\rho$ and $v''=-u^q-(N-1)v'/\rho$. The derivative of the first bracket times $\rho^N$ equals
\[
N\rho^{N-1}\Bigl[u'v'+\frac{v^{p+1}}{p+1}+\frac{u^{q+1}}{q+1}\Bigr]-2(N-1)\rho^{N-1}u'v',
\]
since $u''v'+u'v''+v^pv'+u^qu'=-2(N-1)u'v'/\rho$. The derivative of the second part equals
\[
\rho^{N-1}\bigl[(a_*+b_*)u'v'-a_*u^{q+1}-b_*v^{p+1}\bigr],
\]
because the terms containing $(N-1)\rho^{N-2}$ cancel. Adding, the coefficients of $v^{p+1}$ and $u^{q+1}$ vanish by the choice of $a_*,b_*$, and the coefficient of $\rho^{N-1}u'v'$ is $N-2(N-1)+a_*+b_*=a_*+b_*-(N-2)$. On the critical hyperbola $a_*+b_*=N(\frac1{p+1}+\frac1{q+1})=N-2$, so $\mathcal P$ is constant. Since $u'(\rho)=O(\rho)$ and $v'(\rho)=O(\rho)$ as $\rho\to0$, we get $\mathcal P(\rho)\to0$, hence $\mathcal P\equiv0$.
\end{proof}

For a positive radial solution, $u'(\rho)=-\rho^{1-N}\int_0^\rho t^{N-1}v(t)^p\,dt<0$ and similarly $v'<0$ for $\rho>0$. Hence $C>0$, and since the gradients are parallel, $\alpha_C=\sqrt{\alpha_A\alpha_B}$.

\begin{proposition}\label{prop:algebraic}
Let $(p,q)$ lie on the critical hyperbola, and let $(u,v)$ be as in \cref{lem:pohozaev}. Put
\[
\Lambda(\theta,\alpha_A,\alpha_B)=\frac{a_*\sqrt{\alpha_B}+b_*\sqrt{\alpha_A}}{\sqrt{\alpha_A\alpha_B}+\frac{\theta}{p+1}+\frac{1-\theta}{q+1}} .
\]
Then at every point $0<|x|<R_0$
\[
\rho\sqrt S=\Lambda(\theta,\alpha_A,\alpha_B),\qquad
\kappa_1=-\theta-\alpha_A+\frac{N\sqrt{\alpha_A}}{\Lambda},\qquad
\kappa_2=-(1-\theta)-\alpha_B+\frac{N\sqrt{\alpha_B}}{\Lambda}.
\]
\end{proposition}
\begin{proof}
Put $X=\rho f'=\rho u'/u$, $Y=\rho h'=\rho v'/v$ and $s=\rho^2S$, so that $X=-\sqrt{\alpha_As}$, $Y=-\sqrt{\alpha_Bs}$, $\rho^2F=\theta s$ and $\rho^2G=(1-\theta)s$. Dividing the identity $\mathcal P=0$ of \cref{lem:pohozaev} by $\rho^{N-2}uv$ gives
\[
XY+\frac{\rho^2F}{p+1}+\frac{\rho^2G}{q+1}+a_*Y+b_*X=0,
\]
that is
\[
s\Bigl(\sqrt{\alpha_A\alpha_B}+\frac\theta{p+1}+\frac{1-\theta}{q+1}\Bigr)=\sqrt s\,\bigl(a_*\sqrt{\alpha_B}+b_*\sqrt{\alpha_A}\bigr).
\]
The bracket is positive, which gives $\sqrt s=\Lambda$. Next, $f''+(N-1)f'/\rho=\Delta f=-F-A$, so $f''-f'/\rho=-F-A-Nf'/\rho$. Dividing by $S$ and using $f'/\rho=X/\rho^2=-\sqrt{\alpha_A}/\sqrt s$, we obtain the formula for $\kappa_1$. The formula for $\kappa_2$ is obtained in the same way.
\end{proof}

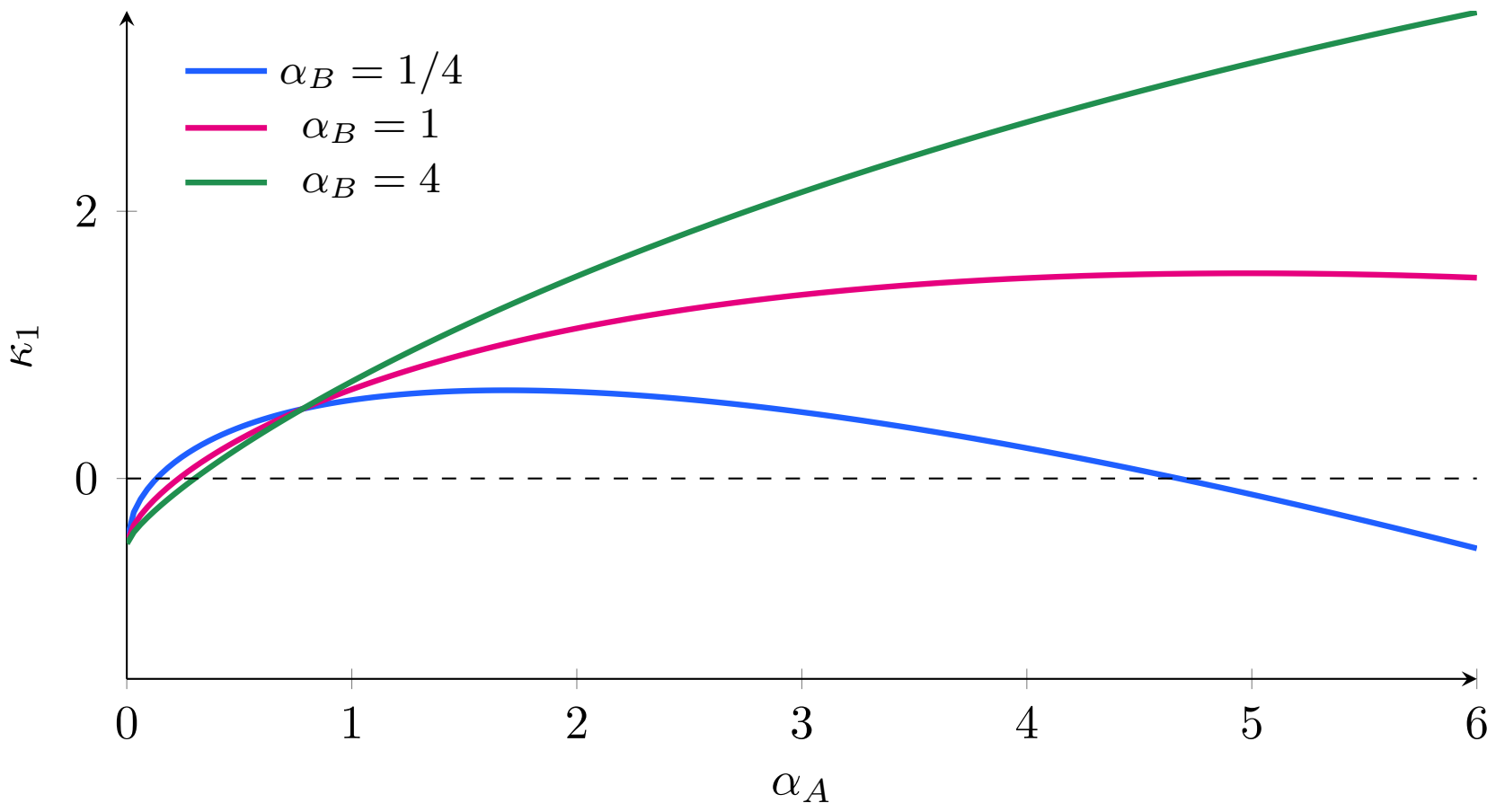
\begin{figure}[t]
\centering
\begin{tikzpicture}
\begin{axis}[width=0.72\linewidth,height=6.5cm,xmin=0,xmax=6,ymin=-1.5,ymax=3.5,
  xlabel={$\alpha_A$},ylabel={$\kappa_1$},axis lines=left,font=\small,
  legend style={font=\footnotesize,at={(0.03,0.97)},anchor=north west,draw=none,fill=white}]
\addplot[cblue,very thick,domain=0.001:6,samples=200]
  {-0.5-x+5*sqrt(x)*(sqrt(x*0.25)+0.5/6+0.5*13/30)/((13/6)*sqrt(0.25)+(5/6)*sqrt(x))};
\addplot[cmag,very thick,domain=0.001:6,samples=200]
  {-0.5-x+5*sqrt(x)*(sqrt(x*1)+0.5/6+0.5*13/30)/((13/6)*sqrt(1)+(5/6)*sqrt(x))};
\addplot[cgreen!70!black,very thick,domain=0.001:6,samples=200]
  {-0.5-x+5*sqrt(x)*(sqrt(x*4)+0.5/6+0.5*13/30)/((13/6)*sqrt(4)+(5/6)*sqrt(x))};
\addplot[black,thin,dashed,domain=0:6] {0};
\legend{$\alpha_B=1/4$,$\alpha_B=1$,$\alpha_B=4$}
\end{axis}
\end{tikzpicture}
\caption{\Cref{prop:algebraic} for $N=5$, $p=5$, $q=17/13$ and $\theta=1/2$. At every point of every regular radial solution on the critical hyperbola, the second-order quantity $\kappa_1=(f''-f'/\rho)/(F+G)$ is the explicit algebraic function of the first-order invariants shown here: $\kappa_1=-\theta-\alpha_A+N\sqrt{\alpha_A}/\Lambda(\theta,\alpha_A,\alpha_B)$.}
\label{fig:kappa}
\end{figure}

\Cref{prop:algebraic} has a direct bearing on \cref{prop:calibration}. For a radial entire solution on the hyperbola satisfying \eqref{eq:flux}, the vector
\[
S\bigl(\kappa_1,\kappa_2,\alpha_A,\alpha_C,\alpha_B\bigr)=\bigl(f''-f'/\rho,\;h''-h'/\rho,\;A,\;C,\;B\bigr)
\]
must lie in the kernel of $\Keff$ at every point, and by \cref{prop:algebraic} its components are algebraic functions of $(\theta,\alpha_A,\alpha_B)$. If the multipliers are functions of $\theta$ alone, the kernel condition must hold along the curve $\rho\mapsto(\theta,\alpha_A,\alpha_B)$ traced by the solution, and this curve has no reason to be algebraic. If instead the multipliers may depend on $(\theta,\alpha_A,\alpha_B,\alpha_C)$, and $\Keff$ now denotes the matrix of the part of $\mathcal S+\mathcal P$ that is quadratic in $(E_1,\ldots,E_5)$, it is enough to impose the algebraic condition
\begin{equation}\label{eq:algebraic-kernel}
\Keff\,\Bigl(-\theta-\alpha_A+\frac{N\sqrt{\alpha_A}}\Lambda,\;-(1-\theta)-\alpha_B+\frac{N\sqrt{\alpha_B}}\Lambda,\;\alpha_A,\;\sqrt{\alpha_A\alpha_B},\;\alpha_B\Bigr)^T=0
\end{equation}
on the set $\{\alpha_C^2=\alpha_A\alpha_B\}$, which contains the jets of every regular radial solution on the hyperbola. Since $\Lambda$ is an explicit algebraic function, such a condition can be built into the multipliers, for instance by writing $\Keff=\Pi^T\widetilde K\,\Pi$ with $\Pi$ a matrix whose kernel contains the vector in \eqref{eq:algebraic-kernel}.

For this purpose we need the analogue of \cref{lem:theta-identity} for multipliers depending on the first-order invariants. Put $\iota=(\theta,\alpha_A,\alpha_B,\alpha_C)$. By \eqref{eq:gradFG}, $\nabla S=S\varpi$ with $\varpi=\theta(-a+pb)+(1-\theta)(qa-b)$. Moreover $\nabla A=2Ha$, $\nabla B=2Jb$ and $\nabla C=Hb+Ja$, so that
\begin{equation}\label{eq:grad-iota}
\nabla\alpha_A=\frac{2Ha}S-\alpha_A\varpi,\qquad
\nabla\alpha_B=\frac{2Jb}S-\alpha_B\varpi,\qquad
\nabla\alpha_C=\frac{Hb+Ja}S-\alpha_C\varpi,
\end{equation}
and $\nabla\theta=\theta(1-\theta)\omega$ as before.

\begin{lemma}\label{lem:iota-identity}
Let $k_{ij}=k_{ji}$ and $\lambda_j$ be $C^1$ functions on an open set containing the closure of the set of values of $\iota$. Define $\mathcal S$, $\mathcal V$ and the zero-order part $-\sum k_{ij}R_{ij}+\sum\lambda_jZ_j$ as in \cref{sec:theta}, with $k_{ij}=k_{ij}(\iota)$ and $\lambda_j=\lambda_j(\iota)$. Then $W(\mathcal S+\mathcal P_\iota)=-\operatorname{div}(W\mathcal V)$ in $\Omega$, where
\[
\mathcal P_\iota=-\sum_{i,j}k_{ij}R_{ij}+\sum_j\lambda_jZ_j+\sum_{m=1}^4\Bigl\{\sum_j\partial_m\lambda_j\,\nabla\iota_m\cdot Y_j-\sum_{i,j}\partial_mk_{ij}\,\nabla\iota_m\cdot V_{ij}\Bigr\},
\]
and $\partial_m$ denotes differentiation with respect to the $m$-th component of $\iota$.
\end{lemma}
\begin{proof}
For a $C^1$ function $\psi$ of $\iota$ and a $C^1$ vector field $Y$, $\operatorname{div}(\psi(\iota)WY)=\psi\operatorname{div}(WY)+W\sum_m\partial_m\psi\,\nabla\iota_m\cdot Y$. One concludes as in the proof of \cref{lem:theta-identity}.
\end{proof}

By \eqref{eq:grad-iota}, the new terms in $\mathcal P_\iota$ are homogeneous of degree four in the same sense as before, but two new kinds of terms appear. When $\nabla\alpha_A$, $\nabla\alpha_B$ or $\nabla\alpha_C$ meets a field $Y_j$ or one of the cubic fields $V_{ij}$, $i\leq2<j$, it produces terms linear in $H$ or $J$, divided by $S$. For example $\nabla\alpha_A\cdot(Fa)=2FH(a,a)/S-\alpha_AF\,\varpi\cdot a$. When it meets a Hessian field $D_{ij}$, it produces terms quadratic in the Hessians, for example
\[
\nabla\alpha_A\cdot D_{11}=\frac{2\delta_1H(a,a)-2|Ha|^2}S-\alpha_A\,\varpi\cdot D_{11}.
\]
The quadratic quantities $|Ha|^2$, $Ha\cdot Hb$, $|Hb|^2$, $Ha\cdot Ja$, $Ha\cdot Jb$, $Hb\cdot Ja$, $Hb\cdot Jb$, $|Ja|^2$, $Ja\cdot Jb$, $|Jb|^2$ are not combinations of the products $E_i:E_j$, so the pointwise positivity of $\mathcal S+\mathcal P_\iota$ is a condition on a larger quadratic form in $(H^\circ,J^\circ)$. We now reduce it to finitely many matrix conditions.

\subsection{Reduction to finitely many matrix conditions}
We keep the notation of this section. Fix a point $x$ and assume first that $a$ and $b$ are linearly independent there. Let $e_1=a/|a|$, let $e_2$ be the unit vector in the plane of $a$ and $b$ orthogonal to $e_1$ with $b\cdot e_2\geq0$, and complete them to an orthonormal basis of $\R^N$. In this basis $a=(\sqrt A,0,0,\ldots)$ and $b=(\beta_1,\beta_2,0,\ldots)$, with $\beta_1=C/\sqrt A$ and $\beta_2=\sqrt{B-C^2/A}$. We write a symmetric trace-free matrix $T$ in blocks,
\[
T=\begin{pmatrix}P&X\\X^T&Q\end{pmatrix},\qquad P\in\R^{2\times2}_{\mathrm{sym}},\quad X\in\R^{2\times(N-2)},\quad Q\in\R^{(N-2)\times(N-2)}_{\mathrm{sym}},
\]
with $\operatorname{tr}P+\operatorname{tr}Q=0$, and put $Q^\circ=Q-\frac1{N-2}(\operatorname{tr}Q)\Id$. We denote by $x_1,x_2\in\R^{N-2}$ the rows of $X$. For $H^\circ$ we use $P,X,Q$, and for $J^\circ$ we use $P',X',Q'$. Vectors $y$ in the plane are identified with their two coordinates.

\begin{lemma}\label{lem:blocks}
With this notation, and for $y,z\in\{a,b\}$,
\begin{align*}
|H^\circ|^2&=|P|^2+\tfrac{(\operatorname{tr}P)^2}{N-2}+2(|x_1|^2+|x_2|^2)+|Q^\circ|^2,\\
H^\circ:J^\circ&=P:P'+\tfrac{\operatorname{tr}P\,\operatorname{tr}P'}{N-2}+2(x_1\cdot x_1'+x_2\cdot x_2')+Q^\circ:Q'^\circ,\\
H^\circ:(y\odot z)^\circ&=y\cdot Pz,\qquad
H^\circ y\cdot J^\circ z=Py\cdot P'z+(y_1x_1+y_2x_2)\cdot(z_1x_1'+z_2x_2').
\end{align*}
\end{lemma}
\begin{proof}
The vectors $a,b$ have no component outside the plane, so $H^\circ y=(Py,\,y_1x_1+y_2x_2)$. The tensor $(y\odot z)^\circ$ has blocks $y\odot z-\frac{y\cdot z}N\Id_2$, $0$, $-\frac{y\cdot z}N\Id_{N-2}$, and $\operatorname{tr}P+\operatorname{tr}Q=0$ gives the third identity. The first two follow from $|Q|^2=|Q^\circ|^2+(\operatorname{tr}Q)^2/(N-2)$ and its polarized form.
\end{proof}

By \cref{lem:iota-identity} and \eqref{eq:grad-iota}, and since $Ha=H^\circ a+\frac1N\delta_1a$ and $Jb=J^\circ b+\frac1N\delta_2b$, the quantity $\mathcal S+\mathcal P_\iota$ is a function of the jet of the following form:
\begin{equation}\label{eq:general-form}
\begin{aligned}
\mathcal T={}&k_{11}|H^\circ|^2+2k_{12}H^\circ:J^\circ+k_{22}|J^\circ|^2
+\sum_{U,V\in\{H^\circ,J^\circ\}}\ \sum_{y,z\in\{a,b\}}\gamma^{UV}_{yz}\,Uy\cdot Vz\\
&+2\sum_{U\in\{H^\circ,J^\circ\}}\ \sum_{y,z\in\{a,b\}}\ell^U_{yz}\,U:(y\odot z)^\circ+\Pi_0 .
\end{aligned}
\end{equation}
The coefficients $\gamma$, $\ell$ are functions of $\iota$ multiplied by $S^{-1}$ or by polynomials of degree two in $(F,G,A,C,B)$ divided by $S$, and $\Pi_0$ does not depend on the Hessians. The coefficients $\gamma$ come only from the derivatives of $k_{11},k_{12},k_{22}$ with respect to $\alpha_A,\alpha_B,\alpha_C$, because only the fields $V_{11},V_{12},V_{22}$ contain $Ha,Hb,Ja,Jb$.

\begin{proposition}\label{prop:reduction}
Let $\tau\geq0$ and let $\mathcal T$ be as in \eqref{eq:general-form} at a point where $a,b$ are linearly independent. Then $\mathcal T\geq\tau(|H^\circ|^2+|J^\circ|^2)$ for all trace-free symmetric $H^\circ,J^\circ$ if and only if the following three conditions hold.
\begin{itemize}
\item[(i)] If $N\geq4$, then $\begin{pmatrix}k_{11}-\tau&k_{12}\\k_{12}&k_{22}-\tau\end{pmatrix}\geq0$.
\item[(ii)] The $4\times4$ symmetric matrix $\mathfrak m$ of the quadratic form
\[
\begin{aligned}
&2(k_{11}-\tau)(|x_1|^2+|x_2|^2)+4k_{12}(x_1\cdot x_1'+x_2\cdot x_2')+2(k_{22}-\tau)(|x_1'|^2+|x_2'|^2)\\
&\qquad+\sum\gamma^{UV}_{yz}(y_1\xi_1+y_2\xi_2)\cdot(z_1\eta_1+z_2\eta_2)
\end{aligned}
\]
in $(x_1,x_2,x_1',x_2')$ is positive semidefinite. In the last sum, $(\xi,\eta)$ stands for $(x,x)$, $(x,x')$ or $(x',x')$ according as $(U,V)$ is $(H^\circ,H^\circ)$, $(H^\circ,J^\circ)$ or $(J^\circ,J^\circ)$.
\item[(iii)] The quadratic-affine function of the six entries of $(P,P')$ obtained from $\mathcal T-\tau(|H^\circ|^2+|J^\circ|^2)$ by putting $X=X'=0$, $Q^\circ=Q'^\circ=0$ is nonnegative.
\end{itemize}
\end{proposition}
\begin{proof}
By \cref{lem:blocks}, $\mathcal T-\tau(|H^\circ|^2+|J^\circ|^2)$ is the sum of three functions. The first depends only on $(Q^\circ,Q'^\circ)$ and equals $(k_{11}-\tau)|Q^\circ|^2+2k_{12}Q^\circ:Q'^\circ+(k_{22}-\tau)|Q'^\circ|^2$. The second depends only on $(x_1,x_2,x_1',x_2')$ and is the form in (ii). The third depends only on $(P,P')$ and is the function in (iii). The linear terms involve only $P,P'$, because $(y\odot z)^\circ$ has no mixed block, and $\operatorname{tr}Q$ is determined by $\operatorname{tr}P$. The three groups of variables are independent, so the sum is nonnegative if and only if each function is nonnegative. For $N\geq4$ the matrices $Q^\circ,Q'^\circ$ are arbitrary trace-free symmetric matrices of order $N-2\geq2$, so the first function is nonnegative if and only if (i) holds; for $N=3$ they vanish. The second function has the form $\sum_{i,j}\mathfrak m_{ij}\,y_i\cdot y_j$ with $y_i\in\R^{N-2}$. Such a form is nonnegative for all choices of the $y_i$ if and only if $\mathfrak m\geq0$: one direction follows by writing $\mathfrak m=\sum_kw_kw_k^T$, the other by taking all $y_i$ parallel to a fixed unit vector.
\end{proof}

If $a$ and $b$ are parallel, the same statement holds for every plane containing them, by continuity. Condition (iii) is an explicit inequality in finitely many real variables: the six entries of $(P,P')$, the coordinates $\sqrt A,\beta_1,\beta_2$, and $F,G$. If the quadratic part of the function in (iii), a symmetric $6\times6$ matrix $\mathfrak p$, is positive definite, then (iii) is equivalent to the single inequality $\Pi_0-\tau(F^2+G^2+A^2+B^2)-\ell_\Pi^T\mathfrak p^{-1}\ell_\Pi\geq0$, where $\ell_\Pi$ collects the linear coefficients. Indeed, this is the minimum over $(P,P')$, and the inequality has been written with the margin needed in \cref{thm:iota-criterion} below. We therefore obtain the following extension of \cref{thm:criterion}.

\begin{theorem}\label{thm:iota-criterion}
Let $u,v$ be positive classical solutions of the system in an open set $\Omega\subset\R^N$. Let $k_{ij},\lambda_j$ be bounded $C^1$ functions of $\iota$ on a neighbourhood of the closure of the set of its values. Assume that for some $\tau>0$, at every point, conditions (i)--(iii) of \cref{prop:reduction} hold for $\mathcal S+\mathcal P_\iota$, with (iii) in the stronger form
\[
\Pi_0-\tau(F^2+G^2+A^2+B^2)-\ell_\Pi^T\mathfrak p^{-1}\ell_\Pi\geq0,\qquad \mathfrak p>0 .
\]
Then \eqref{eq:coercive} holds, and if $\Omega=\R^N$, $r,s\geq0$, $r+s>0$ and $\alpha r+\beta s\geq N-4$, the system has no positive classical solution in $\R^N$.
\end{theorem}
\begin{proof}
By \cref{prop:reduction}, $\mathcal S+\mathcal P_\iota\geq\tau(|H^\circ|^2+|J^\circ|^2+F^2+G^2+A^2+B^2)$. The flux $\mathcal V$ is built from the same fields as in \cref{sec:theta}, with bounded coefficients, so it satisfies the bound used in the proof of \cref{thm:criterion}. The rest of that proof applies verbatim.
\end{proof}

\subsection{The Hessian part of a critical certificate}
We now use this reduction to construct the Hessian part of a critical certificate satisfying \eqref{eq:algebraic-kernel}. Two observations simplify the problem.

\begin{lemma}\label{lem:no-quadratic}
If $k_{11},k_{12},k_{22}$ depend on $\theta$ only, then all the coefficients $\gamma$ in \eqref{eq:general-form} vanish. In that case $\mathcal S+\mathcal P_\iota=\sum_{i,j}k^{\mathrm{eff}}_{ij}E_i:E_j+\mathcal P^{\mathrm{pol}}_\iota$, where $k^{\mathrm{eff}}_{ij}=k_{ij}$ for $i,j\geq3$ and $\mathcal P^{\mathrm{pol}}_\iota$ does not depend on the Hessians.
\end{lemma}
\begin{proof}
The Hessian-quadratic terms in $\mathcal P_\iota$ come from $\nabla\alpha_A$, $\nabla\alpha_B$, $\nabla\alpha_C$, which contain $Ha$, $Jb$, $Hb+Ja$, paired with the Hessian parts $-Ha$, $-Jb$, $-\frac12(Hb+Ja)$ of $D_{11}$, $D_{22}$, $D_{12}$. These fields enter only through $V_{11},V_{12},V_{22}$, multiplied by the derivatives of $k_{11},k_{12},k_{22}$. Every other term is at most linear in the Hessians. A linear term $U:(y\odot z)^\circ$, $y,z\in\{a,b\}$, is one of $E_1:E_j$ or $E_2:E_j$, $j\geq3$, and is absorbed into the corresponding entry of $\Keff$. The fields $V_{ij}$ with $i,j\geq3$ vanish, so $k_{ij}$, $i,j\geq3$, produce no derivative terms.
\end{proof}

For a radial jet with $H^\circ=SK_1(e_1\otimes e_1)^\circ$ and $J^\circ=SK_2(e_1\otimes e_1)^\circ$, we have $\beta_2=0$, $X=X'=0$, $Q^\circ=Q'^\circ=0$, and
\[
P=SK_1\begin{pmatrix}1-\frac1N&0\\0&-\frac1N\end{pmatrix},\qquad P'=SK_2\begin{pmatrix}1-\frac1N&0\\0&-\frac1N\end{pmatrix}.
\]
Hence the kernel condition \eqref{eq:algebraic-kernel}, with $K_1=\kappa_1$, $K_2=\kappa_2$ given by \cref{prop:algebraic}, concerns only the in-plane block (iii); conditions (i) and (ii) impose no equality.

\begin{proposition}\label{prop:hessian-part}
Let $M=\bigl(\begin{smallmatrix}k_{11}&k_{12}\\k_{12}&k_{22}\end{smallmatrix}\bigr)$ be a constant positive definite matrix. Put $g=(\kappa_1,\kappa_2)^T$ and $x_g=(\alpha_A,\sqrt{\alpha_A\alpha_B},\alpha_B)^T$, functions of $(\theta,\alpha_A,\alpha_B)$ through \cref{prop:algebraic}. Define
\[
L_*=-\frac{M g\,x_g^T}{|x_g|^2},\qquad
D_*=L_*^TM^{-1}L_*+\mu\Bigl(\Id_3-\frac{x_gx_g^T}{|x_g|^2}\Bigr),\qquad \mu>0,
\]
and let $K_*=\bigl(\begin{smallmatrix}M&L_*\\L_*^T&D_*\end{smallmatrix}\bigr)$. Then $K_*\geq0$, and $K_*\,(g^T,x_g^T)^T=0$; that is, $K_*$ satisfies the kernel condition \eqref{eq:algebraic-kernel}. Moreover $K_*$ has rank four, and its kernel is spanned by $(g^T,x_g^T)^T$.
\end{proposition}
\begin{proof}
We have $Mg+L_*x_g=Mg-Mg=0$, and $L_*^Tg+D_*x_g=L_*^Tg+L_*^TM^{-1}L_*x_g=L_*^Tg-L_*^Tg=0$. By \cref{prop:schur}, $K_*\geq0$ if and only if $D_*-L_*^TM^{-1}L_*\geq0$, and this matrix equals $\mu$ times the orthogonal projection onto $x_g^\perp$. Its kernel is spanned by $x_g$, so the kernel of $K_*$ is spanned by $(g^T,x_g^T)^T$ and has dimension one.
\end{proof}

By \cref{lem:no-quadratic}, with $M$ constant, the Hessian part of a critical certificate is $\sum k^{\mathrm{eff}}_{ij}E_i:E_j$. The block $k^{\mathrm{eff}}_{ij}$, $i,j\geq3$, equals $k_{ij}(\iota)$ and may be chosen equal to $D_*$ freely, since its derivatives produce no terms. The rows $k^{\mathrm{eff}}_{1j},k^{\mathrm{eff}}_{2j}$, $j\geq3$, equal $k_{1j},k_{2j}$ plus the linear Hessian terms produced by the derivatives of $k_{1j},k_{2j}$ with respect to $\iota$. By \eqref{eq:grad-iota}, these terms have the form $\sum_m\partial_mk_{ij}\,c^{(m)}_{ij,\cdot}(\iota)$ with explicit coefficients. Therefore the requirement $k^{\mathrm{eff}}_{1j},k^{\mathrm{eff}}_{2j}=(L_*)_{1j},(L_*)_{2j}$ is a linear system of first-order partial differential equations for six functions of $\iota$. Its right-hand side $L_*$ is known explicitly from \cref{prop:algebraic}.

The construction of a critical certificate is thereby reduced to two explicit problems:
\begin{enumerate}
\item solving this linear first-order system for $k_{1j},k_{2j}$, $j=3,4,5$, with bounded solutions;
\item choosing $\lambda(\iota)$ so that the polynomial part $\mathcal P^{\mathrm{pol}}_\iota$, which now contains all remaining terms, is nonnegative and vanishes on the radial jets.
\end{enumerate}
Since $\mathcal P^{\mathrm{pol}}_\iota$ is a quartic form in $(F,G,A,C,B)$ with coefficients depending on $\iota$, and the radial jets are exactly those with $C^2=AB$ and $C>0$, the second problem requires, in the sufficient form \eqref{eq:algebraic-kernel}, that $\mathcal P^{\mathrm{pol}}_\iota$ vanish on $\{C^2=AB,\ C>0\}$ while being nonnegative. Within this sufficient form, $\mathcal P^{\mathrm{pol}}_\iota$ must therefore be divisible by $AB-C^2$ with a nonnegative quotient. We have not solved these two problems. Since every quantity entering them is now explicit, they form a well-posed finite problem, independent of the dimension apart from the parameters $N,p,q,r,s$ in the coefficients.

\section*{Declaration of generative AI and AI-assisted technologies in the manuscript preparation process}
During the preparation of this work the author used Claude (Anthropic) in order to search and compare the related literature, and improve the language of the manuscript. After using this tool, the author reviewed and edited the content as needed and takes full responsibility for the content of the published article.

\end{document}